\documentclass[12pt,a4paper,reqno,final]{article}
\usepackage{amsmath}
\DeclareMathOperator*{\esssup}{ess\,sup}
\usepackage{amsthm,amssymb}
\usepackage{graphicx}
\usepackage{comment}
\usepackage[margin=1in]{geometry}
\usepackage[english]{babel}
\usepackage{mathtools}
\usepackage{esint}
\usepackage{stmaryrd}
\usepackage{multirow}
\usepackage{authblk}
\usepackage[table,xcdraw]{xcolor}
\usepackage{mathrsfs}
\usepackage{lipsum}
\usepackage{graphics,color}
\usepackage{epsfig}
\usepackage{amsfonts}
\usepackage{multirow}
\usepackage{tabularx}
\usepackage{booktabs}
\usepackage{float}
\usepackage{todonotes}
\usepackage{wrapfig}
\usepackage{diagbox}
\usepackage{enumerate}
\usepackage{enumitem}
\usepackage{appendix}
\usepackage{longtable}
\usepackage{csquotes}
\usepackage{tikz}
\usetikzlibrary{tikzmark}
\usetikzlibrary{positioning, arrows.meta}
\usetikzlibrary{positioning,calc}
\usepackage{longtable}
\usepackage{tabularray}
\renewcommand{\arraystretch}{1.1}

\usepackage{graphicx}
\usepackage{caption}
\usepackage{pdflscape}
\usepackage{typearea}
\usepackage{caption}
\usepackage{subcaption}
\usepackage{marginnote}

\newcommand{\mask}[1]{}

\theoremstyle{plain}
\newtheorem{theorem}{Theorem}[section]

\newtheorem{definition}[theorem]{Definition}
\newtheorem{lemma}[theorem]{Lemma}
\newtheorem{remark}[theorem]{Remark}
\newtheorem{corollary}[theorem]{Corollary}

\numberwithin{equation}{section}
\theoremstyle{definition}

\usepackage{adjustbox}
\usepackage{booktabs}
\usepackage[labelformat=simple]{subcaption}

\newcommand{\jump}[1]{\left[\!\!\left[#1\right]\!\!\right]}
\newcommand{\aver}[1]{\langle #1\rangle}
\newcommand{\im}{\mathit{m}}
\newcommand{\trinorm}[1]{\left|\!\left|\!\left|#1\right|\!\right|\!\right|}

\definecolor{correctiongreen}{RGB}{0,100,0}
\definecolor{correctionblue}{RGB}{0,70,180}

\newcounter{correctioncount}

\AtEndDocument{%
  \ifnum\value{correctioncount}>0
    \PackageWarningNoLine{CORRECTIONS}
    {**************************************************^^J%
     WARNING: \arabic{correctioncount} CORRECTION(S) REMAIN!^^J%
     Remove/resolve all corrections before final submission.^^J%
     **************************************************}%
  \fi
}

\newcommand{\norm}[1]{\left\vert\!\left\vert #1 \right\vert\!\right\vert}
\newcommand{\seminorm}[1]{\left\vert #1 \right\vert}

\makeatletter

\usepackage{lineno,hyperref}
\hypersetup{
    colorlinks=true,
    linkcolor=blue,
    citecolor=magenta,
    filecolor=magenta,      
    urlcolor=blue,
    pdftitle={Overleaf Example},
    pdfpagemode=FullScreen,
    }

\mathtoolsset{showonlyrefs}

\usepackage{caption}
\usepackage{subcaption}

\newcounter{cnstcnt}

\usepackage{newtxmath,newtxtext}

 \usepackage[usenames,dvipsnames]{pstricks}
\usepackage{pstricks-add}

\usepackage{cancel}

\providecommand{\keywords}[1]
{
  \small	
  \textbf{Keywords --} {} #1
}

\makeatother
\definecolor{listinggray}{gray}{0.9}
\definecolor{lbcolor}{rgb}{0.9,0.9,0.9}
\definecolor{Darkgreen}{rgb}{0.0,0.39,0.0}

\newcommand{\apwcontinuity}{\mathrm{M}_{\rm a}}
\newcommand{\bpwbound}{\mathrm{M}_{\rm b}}
\newcommand{\bpwconsistency}{\Lambda_{\rm dc}}

\newcommand{\cbound}{\Lambda_{\rm c}}

\begin{document}
\newgeometry{margin=0.75in}
\title{Semi and fully discrete error analysis of nonstandard FEMs for linear $\im$-harmonic parabolic problems with a rough source term}

\author[1]{Soumyajit Ghosh\thanks{mail:
		\href{mailto:212414004@smail.iitpkd.ac.in }{212414004@smail.iitpkd.ac.in},  ORCiD: \href{https://orcid.org/0009-0001-5850-6608}{0009-0001-5850-6608}}}
\author[1]{Gopikrishnan Chirappurathu Remesan\thanks{mail:
		\href{mailto:gopikrishnan@iitpkd.ac.in}{gopikrishnan@iitpkd.ac.in},  ORCiD: \href{https://orcid.org/0000-0002-4507-4463}{0000-0002-4507-4463}}}
\date{\today}
\affil[1]{\small{Department of Mathematics, Indian Institute of Technology Palakkad, Kanjikode, Palakkad, Kerala 678623, India}}

\maketitle
\begin{abstract}
\medskip \noindent  This article presents convergence and a priori error analysis of backward Euler in time and lowest--order nonstandard finite element methods in space applied to time--dependent ${\rm m}$--harmonic equations with a rough source term $f \in L^2(0,T;H^{-s}(\Omega))$ with $0\leq s\leq \im$ and homogeneous Dirichlet boundary conditions. In particular, spatial discretisation employs popular piecewise affine (resp. quadratic) schemes such as Crouzeix--Raviart and $P_1$ discontinuous Galerkin (resp. Morley, $P_2$ discontinuous Galerkin, $C^0$-interior penalty) methods for $\im=1$ (resp. $\im=2)$. Existence and uniqueness of the weak solution are established through Faedo--Galerkin approximation and compactness arguments under the minimal regularity conditions $u_{\rm ini} \in L^2(\Omega)$ and $f\in L^2(0,T;H^{-s}(\Omega))$. Further, improved regularity of weak solutions is proved using $u_{\rm ini} \in V\cap\, H^{2\im}(\Omega)$ and $f \in  H^1(0,T;H^{\im}(\Omega))$, where $V:=H^{\rm m}_{0}(\Omega).$  An abstract smoother $Q = J\circ I_{\rm nc}\in L(V+V_{h},V)$ is defined as the composition of a companion operator $J: V_{\rm nc} \to V$ [C. Carstensen, S. Puttkammer, J. Comput. Math., 38 (1) (2020)] and a nonconforming interpolation operator $I_{\rm nc}: V +V_{h} \rightarrow V_{\rm nc}$ [C. Carstensen, N. Nataraj, Comput. Methods. Appl. Math., 21 (2) (2021)], where $V_h$ (resp. $V_{\rm nc}$) is an abstract discrete (resp. nonconforming) space. In discrete schemes, the right hand side $f(\bullet,t) : V \rightarrow \mathbb{R}$ is extended to $V_h$ using the smoother as $f(\bullet,t)\circ Q(v_h)$ for all $v_{h} \in V_{h}.$ The error analysis relies on a modified Ritz projection operator from [A. Das, N. Nataraj, G. C. Remesan, J. Sci. Comput., 104 (14) (2025)] and its best approximation property. A set of abstract hypotheses is assumed on the operators to facilitate the error analysis, which are verified in the examples. Finally, semi and fully discrete error analysis establish asymptotic convergence rates of the discrete solution in $L^2$ and $\|\!\bullet\!\|_{h}$ norms, respectively. Numerical results validate the theoretical findings.
\end{abstract}

\medskip
\noindent \keywords{Second-- and Fourth--order parabolic equations, Ritz projection, Well--posedness, Stability, Crouzeix--Raviart, Morley, discontinuous Galerkin, $C^0$--interior penalty, A priori error estimates.}

\medskip
\noindent \textbf{Mathematics Subject Classification--}{35K20, 35K35, 65M60, 65M12, 65M15}

\section{Introduction}\label{sec:intro} 
This article deals with the convergence analysis and a priori error estimates of the abstract linear evolution equation with an $\im$-harmonic spatial term with $\im = 1,2$ and a first order temporal term given by 
\begin{align} \label{eqn:main_PDE}
    \partial_{t} u + (-1)^{\im}\Delta^{\im} u &= f\,\,\, \mathrm{in}\,\, \Omega \times (0,T].
\end{align}
This partial differential equation (PDE) is supplemented  by the boundary conditions 
\begin{align} \label{eqn:main_BC}
\dfrac{\partial^j u}{\partial \boldsymbol{n}^j} = 0 \quad \text{on}\quad \partial \Omega \quad \text{for} \quad 0 \le j \le \im-1
\end{align}
and the initial condition $$u(\bullet,0) = u_{\rm ini}(\bullet).$$ 
 Here, $\Omega$ is a bounded polygonal domain in $\mathbb{R}^2$ with the Lipschitz continuous boundary $\partial \Omega$, $\boldsymbol{n}$ is the unit outward normal to $\partial \Omega$, and $0< T< \infty$ is the final time. The time--dependent source term $f$ belongs to the Bochner space $L^2(0,T;H^{-s}(\Omega))$, wherein $H^{-s}(\Omega) = (H^{s}_{0}(\Omega))^{\ast}$ with $0 \leq s \leq \im$, and $u_{\rm ini}$ denotes the initial data.

\medskip \noindent For the case $\im  = 1$,~\eqref{eqn:main_PDE} reduces to the classical heat equation and~\eqref{eqn:main_BC} to the homogeneous Dirichlet boundary condition $u = 0$ on $\partial \Omega$. Likewise, for $\im = 2$,~\eqref{eqn:main_PDE} becomes the time--dependent equation with a biharmonic spatial term and~\eqref{eqn:main_BC} the conditions $u = 0 = \frac{\partial u}{\partial \boldsymbol{n}}$ on $\partial\Omega.$
\subsection{Literature Review}
\medskip
\noindent \emph{Early works.}
   J. Douglas Jr. and T. Dupont \cite{Douglas} presented a comprehensive analysis of a priori error estimates for general second--order parabolic equations under several time-discretization schemes. In particular, continuous--time Galerkin approximations were applied to linear parabolic problems to establish error estimates in $L^2(0,T;H^1_0(\Omega))$ and $L^\infty(0,T;L^2(\Omega))$ norms, under the assumption $f\in L^2(0,T;L^2(\Omega))$. Later, this investigation was extended to problems involving less regular source terms, for instance Dirac measure, Borel measure etc. I. Babuska \cite{babu} considered the semidiscrete finite element approximation of the Poisson equation with a source term $f(\bullet,t)\in H^{-1+\alpha}(\Omega)$, for some $\alpha\in(0,\frac12)$. Using conforming finite elements for the spatial discretization, the author established the estimate $\|u-u_h\|\lesssim h^{1-\varepsilon}$ for arbitrary $\varepsilon>0$. The case of a singular point source was subsequently investigated by R. Scott \cite{Scott}. Here, the author considered a Dirac measure on the right--hand side and derived spatial error estimates using piecewise linear and quadratic finite elements, yielding estimates in the $L^2$ and $H^1$ norms in space, respectively. This analysis was generalized by E. Casas \cite{Casas} considering regular Borel measure as source term. The author applied conforming finite element scheme for space discretisation and established first--order (resp. half--order) spatial convergence in $L^2$ norm in two (resp. three) dimension. A categorical review of scientific literature available on analysis of finite element schemes in space applied to time dependent equations is presented in the monograph of Thomée \cite{Thomee}.

\medskip 
\noindent \emph{Regularity of source term.}
 An important early contribution was made by K. Chrysafinos and L.S. Hou \cite{Chrysafinos}, who derived quasi--optimal error estimates for a semidiscrete finite element approximation applied to linear parabolic problems with source term in $H^{-1}(\Omega)$. Their analysis relied on a generalized $L^2$ projection. Later, Brezzi--Rappaz--Raviart approximation theory was further employed to establish error estimates for semilinear parabolic equations \cite{Chrysafinos}. A seminal advancement came from the article \cite{Zhu} by L. S. Hou and W. Zhu, where a framework for single step fully discrete error analysis of general second--order linear parabolic equations with minimal regularity condition on the forcing term is presented. In particular, conforming FEM in space and backward Euler scheme in time are applied with $f \in L^2(0,T;H^{-1}(\Omega)) \cup H^{\gamma}(0,T;H^{-1}(\Omega))$ for some $\gamma \in [0,1].$ Subsequently, a primal hybrid nonconforming element method \cite{patel} was devised for linear heat equation with smooth source term. The authors achieved optimal error estimates in $L^2$ and $H^1$ norms in both space and time, under the higher regularity assumption $\partial_{t}u \in L^2(0,T;H^{l+1}(\Omega))$ with $l+1-n/2 >0$, and $\partial_{tt}u \in L^2(0,T;L^2(\Omega))$. A. Malqvist and A. Persson \cite{Axel} developed a Cl\'{e}ment interpolation operator--based generalized finite element method for second--order linear parabolic problems with $f,\partial_{t}f \in L^{\infty}(0,T;L^2(\Omega))$. By combining the generalized finite element framework (see \cite{mal1,mal2}) with a local orthogonal decomposition technique, the authors established fully discrete error estimates in the $L^{\infty}(0,T;L^2(\Omega))$ norm.  L. Diening \textit{et al.} \cite{Diening} constructed a Scott--Zhang type interpolation operator and investigated both semidiscrete and fully discrete Lagrange $P_k$ finite element approximations of the heat equation with source term $f \in L^2(0,T;H^{-1}(\Omega))$. Assuming the $L^2$ projection to be $H_0^{1}-$ stable, the authors obtained a priori error estimates. To handle rough data $f(\bullet,t)\in H^{-1}(\Omega)\setminus L^2(\Omega)$, the authors employed a smoothing operator $\Pi : H^{-1}(\Omega)\to \mathcal{L}_{k}^{1}(\mathcal{T})$, where $\mathcal{L}_{k}^{1}(\mathcal{T})$ denotes the space of Lagrange finite element functions of order $k$. This approach enabled them to derive \textit{a priori} error estimates within the first-order system least-squares (FOSLS) framework. R. Stevenson and J. Storn \cite{Stevenson} designed new interpolation operators in both space and time to derive localized error estimates on tensor--product as well as irregular meshes for the heat equation. Their analysis covered several classes of right--hand sides, including $f\in L^2(0,T;H^{-1}(\Omega))$ and $f\in H^1(0,T;H^{-1}(\Omega))$.  S. Gomez \textit{et al.} \cite{Gomez} analyzed a space--time Local Discontinuous Galerkin (LDG) method for the heat equation with rough data. Using local inf-sup conditions, the authors established \textit{hp-a priori} error estimates for the proposed discretization. Recently, X. Ye and S. Zhang \cite{ye} investigated a superconvergent conforming discontinuous Galerkin (CDG) method for the linear heat equation with smooth source term. Their work provided both semidiscrete and fully discrete error estimates, under the assumption $u \in H^{k+3}(\Omega).$\\

\medskip 
\noindent \emph{Fourth--order parabolic problems.}
 In literature, there exists a notable compilation of works focused on various finite element approaches for higher--order parabolic problems particularly in the context of Cahn--Hilliard and phase--field crystal type of equations. B. Dong and C.-W. Shu analysed a LDG method \cite{Shu} for linear time dependent homogenous biharmonic problem. The authors obtained $L^2$ stability of the semidiscrete solution and optimal order a priori error estimate depending on higher order elliptic regularity results.  In recent years a primal hybrid element method was devised for the biharmonic problem with source function $ f \in L^2(0,T;L^2(\Omega)).$ In \cite{SK} the authors employed this primal hybrid and a nonconforming scheme together with a non--orthogonal projection operator to derive optimal semidiscrete and fully discrete error estimates.

 \medskip
 \noindent \emph{Elliptic results for $\im$--Harmonic problem.} C. Carstensen and N. Nataraj \cite{Carsten_m_Harmonic} employed two popular nonconforming finite element methods namely Crouziex--Raviart and Morley finite elements to the steady $\im-$harmonic problem for $\im=1 \, \mbox{and}\, \im=2$, respectively and obtained a priori and a posteriori error estimates with a modified right hand side $F_{h}:= F\circ J$,  where $J:V_{\rm nc} \rightarrow V$ acts as a smoother. \cite{Dietmar} and \cite{Neela3} established the errors between discrete and exact solution are equivalent for original ($F \in L^2(\Omega))$ and modified source term ($F_{h}:= F \circ (JI_{M}), \text{where}\,\, F \in H^{-2}(\Omega))$, respectively. A rigorous convergence analysis for semilinear $\im$--harmonic parabolic problems with $L^2$ initial data and nonlinearity $\phi(u)=u^3-u$ is discussed in \cite{Remesan2}.

 \medskip 
 \noindent  In spite of having enough scientific literature that deal problems with rough source term, very few considers irregular forcing term which is of practical interest. To name of a few, very recently second and fourth order elliptic problems with line Dirac measure and concentrated Dirac loads are investigated in \cite{cao,cao_2}. To the best of our knowledge this is the first time $\im$--harmonic parabolic problem is investigated with $f(\bullet,t)\in H^{-s}(\Omega)$ for $0\leq s \leq \im$. In this work, an abstract smoother $Q\in L(V_{h}+V;V)$ is used to handle the rough source term in the RHS and a smoother based Ritz projection method is applied to obtain optimal error estimates in both space and time. 
\subsection{Contributions}
The novel contributions of this article are listed below.
\begin{enumerate}
    \item [(a)] \textbf{Unified framework and dGFEM with rough source term:} To the \emph{best of our knowledge}, the analysis of dGFEM for the linear $\im$-harmonic problem with rough source term is \emph{not} yet available in literature. This article discusses a unified framework for analysis of the lowest--order FEM that includes CRFEM, Morley, dGFEM, and $C^0$-IP schemes for spatial discretization and backward Euler for the temporal discretization for second-- and fourth--order linear time dependent problems with forcing data $f(\bullet,t) \in H^{-s}(\Omega), 0 \leq s \leq \im.$

    \item [(b)] \textbf{Best--approximation result:} The best--approximation property for the modified Ritz projection (see Definition~\ref{gen_ritz}) is established in the energy norm through a generalized companion based smoother operator $Q=JI_{\rm nc}$. We are able to decrease the dependency of the quasi--optimal constant ${\rm C}_{\rm qo} >0$ (see \eqref{quasi_optimal}) on the stability constant of generalized Morley interpolation operator $I_{\rm M} : H^2(\mathcal{T}) \rightarrow {\rm M}(\mathcal{T})$ compared to \cite[Theorem 5.1]{Neela3}. Furthermore, error is estimated with respect to $L^2$, $\|\!\bullet\!\|_{h}$, and the weaker--Sobolev norms, respectively (see Theorem~\ref{first_approximation}). 

    \item [(c)] \textbf{A new interpolation error estimate:} In the literature an interpolation error estimate $({\rm I}.3)$ (see Table~\ref{tab:interpolation_properties}) which was not available for nonconforming Crouzeix--Raviart interpolation operator is established with respect to an abstract discrete norm in \eqref{new_CR_estimate}.

    \item [(d)] \textbf{Semidiscrete and fully discrete error analysis:} The semidiscrete and fully discrete error estimates are established for the proposed scheme in a unified manner under  minimal regularity assumptions on the source term. Higher regularity assumptions are considered whenever necessary, particularly to prove $\partial_{t}u \in L^{\infty}(0,T;L^2(\Omega))$ and $\partial_{tt}u \in L^2(0,T;L^2(\Omega)),$ which plays crucial role in error estimations. An elegant error analysis of the fully discrete scheme is presented based on a stability estimate (see \cite[Lemma 3.2]{Zhu}). Employing backward Euler scheme in temporal domain, first--order accuracy in time is achieved.

    \item [(e)] \textbf{Numerical experiments:} The validation of the theoretical estimates through numerical examples are carried with nonconforming discretisations such as Crouzeix--Raviart, Morley, discontinuous Galerkin,C$^0$ interior penalty schemes in space and backward Euler method in time.
\end{enumerate}
\subsection{Organization} The remaining part of the article is organized as follows: Section~\ref{sec:abs_formulations} presents spaces and operators, particularly approximation properties of abstract transfer operators; weak, semidiscrete and fully discrete formulations of the system, and a set of abstract hypotheses that enables further analysis in the sequel. It also includes the main results of the article. Section~\ref{sec:convergence_analysis} consists of existence, uniqueness, and regularity results of the weak solution of \eqref{eqn:main_PDE}, where the latter plays a crucial role in semidiscrete error estimation in Section~\ref{sec:semidiscrete_analysis}. The best approximation result for a smoother based Ritz projection operator is established in Section~\ref{sec:error_analysis}. The fully discrete error analysis is carried out then in Section~\ref{sec:fully_discrete_analysis}. Section~\ref{sec:lowest_FEM_verification} presents example of various lowest--order piecewise linear and quadratic finite element schemes with verification of earlier mentioned abstract hypotheses and properties of transfer operators. Section~\ref{sec:numerical_verification} presents the results of the numerical experiments for the different piecewise linear and quadratic schemes and validates the theoretical estimates. 

\subsection{General notations}
\noindent\emph{Function spaces and norms.} Throughout this article, $H^{\im}(\Omega)$ is the standard Sobolev space on $\Omega$ equipped with the norm $\norm{\bullet}_{H^{\im}(\Omega)}$ and the seminorm $\seminorm{\bullet}_{H^{\im}(\Omega)}$. The standard inner product and norm in $L^2(\Omega)$ are denoted by $(\bullet,\bullet)$ and $\|\bullet\|$ respectively. For any real $s = \im + \nu$, $\im \in \mathbb{N} \cup \{0\}$, and $0 < \nu < 1$, the 2D Sobolev--Slobodeckij space $H^s(\Omega)$ \cite{Grisvard} is endowed wit the norm $\|f\|_{H^s(\Omega)} := (\|f\|_{H^{\im}(\Omega)}^2 + \seminorm{f}_{H^s(\Omega)}^2)^{1/2}$, where the seminorm $\seminorm{\bullet}_{H^s(\Omega)}$ is defined by 
\begin{align*}
    \seminorm{f}_{H^s(\Omega)} := \left( \sum_{|\beta|={\im}} \int_{\Omega}\int_{\Omega} \dfrac{|\partial^\beta f(x) - \partial^{\beta} f(y)|^2}{|x-y|^{2(1+\nu)}}\,\mathrm{d}x\mathrm{d}y \right)^{1/2}.
\end{align*}
Suppose $Z$ is a Banach space with the norm $\norm{\bullet}_Z$; then the Bochner space $L^p(0,T;Z)$ consists of all strongly measurable functions $u : [0,T] \rightarrow Z$ endowed with the norm
\begin{align*}
    \|u\|_{L^p(0,T;Z)} := \begin{cases}
        \left(\int_{0}^T \norm{u(\bullet,t)}_{Z}^p\,\mathrm{d}t \right)^{1/p}, \quad 1 \le p <\infty,\\
        \displaystyle \esssup_{t \in [0,T]} \norm{u(\bullet,t)}_{Z}, ~~~~~~~p=\infty
    \end{cases}
\end{align*}

\medskip
\noindent \emph{Triangulation and discrete spaces.} Suppose that $\mathcal{T}$ is a shape-regular triangulation of the polygonal Lipschitz domain $\Omega$. The piecewise constant mesh--size $h_{\mathcal{T}} \in P_0(\mathcal{T})$ of $\mathcal{T}$ is defined by 
\begin{align*}
    h_{\mathcal{T} \vert K} := h_K = \mbox{diam} (K)\approx |K|^\frac{1}{2}\le {\rm C}_{\Omega} 
\end{align*}
in any triangle $K \in \mathcal{T}$ of area  $|K|$. Set $h:= \max h_{\mathcal{T}}$ as the maximal mesh size. Here, the bounding constant ${\rm C}_{\Omega} > 0$ is independent of the triangulation. The broken Sobolev space $Z(\mathcal{T})$ for  $Z = L^p$ with $1 \le p \le \infty$ or $Z = H^{\im}$ with $\im \in \mathbb{N}$ is defined by $Z(\mathcal{T}) := \left\{v: v{\vert}_{K} \in Z(K) \right\}$ endowed with the norm
\begin{align} \label{eqn:broken_sobolev_space}
    \norm{v}_{Z(\mathcal{T})} := \left( \sum_{K \in \mathcal{T}} \norm{v}_{Z(K)}^2 \right)^{1/2}.
\end{align}
Define $H^1(0,T;Z):= \{\,u : (0,T) \to Z  \,| u\in L^2(0,T;Z)\,\,\text{and}\,\, \partial_{t}u \in L^2(0,T;Z)\}$ and the associated norm is defined as
\begin{align*}
    \|u\|_{H^1(0,T;Z)} := (\|u\|^2_{L^2(0,T;Z)} + \|\partial_{t}u\|^2_{L^2(0,T;Z)} )^{1/2}.
\end{align*}
The vector space of piecewise polynomials of at most degree $\im \in \mathbb{N}$ is denoted by $P_{\im}(\mathcal{T}).$ 

 \medskip \noindent \emph{Geometry of triangulation.} The interior (resp. boundary) vertices in $\mathcal{T}$ is denoted by $\mathcal{N}(\Omega)$ (resp. $\mathcal{N}(\partial \Omega)$); set of all vertices is the union $\mathcal{N} = \mathcal{N}(\Omega) \cup \mathcal{N}(\partial \Omega)$. The interior (resp. boundary) edges in $\mathcal{T}$ is denoted by $\mathcal{E}(\Omega)$ (resp. $\mathcal{E}(\partial \Omega)$) and $\mathcal{E} := \mathcal{E}(\Omega) \cup \mathcal{E}(\partial \Omega)$ is the collection of all edges in $\mathcal{T}$. The length of an edge $E$ is denoted by $h_{E}.$ The shape regularity of $\mathcal{T}$ gurantees the existence of a constant ${\rm C}_{\rm sh} >0$ (independent of $\mathcal{T}, E, K)$ such that 
\begin{align*}
    {\rm C}_{\rm sh}^{-1} h_{E} \leq h_{K} \leq {\rm C}_{\rm sh} h_{E}.
\end{align*}For $K \in \mathcal{T}$, the outward unit normal to $\partial K$ is $\mathbf{\nu}_{K}$. The outward unit normal $\mathbf{\nu}_{E} = \mathbf{\nu}_{K+\vert E} = -\mathbf{\nu}_{K-\vert E}$ to the edge $E$ shared between triangles $K_{+}$ and $K_{-}$ has the fixed orientation from $K_{+}$ to $K_{-}$. For a given function $\varphi \in L^2(\mathcal{T})$ (see~\eqref{eqn:broken_sobolev_space}), the jump (resp. average) across an interior edge $E$ shared between triangles $K_{+}$ and $K_{-}$ is defined by $\jump{\varphi}_{E} := \varphi_{\vert K_{+}} - \varphi_{\vert K_{-}}$ (resp. $\aver{\varphi}_{E} := (\varphi_{\vert K_{+}} + \varphi_{\vert K_{-}})/2$). These definitions are extended to boundary edge $E$ by $\jump{\varphi}_{E} := \varphi_{\vert E}$ and $\aver{\varphi}_E := \varphi_{\vert E}$. The jump and average are understood component wise for vector valued functions. The set $\omega(E) = \text{int}(K_{+}\cup K_{-})$ is the edge patch associated with the interior edge $E$. Extend this definition to the boundary edge $E$ of a boundary triangle $K$ as $\omega(E) := \text{int}(K)$.

 \medskip \noindent  
 The notation $A \lesssim B$ actually means $A \leq CB$ for some constant $C >0,$ which depends only on $\Omega$ and the shape-regularity of $\mathcal{T}.$ The following Young's inequality for $a,b >0$ and $0<\varepsilon<1 $
 \begin{align}\label{YE}
     ab \leq\, \dfrac{a^2}{2 \varepsilon}+ \dfrac{\varepsilon b^2}{2},
 \end{align}
is used in the sequel. The duality pairing between $V^{\ast}$ and $V$ is denoted by $\langle \bullet,\bullet\rangle.$ The left hand side and right hand side are abbreviated by LHS and RHS in the sequel, respectively.

\section{Abstract formulations}\label{sec:abs_formulations}
 The operators employed in the sequel and their properties are introduced in Section~\ref{sec:operators_spaces}. The abstract weak formulations of~\eqref{eqn:main_PDE} and its semidiscrete and discrete analogues are presented in Section~\ref{sec:all_formulations}. The hypotheses used to establish convergence analysis and error estimates are presented in Section~\ref{sec:hypotheses}. 

\subsection{Spaces and operators} \label{sec:operators_spaces}

\emph{Spaces}. Define $V := H^{\im}_{0}(\Omega)$ and let $V_{\rm nc} \subset P_{\im}(\mathcal{T})$ be a nonconforming finite element (FE) space subordinate to the triangulation $\mathcal{T}$. The abstract discrete space $V_h$ is a subspace of $H^{\im}(\mathcal{T}).$ The exact definitions of $V_{\rm nc}$ and $V_h$ will be specified in the examples. 

\medskip \noindent \emph{Abstract bilinear forms.} Define the continuous and coercive bilinear form $a: V \times V \rightarrow \mathbb{R}$ by 
\begin{equation*}
    a(u,v) = \int_{\Omega} \mathrm{D}^{\im} u : \mathrm{D}^{\im} v \, \mathrm{d}x,
\end{equation*}
where $\mathrm{D}^{\im} u :\mathrm{D}^{\im} v$ denotes the Frobenius inner product of derivative tensors with $\im =1,2$ ( ${\rm D}^{\im} u$ is gradient for $\im=1$ and Hessian for $\im=2$). Observe that the energy norm $\norm{\bullet}_{V} := \sqrt{a(v,v)}$ is actually a norm on $V$. The discrete operator $a_{h} : (V + V_{h} +V_{\rm nc})\times (V + V_{h}+V_{\rm nc}) \rightarrow \mathbb{R}$ is a symmetric bilinear form, which splits as  
\begin{equation}\label{bilinear}
    a_h(\bullet,\bullet)  = a_{\rm pw}(\bullet,\bullet) + b_h(\bullet,\bullet) + c_h(\bullet,\bullet).
\end{equation}
The bilinear form $a_{\rm pw}(\bullet,\bullet)$ is defined by
\begin{align*}
    a_{\mathrm{pw}}(v_{\mathrm{pw}},w_{\mathrm{pw}})  = \sum_{K \in \mathcal{T}} \int_{K} \mathrm{D}^{\im} v_{\rm pw}:\mathrm{D}^{\im} w_{\rm pw}\, {\rm d}x \,\,\text{ for all } \,\, v_{\rm pw}, w_{\rm pw} \in  H^{\im}(\mathcal{T}).
\end{align*}
The term $b_h(\bullet,\bullet)$ (resp. $c_h(\bullet,\bullet)$) encodes jump--average (resp. penalty) terms associated with methods such as discontinuous Galerkin finite element method (dGFEM). 
\medskip \noindent Further assume that
\begin{align}
    \textbf{(H.A)} \,\,b_{h}(v,w)=0= c_{h}(v,w) \,\,\text{for all}\, \, v,w \in V,
\end{align}
which further implies \begin{align}\label{relation_between_bilinear_form}
    a(v,w)= a_{\mathrm{pw}}(v,w) \,\,\text{for all}\, \, v,w \in V.
\end{align}

\medskip
\noindent \emph{Norms.}  The energy norm is defined as $\trinorm{v_{\rm pw}}
_{\rm{pw}}:= (a_{\mathrm{pw}}(v_{\rm pw},v_{\rm pw}))^{1/2}$.  The space $H^{\im}(\mathcal{T})$ is equipped with an abstract discrete norm $\|\bullet\|_h$ such that 
\begin{align}\label{relation_between_norms}
    (\textbf{H.B}) (a)\,\trinorm{\bullet}_{\mathrm{pw}}= \|\bullet\|_
    {h} \,\,\mbox{on}\, V+V_{\rm nc} \quad \text{ and } \quad (\textbf{H.B})(b) \, \trinorm{\bullet}_{\mathrm{pw}}\leq \|\bullet\|_{h} \,\, \mbox{on} \, \,H^{\im}(\mathcal{T}).
\end{align}
Note that the boundedness of $a_{\rm pw}(\bullet,\bullet)$ follows from a Cauchy inequality:
\begin{align}\label{basic_bound_piecewise_bilinear_form}
    a_{\rm pw}(v_{h},w_{h}) \leq\, {\rm M}_{\rm a} \,\trinorm{v_{h}}_{\rm pw} \,\trinorm{w_{h}}_{\rm pw}\quad \text{for all}\,\, v_{h},w_{h} \in H^{\im}(\mathcal{T}) \,\, \text{for some}\,\, {\rm M}_{\rm a} >0.
\end{align}
Moreover assume that $a_{h}(\bullet,\bullet)$ is coercive and continuous on $V_{h}$; i.e. there exists  constants $\alpha >0$ and $M >0$ such that 
\begin{align}\label{coercivity}
    \textbf{(H.C)} \,\,\alpha \|v_{h}\|^2 \leq a_{h}(v_{h},v_{h}) \quad \text{and}\,\,\,\textbf{(H.D)}\,\, a_{h}(v_{h},w_{h}) \le \, M\,\|v_{h}\|_{h}\, \|w_{h}\|_{h}\,\, \text{for all} \,\, v_{h},w_{h} \in V_{h}.
\end{align}

\medskip \noindent \emph{Transfer operators.} The abstract operators that transfer functions between spaces and their properties are summarised in Table~\ref{tab:transfer_operators_def}. The existence of these operators and verification of their properties are carried out in examples. In all of Tables~\ref{tab:transfer_operators_def}-\ref{tab:companion_properties}, the properties hold for $v\in V,v_{h}\in V_{h},v_{\rm nc}\in V_{\rm nc}\,\,\text{and}\,\,v_{\im} \in P_{\im}(\mathcal{T})$.

\begin{table}[H]
\centering
\caption{\textbf{Transfer operators}}
\vspace{-4pt}
\label{tab:transfer_operators_def}
\renewcommand{\arraystretch}{1}
\resizebox{\textwidth}{!}{
\begin{tabular}{|c|c|c|c|c|}
\hline

  & Operators & Mapping & Associated positive constants & Required properties  \\ \hline 
${(\rm I.O)}$ & Interpolation operator & $I_{\rm nc} : V+H^{\im}(\mathcal{T}) \rightarrow V_{\rm nc}$ & $\begin{aligned}
    {\rm C}_{\rm nc}&, \Lambda_{\rm nc},\,\, \text{and}\,\, {\rm C}_{\rm int}(s)\,\text{which depends}\\
    &\text{on shape regularity of} \, \mathcal{T} \, \text{and} \, s
\end{aligned}$ & Table~\ref{tab:interpolation_properties} \\ \hline 
${(\rm C.O)}$ & Companion operator & $J: V_{\rm nc} \rightarrow V$ & $\begin{aligned}
    \Lambda_{\rm J}&\, \, \text{and}\,\, {\rm C}_{\rm c}(s) \,\,\text{which depends on}\\
    &\text{shape regularity of}\,\, \mathcal{T} \,\text{and} \, s
\end{aligned}$ & Table~\ref{tab:companion_properties} \\ \hline
${(\rm D.O)}$  & Discretisation operator & $I_{h} : V_{\rm nc} \rightarrow V_{h}$ & $\Lambda_{\rm h}$ & $\|(1-I_{h})v_{\rm nc}\|_{h} \leq\, \Lambda_{\rm h}\,\trinorm{v-v_{\rm nc}}_{\rm pw}$ \\ \hline
\end{tabular}
}
\end{table}

\begin{table}[H]
\centering
\small
\caption{\textbf{Approximation properties of the interpolation operator}}
\vspace{-4pt}
\label{tab:interpolation_properties}
\renewcommand{\arraystretch}{1.5}
\begin{tabular}{|c|c|c|}
\hline
 & Properties & Interpretation \\ \hline
$(\mathrm{I}.1)$  & $a_{\rm pw}((1-I_{\rm nc})v,v_{\im})=0$ & Orthogonality \\ \hline
$(\mathrm{I}.2)$  & $\|h_\mathcal{T}^{-\im}(1-I_{\rm nc})v\|\leq  \mathrm{C_{\rm nc}}\,\trinorm{(1-I_\mathrm{nc})v}_{\mathrm{pw}}$ & Interpolation error estimate in $L^2$ norm \\ \hline
$(\mathrm{I}.3)$  & $\|(1-I_{\rm nc})v_{h}\|_{h} \leq \Lambda_{\rm nc} \, \|v-v_{h}\|_{h}$ & Interpolation error estimate in discrete norm \\ \hline
$(\mathrm{I}.4)$ & \parbox{8cm}{\[\begin{aligned}\trinorm{v-I_{\rm nc}v}_{\rm pw} &\leq {\rm C}_{\rm{int}}(s)h^{\im-s}\norm{v}_{H^{2\im-s}(\Omega)} \\
\text{for} \ \im-\sigma\leq & \,s\leq \im \,\, \text{with} \ \sigma\in (0,1]\end{aligned}\]} & Interpolation error estimate in energy norm \\ \hline
\end{tabular}
\end{table}

\begin{table}[H]
\centering
\small
\caption{\textbf{Approximation properties of the companion operator}}
\vspace{-4pt}
\label{tab:companion_properties}
\renewcommand{\arraystretch}{1}
\resizebox{\textwidth}{!}{
\begin{tabular}{|c|c|c|}
\hline
 & Properties & Interpretation \\ \hline
$(\mathrm{J}.1)$  & $I_{\rm nc} J = \rm{id} \,\, \text{in}\, V_{\rm nc}$ & Right inverse property\\ \hline
$(\mathrm{J}.2)$  & $\trinorm{(1-J)v_{\rm nc}}_{\rm pw} \leq \, \Lambda_{\rm J} \trinorm{v_{\rm nc}-v}_{\rm pw}$ & Companion error estimate in energy norm \\ \hline
$(\mathrm{J}.3)$  & $(1-J)v_{\rm nc} \perp P_{\im}(\mathcal{T}) \,\,\text{in}\,\, L^2(\Omega)$ & $L^2$ \,\text{orthogonality} \\ \hline
$(\mathrm{J}.4)$ & \parbox{8cm}{\[\begin{aligned}\|(1-JI_{\rm nc})v_{\im}\|_{H^{s}(\mathcal{T})} &\leq \, \mathrm{C}_{\rm c}(s) h^{\im-s}\, \|v-v_{\im}\|_{h}\\
\text{for}\,\,  0 &\leq s \leq \im \end{aligned}\]} & Companion error estimate in weaker Sobolev norm \\ \hline
\end{tabular}
}
\end{table}

\medskip \noindent The composition operator $Q := J I_{\rm nc} : V+V_{h}\rightarrow V$ is referred to as a \emph{smoother}  in the sequel. 
\begin{definition}{\rm \cite[Smoother based Ritz projection]{Remesan}}\label{gen_ritz}
 Given $v \in V$, the companion based Ritz projection operator $R_{h} : V \rightarrow V_{h}$ is defined by
    \begin{align}\label{ritz}
        a_{h}(R_{h}v, v_{h})= a(v, Qv_{h}) \, \, \text{for all}\, \, v_{h} \in V_{h}.
    \end{align}
\end{definition}

\medskip \noindent Note that $({\rm J.4})$ leds to  
\begin{align*}
    \Lambda_{\rm S} := \sup_{v_{h}\in V_{h}\setminus \{0\}}\dfrac{\trinorm{v_{h}-Qv_{h}}_{\rm pw}}{\|v_{h}\|_{h}} \lesssim\, 1.
\end{align*}
This helps to establish the best--approximation property for modified Ritz projection (see \eqref{quasi_optimal}). A similar structure can also be found for the optimality of the best--approximation constant in \cite[Theorem 3.2]{Carsten_m_Harmonic},~\cite[Theorem 3.9]{Neela3}.

\subsection{Formulations}\label{sec:all_formulations}
\begin{definition}[weak solution]\label{def_of_weak_solution}
    A function $u : \Omega \times (0,T] \rightarrow \mathbb{R}$ is said to be a weak solution to \eqref{eqn:main_PDE} if it satisfies 
    \begin{align}\label{weak}
        \langle \partial_t u,v\rangle + a(u,v) &= \langle f,v\rangle\,\, \text{for all}\, \,v \in V, \, \mathrm{and} \\
        u_0(\bullet,0)&=u_{\rm ini}(\bullet). 
    \end{align}
\end{definition}


\medskip \noindent \emph{\textbf{Semidiscrete formulation.}}
The semidiscrete problem seeks $u_h(\bullet,t) : (0,T] \rightarrow V_{h}$ such that 
\begin{align}\label{semidiscrete}
    (\partial_t u_h,v_h) +a_h(u_h,v_h) &= \langle f(\bullet,t),Qv_h\rangle \quad \text{for all}\,\, v_h \in V_h, \;\;\text{and} \\
    u_h(\bullet,0)= u_{0h}(\bullet) &=R_{h} u_{\rm ini}(\bullet),
\end{align}
where $R_h$ is the modified Ritz projection.

\medskip \noindent \emph{\textbf{Fully discrete formulation.}}
Let $(t_n)_{n=0}^{N}$ denotes a uniform discretisation of the time interval $[0,T]$ and the step length $\tau= t_n -t_{n-1}$ for $n=1,2,\cdots,N$. The fully discrete problem seeks $u_h^n \in V_{h}$ such that 
\begin{align}\label{fully_discrete}
    (\delta_{\tau} u_{h}^{n}, v_h) +a_{h}(u_h^n,v_h) &= \langle f^n,Q v_h \rangle\,\, \text{for all} \, v_h \in V_h \;\;\text{and} \\
    u_h^{0} &= R_h u_{\rm ini},
\end{align}
where $\delta_{\tau} u_h^n=(u_h^n-u_{h}^{n-1})/\tau$ is the backward difference operator and $f^n = \frac{1}{\tau}\int_{t_{n-1}}^{t_n}f(s,\bullet)\,{\rm d}s$.

\subsection{Hypotheses} \label{sec:hypotheses}
The hypotheses on the operators\, $a_{\rm pw}(\bullet,\bullet)$, $b_h(\bullet,\bullet)$ and $c_h(\bullet,\bullet)$ that facilitate an abstract error analysis is presented in this section. These hypotheses are in alignment with similar works in the literature, for instance see \cite{Remesan}. For $v,w \in V$, $v_h,w_h \in V_{h}$, and $v_{\rm nc},w_{\rm nc} \in V_{\rm nc}$, the hypothesis in Table~\ref{tab:Approximation properties} are assumed in the sequel.

\begin{table}[H]
\centering
\small
\caption{\textbf{Hypotheses for approximation properties of Ritz projection}}
\vspace{-4pt}
\label{tab:Approximation properties}
\renewcommand{\arraystretch}{1.3}
\resizebox{\textwidth}{!}{
\begin{tabular}{|c|c|c|}
\hline
 & Hypothesis & Interpretation \\ \hline
$(\mathrm{H}.1)$  & $b_{h}(v_{h}+v_{\rm nc},w_{h} + w_{\rm nc}) \leq \bpwbound \|v_{h}+v_{\rm nc}\|_{h} \, \|w_{h}+w_{\rm nc}\|_{h}$ & Boundedness of edge term \\ \hline
$(\mathrm{H}.2)$  & $b_{h}(v_{\rm nc},w_{\rm nc}) =0$  & Kernel of edge term \\ \hline
$(\mathrm{H}.3)$ & $(a_{\mathrm{pw}}+b_{h})(v_{\rm nc},(1-I_{\rm nc})w_{h}) \leq \bpwconsistency\, \trinorm{v-v_{\rm nc}}_{\mathrm{pw}}\, \|w-w_{h}\|_{h}$ & Discrete consistency \\ \hline
$(\mathrm{H}.4)$ & $c_{h}(v_{h},w_{h}) \leq \cbound \, \|v-v_{h}\|_{h} \, \|w-w_{h}\|_{h}$ & Consistency of edge penalty term \\ \hline
\end{tabular}
}
\end{table}

\subsection{Main results}
\begin{theorem}[Existence and uniqueness]\label{existence}
 Suppose $f \in L^2(0,T;H^{-s}(\Omega))$ for $0\leq s\leq \im $ and  $u_{\rm ini} \in L^2(\Omega)$. Then there exists a unique solution to \eqref{weak} such that 
     \begin{equation}\label{exis_uniq}
         u \in L^{\infty}(0,T;L^2(\Omega)) \cap L^2(0,T;V) \quad \mathrm{and}~~~~ \partial_{t}u \in L^2(0,T;V^{\ast}). 
     \end{equation}
\end{theorem}
\begin{theorem}[Improved regularity]\label{regu}
    Let $u_{\rm ini} \in V$. Then for any finite time $T >0$, the regularity results in Table~\ref{tab:improved_regularity_results} hold. The assumptions (resp. regularity results) are presented in column 2 (resp. column 3) of Table~\ref{tab:improved_regularity_results}.
    
    \begin{table}[H]
    \centering
    \small
    \caption{\textbf{Improved regularity results}}
    \vspace{-2pt}
    \label{tab:improved_regularity_results}
    \renewcommand{\arraystretch}{1}
    \begin{tabular}{|c|c|c|}
    \hline 
      & Assumptions & Regularity \\ \hline 
     $({\rm a})$  & $ f \in L^{\infty}(0,T;H^{-s}(\Omega)), \partial_{t}f \in L^2(0,T;V^{\ast})$ & $u\in L^{\infty}(0,T;V),\,\partial_{t}u \in L^2(0,T;L^2(\Omega))$ \\ \hline
     $({\rm b})$ & $f \in L^2(0,T;H^{-s}(\Omega))$ & $u \in L^{2}(0,T;H^{2\im-s}(\Omega))$ \\ \hline 
     $({\rm c})$ & $f \in H^1(0,T;L^2(\Omega)),\,u_{\rm ini} \in H^{2\im}(\Omega)$ & $\partial_{t}u \in L^{\infty}(0,T;L^{2}(\Omega))\,\cap\,L^2(0,T;V) $ \\ \hline
     \multirow{2}{*}{$({\rm d})$}
     &
     \multirow{2}{*}{$f \in H^1(0,T;H^{\im}(\Omega)),\,u_{\rm ini} \in H^{2\im}(\Omega)$}
     &
     $\partial_{tt}u \in L^{2}(0,T;L^2(\Omega)), \,\partial_{t}u \in L^{\infty}(0,T;V)$\\
     \cline{3-3}
     &
     &
     $\partial_{t}u \in L^2(0,T;H^{2\im-s}(\Omega))$ \\ \hline 
    \end{tabular}
    \end{table}
\medskip \noindent Here $\sigma \in (0,1]$ is the index of ellipticity such that $\im-\sigma \leq s \le \im$. 
\end{theorem}

\begin{theorem}[Best approximation property and weaker Sobolev norm error estimates]\label{first_approximation}
    Suppose the hypotheses \textnormal{\textbf {(H.B)}}(a)-(b), \textnormal{\textbf{(H.C)}}, $({\rm{H}}.1)-({\rm{H}}.4)$, the interpolation property $\mathrm{(I.1)}$, the companion property $\mathrm{(J.1)}$ \,in Table~{\rm{\ref{tab:interpolation_properties}}},\,{\rm\ref{tab:companion_properties}}, \, and\, ${(\rm D.O)}$ in Table~{\rm\ref{tab:transfer_operators_def}}. Then the following hold:
    
    \medskip 
    \noindent $(\mathrm{a})$ There exists $\mathrm{C}_{\mathrm{qo}} >0$ such that 
    \begin{align*}
        \|u-R_{h}u\|_{h} \leq \mathrm{C}_{\mathrm{qo}} \,\trinorm{u-I_{\rm nc}u}_{\mathrm{pw}}.
    \end{align*}
    $(\mathrm{b})$ Assume the interpolation estimates $({\rm I.3})-({\rm I.}4)$, the companion estimates $({\rm J.2}),({\rm J.}4)$, and $(\mathrm{H}.3)$ from Table~{\rm\ref{tab:interpolation_properties}},~{\rm\ref{tab:companion_properties}}, and {\rm\ref{tab:Approximation properties}} respectively. Then for $\im - \sigma \leq s \leq \im$ with some constant $\sigma \in (0,1]$, it holds
    \begin{align*}
        \norm{u - R_{h}u}_{H^{s}(\mathcal{J})} \lesssim h^{\im-s} \|u-R_{h}u\|_{h}.
    \end{align*}
\end{theorem}

\begin{corollary}[Asymptotic convergence rate]\label{convergence rate}
    Suppose that $u \in V\, \cap\, H^{\im+\sigma}(\Omega)$ solves \eqref{weak} with $\im -\sigma \le\, s\leq \im$  where $\sigma \in (0,1].$  Then it follows 
    \begin{align*}
        \|u-R_{h}u\|&_{h} \lesssim h^{\sigma} \norm{u}_{H^{\im+\sigma}(\Omega)} \,\,~ \mathrm{and}\\
        \|u-R_{h}u\|& \leq \norm{u-R_{h}u}_{H^{\im-\sigma}(\mathcal{T})} \lesssim\, h^{\sigma} \|u-R_{h}u\|_{h} \lesssim h^{2\sigma} \norm{u}_{H^{\im+\sigma}(\Omega)}.
    \end{align*} 
\end{corollary}
 \begin{theorem}[Error estimates for semidiscrete solution]\label{semidiscrete_error}
    Suppose $u(\bullet,t)$ (resp. $u_{h}(\bullet,t))$ solves \eqref{weak}\,(resp. \eqref{semidiscrete}), $u_{\rm ini} \in V,$ and the assumptions of Theorem~\ref{first_approximation}. Then for $ 0 \leq t \leq T$ and $\sigma \in (0,1],$ the following hold
    \begin{align*}
        \mathrm{(i)}  \|u(\bullet,t)-u_{h}(\bullet,t)\| \lesssim \begin{cases}
              h^{\min \{1,2\sigma\}}\,\,\mbox{for}\,\,\im=1,\\
              h^{2\sigma}\,\,~~~~~~~~~~~\mbox{for}\,\,\im=2.
         \end{cases}
        \,\,\mathrm{and}\,\,\mathrm{(ii)}\,\|u(\bullet,t)-u_{h}(\bullet,t)\|_{h} \lesssim \begin{cases}
             h^{\min \{1,\sigma\}}\,\, \mbox{for}\,\, \im=1,\\
             h^{\sigma} \,\,~~~~~~~~~~~~~~~~\mbox{for}\,\,\im=2.
         \end{cases}
    \end{align*}
\end{theorem}

\begin{theorem}[Error estimates for fully discrete solution]\label{fully_discrete_error}
    Let $u_{\rm ini} \in H^{2\im}(\Omega)\,\,\mbox{and}\,\,f \in H^1(0,T;H^{-s}(\Omega))\cup H^1(0,T;H^{\im}(\Omega))$. Suppose $u(\bullet,t_n)$ (resp. $u_{h}^n)$ solves \eqref{weak}\,(resp. \eqref{fully_discrete}). For $\tau <1$ and $0 \leq n \leq N \,( 0 <  t_{n} \leq T)$ and $\sigma \in (0,1]$, the following error estimates hold.
    \begin{align}
        &\mathrm{(i)}\, \|u(\bullet,t_n)-u_{h}^{n} \| \lesssim \,\begin{cases}
        h^{\min \{1,2\sigma\}} + \tau(\|\partial_{tt}u_{h}\|_{L^2(0,T;L^2(\Omega))} +\|f\|_{H^1(0,T;H^{-s}(\Omega))})~~\mbox{for}\,\,\im=1,\\
        h^{2\sigma}+\tau(\|\partial_{tt}u_{h}\|_{L^2(0,T;L^2(\Omega))} +\|f\|_{H^1(0,T;H^{-s}(\Omega))})\,\,~~~~~~~~~~~\mbox{for}\,\,\im=2,
    \end{cases}\\
    &\mathrm{(ii)}\, \|u(\bullet,t_{n})-u_{h}^n\|_{h} \lesssim \,\begin{cases}
             h^{\min \{1,\sigma\}}+\tau(\|\partial_{tt}u_{h}\|_{L^2(0,T;L^2(\Omega))} +\|f\|_{H^1(0,T;H^{-s}(\Omega))})~~\mbox{for}~\im=1,\\
             h^{\sigma}+ \tau(\|\partial_{tt}u_{h}\|_{L^2(0,T;L^2(\Omega))} +\|f\|_{H^1(0,T;H^{-s}(\Omega))})\,\,~~~~~~~~~~~~\mbox{for}~\im=2.
         \end{cases}
    \end{align}
\end{theorem}

\begin{figure}[h]
\centering
\caption{Main theorems in this article and their interdependences}
\label{fig_main_theorems}
\includegraphics[width=10cm]{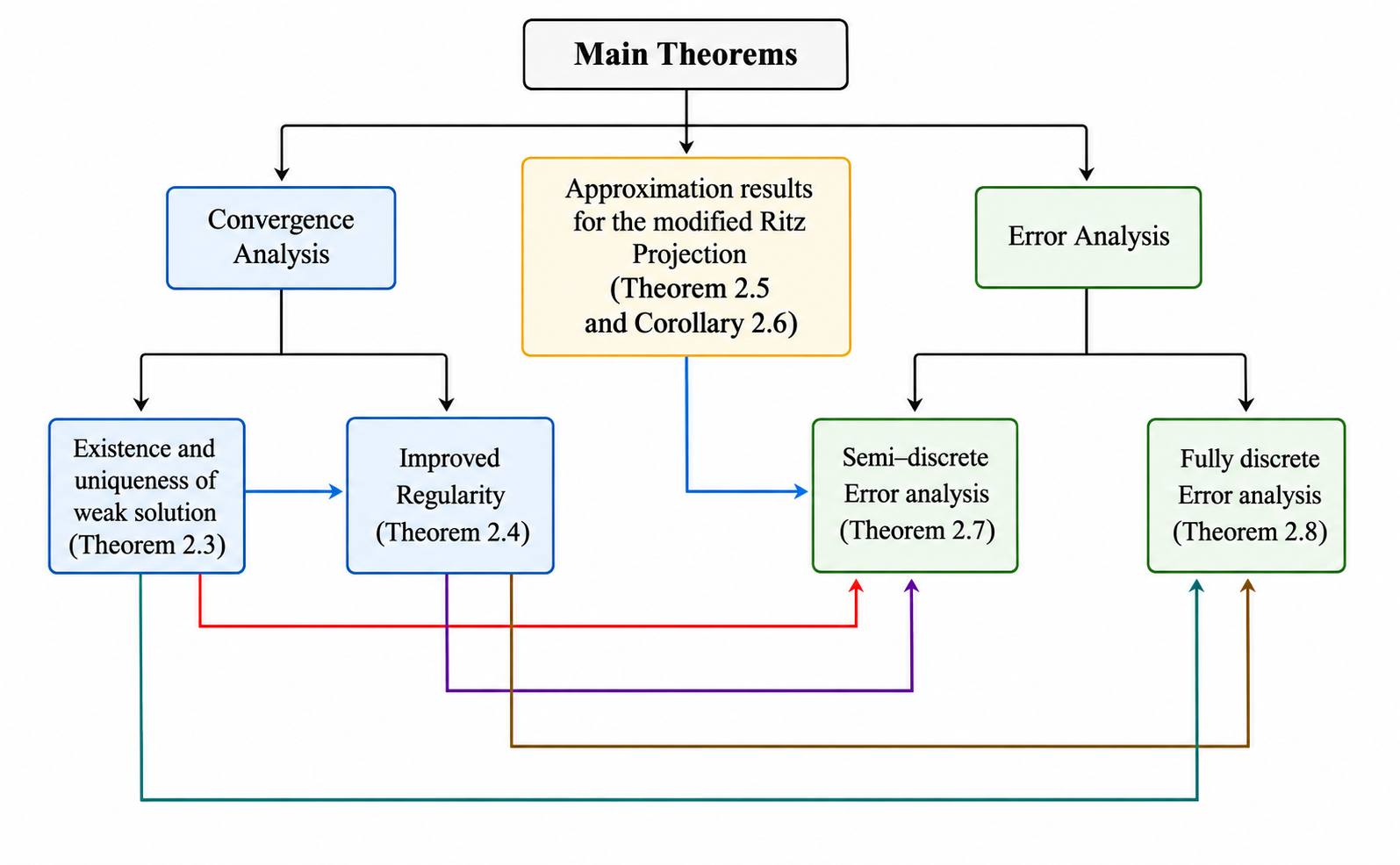}
\end{figure}

 \medskip 
 \noindent A compact representation of the results and their inter dependence (through dash--dot lines) in this article are presented in Figure~\ref{fig_main_theorems}.

 \medskip
 \noindent \emph{Interconnection between the main results.} In this article, the existence and uniqueness of the weak solution of the $\im$--harmonic problem in Theorem~\ref{existence} is the foundational result which is further used to establish the existence and uniqueness of semidiscrete and fully discrete solutions. The uniform bounds for the weak solution and associated stability results are stated in \eqref{uniform_bounds_for_weak_solution}, \eqref{temporal_regularity}, and Theorem~\ref{stability of semidiscrete solution}. Based on this, the improved regularity for both space and time is established in Theorem~\ref{regu} for an initial condition and source term of sufficient regularity with the application of elliptic regularity. The associated results originated from improved regularity, such as $\partial_{tt}u \in L^2(0,T;L^{2}(\Omega))$ is applied in the fully discrete error analysis.  The abstract interpolation and companion operator error estimates are  applied (see Theorem~\ref{first_approximation}) to derive the projection error $\|u-R_{h}u\|$ for the modified Ritz projection. These approximation results are employed in the semidiscrete error analysis in Theorem~\ref{semidiscrete_error}. Furthermore, the semidiscrete error estimates are used to establish fully discrete error estimates stated in Theorem~\ref{fully_discrete_error}.\\

 \section{Convergence analysis}\label{sec:convergence_analysis}
 This section discusses the existence, uniqueness, and regularity of the weak solution of the \eqref{eqn:main_PDE} in the sense of Definition~\ref{def_of_weak_solution}. 

 \medskip 
\noindent \textit{Proof of Theorem~\ref{existence}}\,\, \textit{Step 1. (finite dimensional approximation.)} Theorem~\ref{basis} guarantees an orthonormal basis $(\varphi_{i})_{i \ge 1} \,\mathrm{of}\,\, L^2(\Omega)$. Since $(\varphi_i)_{i \ge 1}$ are eigenfunctions of the strongly elliptic operator  $\mathcal{L}= (-1)^{\im}\Delta^{\im}$, it also forms an orthogonal basis of $V$. Let $V_n \subset V$ be the finite dimensional subspace spanned by $(\varphi_{i})_{1 \le i \le n}.$ We seek a solution of the form $u_n(\bullet,t) = \sum_{i=1}^{n} \alpha_i(t) \varphi_i(\bullet) \in V_n$ where $(\alpha_{i})_{1\leq i \leq n}$ are absolutely continuous such that it satisfies 
\begin{equation}\label{weak1}
    (\partial_{t} u_n, \varphi_i) +a(u_n, \varphi_i) = \langle f,\varphi_i\rangle\quad  \text{for all} \,\, 1 \le i \le n,
\end{equation}
and the initial condition $u_n(\bullet,0)= \pi_n u_{\rm ini}$, where $\pi_n : V \rightarrow V_n$ is the orthogonal projection. Thus, the local existence and uniqueness of the solution to \eqref{weak1} follows from the Picard--Lindel$\ddot{\rm o}$f theorem (see Theorem~\ref{picard}). The global existence is guaranteed by the a priori uniform bounds that follows next.

\medskip 
\noindent \emph{\textit{Step 2. (discrete energy estimates)}} Setting $\varphi_i=u_n \in V_{n}$ in \eqref{weak1} implies,
\begin{equation*}
    \dfrac{1}{2} \frac{\mathrm{d}}{\mathrm{d}t} \|u_n\|^2 + \|\mathrm{D}^{\im}u_n\|^2 = \langle f,u_n\rangle  .
\end{equation*}
Since $||\mathrm{D}^{\im} u_n||= \norm{u_n}_{V}$, an integration of the last displayed equation over $(0,T)$ shows 
\begin{equation*}
    \dfrac{1}{2} \|u_n\|^2+ \int_{0}^{T} \norm{u_n}^2_{V}\, \mathrm{d}t \leq  \int_{0}^{T}\|f(\bullet,t)\|_{H^{-s}(\Omega)} \|u_n\|_{H^s_{0}(\Omega)} \,\mathrm{d}t +\dfrac{1}{2} \|\pi_n u_{\rm ini}\|^2,
\end{equation*}
where continuity of $f(\bullet,t) \in H^{-s}(\Omega)$ is in the last step. The Young's inequality (see \eqref{YE}) and $\|\pi_n u_{\rm ini}\| \leq\, \|u_{\rm ini}\|$ show
\begin{equation*}
    \dfrac{1}{2} \|u_n\|^2+ \int_{0}^{T} \norm{u_n}^2_{V} \,\mathrm{d}t \leq  \frac{1}{2\varepsilon} \int_{0}^{T} \|f(\bullet,t)\|^2_{H^{-s}(\Omega)} \,\mathrm{d} t + \frac{\varepsilon}{2} \int_{0}^{T} \|u_n\|^2_{H^{s}_{0}(\Omega)} \,\mathrm{d}t + \frac{1}{2} \|u_{\rm ini}\|^2.
\end{equation*}
This and $\|\bullet\|_{H^{s}_{0}(\Omega)} \leq\, {\rm C}_{s}\norm{\bullet}_{V}$ from Lemma~\ref{inclusion_result} reveal
\begin{align*}
     \dfrac{1}{2} \|u_n\|^2+ \left(1-\frac{\varepsilon {\rm C}_{s}^2}{2}\right)\int_{0}^{T} \norm{u_n}^2_{V} \,\mathrm{d}t &\leq  \frac{1}{2\varepsilon} \int_{0}^{T} \|f(\bullet,t)\|^2_{H^{-s}(\Omega)}\, \mathrm{d} t + \frac{1}{2} \|u_{\rm ini}\|^2.
\end{align*}

\medskip
\noindent  The last displayed equation implies 
\begin{align}\label{uniform_bounds_for_weak_solution}
    \frac{1}{2} \|u_n\|^2 + \int_{0}^{T} \norm{u_n}^2_{V} \, {\rm d}t \lesssim \, \|f\|^2_{L^2(0,T;H^{-s}(\Omega))} + \|u_{\rm ini}\|^2 
\end{align}
for a sufficiently small choice of $\varepsilon.$ Therefore $(u_n)_{n \geq 1} \subseteq L^{\infty}(0,T;L^2(\Omega)) \cap L^2(0,T;V) $ is uniformly bounded with the upper bound $\|f\|^2_{L^2(0,T;H^{-s}(\Omega))}+ \|u_{\rm ini}\|^2.$

\medskip 
\noindent \emph{Step 3. (temporal regularity)} 
Fix any $v \in V$ with $\norm{v}_{V} \leq 1$ such that $v=v_1+v_2$, where $v_1 \in V_{n}$  and $v_2\in V_{n}^{\perp} \, \,\text{for all}\,\, 1\le i\le n $. 
Since $v_1 \in \mbox{span}(\varphi_{i})_{1\leq i \leq n},$ the linearity of \eqref{weak1} implies
\begin{equation}\label{finite system}
    (\partial_{t}u_n, v_1)+a(u_n, v_1) = \langle f(\bullet,t),v_1 \rangle.
\end{equation}
Since $\partial_{t}u_{n}(\bullet,t) = \sum_{i=1}^{n} \alpha_{i}^{\prime}(t)\varphi_{i} \in V_{n}$, it follows 
\begin{equation}\label{action}
    \langle \partial_{t}u_n,v\rangle= (\partial_{t}u_n,v)=(\partial_{t} u_n, v_1)+ (\partial_{t}u_n,v_2)=(\partial_{t}u_n, v_1)
\end{equation}
with $(\partial_{t} u_n, v_2)=0$ by the orthogonality in the last step. The relations \eqref{finite system} and \eqref{action} reveal
\begin{equation}
    \langle \partial_{t} u_n, v\rangle = \langle f(\bullet,t),v_1 \rangle- a(u_n,v_1) .
\end{equation}
Take supremum over $v \in V$ with $\norm{v}_{V} \leq 1$ in the last displayed equation to arrive at
\begin{align}\label{pre_temporal_bound}
    \|\partial_{t}u_n\|_{V^{\ast}} \lesssim \|f(\bullet,t)\|_{H^{-s}(\Omega)} + \norm{u_n}_{V} ,
\end{align}
where  $\|v\|_{H^{s}_{0}(\Omega)} \lesssim \norm{v}_{V}$ from Lemma~\ref{inclusion_result} is used in the last step.
An integration of \eqref{pre_temporal_bound} over temporal domain $(0,T)$ yields
\begin{equation}\label{Timebound}
    \int_{0}^{T} \|\partial_t u_n\|^2_{V^{\ast}}\, {\rm d} t \lesssim \,\|f\|^2_{L^2(0,T;H^{-s}(\Omega))} + \|u_n\|^2_{L^2(0,T;V)}.
\end{equation}
Since RHS of the last displayed inequality is independent of $n$, pass the limit $n$ to infinity to obtain  
\begin{align}\label{temporal_regularity}
    \int_{0}^{T} \|\partial_{t}u\|^2_{V^{\ast}}\, \mathrm{d} t \lesssim 1
\end{align}
which concludes the  proof of $\partial_{t}u \in L^2(0,T;V^{\ast}).$

\medskip 
\noindent \emph{Step 4. (compactness)} The uniform estimates for $(u_n)_{n \geq 1}$ establish the existences of a subsequence $(u_n)_{n \geq 1}$ and a function $u \in L^{\infty}(0,T;L^2(\Omega)) \cap L^2(0,T;V)\,\,\text{and}\,\, \partial_{t}u \in L^2(0,T;V^{\ast})$ such that 
\begin{subequations}
    \begin{gather}
        \label{weak_compactness} u_n \rightharpoonup u \, \, \mathrm{weakly} - \star \, \mathrm{in}\,\, L^{\infty}(0,T;L^2(\Omega)),\quad\,\,\,u_n \rightharpoonup u\,\,  \mathrm{weakly} \, \mathrm{in} \,\, L^2(0,T;V),\\
     \label{weak_compactness_1}\text{and}\,\, \partial_{t}u_n \rightharpoonup  \partial_t u \,\,  \mathrm{weakly} \,\mathrm{in}\,\, L^2(0,T;V^{\ast}).
    \end{gather}
\end{subequations}

\medskip 
\noindent \emph{Step 5. (convergence and existence)}
Fix an integer $N$ and choose a function $v \in C^1([0,T];V)$ of the form 
\begin{equation}\label{test}
    v(t)=\sum_{i=1}^{N} \alpha_{i}(t) \varphi_{i},
\end{equation}
where $(\alpha_{i})_{1 \leq i \leq N}$ are smooth functions. Multiply \eqref{weak1} by $\alpha_{i}(t)$, sum over $1 \leq i \leq N$ and integrate the resulting equation to arrive at 
\begin{equation}
    \int_{0}^{T} (\partial_{t}u_n,v) \, \mathrm{d}t + \int_{0}^{T} a(u_n,v) \, \mathrm{d}t = \int_{0}^{T} \langle f,v\rangle  \, \mathrm{d}t.
\end{equation}
Convergence of $\int_{0}^{T}(\partial_{t}u_{n},v)\,{\rm d}t \,\,\text{to} \,\int_{0}^{T}\langle\partial_{t}u,v \rangle\,{\rm d}t $ is followed from \eqref{weak_compactness_1}. The weak convergence in \eqref{weak_compactness} also implies the convergence of $\int_{0}^{T}a(u_{n},v) \,{\rm d} t \,\,\text{to} \int_{0}^{T} a(u,v)\,{\rm d}t$. These convergences reveal
\begin{equation}
    \int_{0}^{T} \langle\partial_t u,v\rangle + a(u,v) \, \mathrm{d} t= \int_{0}^{T} \langle f,v\rangle \,\mathrm{d}t.
\end{equation}
Since the test functions of the form \eqref{test} are dense in $L^2(0,T;V)$ the last displayed equality holds for all functions $v \in L^2(0,T;V)$. Hence in particular 
\begin{equation}
    \langle \partial_t u,v \rangle +a(u,v) = \langle f,v\rangle  \,\, \text{for all}\,\, v \in V\,\,\text{and almost every}\,\, t \in (0,T).
\end{equation}

\medskip 
\noindent \emph{Step 6. (initial condition).}
The last displayed equation implies
\begin{align*}
    \int_{0}^{T} \langle \partial_{t} u,v \rangle\, \mathrm{d}t +\int_{0}^{T} a(u,v) \, \mathrm{d} t = \int_{0}^{T} \langle f,v\rangle \, \mathrm{d}t.
\end{align*}
Choose $v \in C^{\infty}(0,T;V)$ such $v(\bullet,T)=0$ as test function. An integration by parts on the first term of the preceding equation shows 
\begin{align}\label{initial_1}
    -\int_{0}^{T} \langle u,\partial_t v\rangle \, \mathrm{d}t +\int_{0}^{T} a(u,v) \, \mathrm{d}t = \int_{0}^{T} \langle f,v\rangle  \mathrm{d}t + \langle u(\bullet,0),v(\bullet,0) \rangle.
\end{align}
Since $u \in L^2(0,T;V)$ and $\partial_t u \in L^2(0,T;V^{\ast})$, an application of Lions--Magenes lemma (see Theorem~\ref{Lions-Magenes}) implies that $u \in C([0,T];L^2(\Omega)).$ Thus, the trace $u(\bullet,0)\in L^2(\Omega)$ is well defined. Therefore, it follows 
\begin{align}\label{initial_2}
     -\int_{0}^{T} \langle u,\partial_t v\rangle \, \mathrm{d}t +\int_{0}^{T} a(u,v) \, \mathrm{d}t = \int_{0}^{T} \langle f,v\rangle  \mathrm{d}t + ( u(\bullet,0),v(\bullet,0)).
\end{align}
The weak formulation \eqref{weak} in the finite dimensional space $V_n$ reads as
\begin{align*}
    \int_{0}^{T} (\partial_{t} u_n,v_n)\, \mathrm{d}t +\int_{0}^{T} a(u_n,v_n) \, \mathrm{d}t = \int_{0}^{T} \langle f,v_n \rangle  \, \mathrm{d}t.
\end{align*}
Apply integration by parts and convergence results from \eqref{weak_compactness}-\eqref{weak_compactness_1} lead to
\begin{align}\label{initial_3}
    -\int_{0}^{T} (u,\partial_t v)\, \mathrm{d}t + \int_{0}^{T} a(u,v) \, \mathrm{d}t = \int_{0}^{T} \langle f,v\rangle\, \mathrm{d}t + ( u_{\rm ini}(\bullet),v(\bullet,0)).
\end{align}
Therefore, \eqref{initial_2} and \eqref{initial_3} reveal 
$(u(\bullet,0)-u_{\rm ini}(\bullet),v(\bullet,0))=0\,\,\text{for all}\,\, v(\bullet,0)\in V.$ Since $v(\bullet,0)$ is arbitrary, it shows  $u(\bullet,0)=u_{\rm ini}$.\\

\medskip 
\noindent \emph{Step 7. (uniqueness).}
Suppose $u_1$ and $u_2$ are two solution of the  system~\eqref{weak1}. Then, $w=u_1-u_2$ satisfies
\begin{align*}
         \int_{0}^{T}( \partial _t w,v)\;\mathrm{d}t+\int_{0}^{T}a(u,v)\,\mathrm{d}t=0
\end{align*}
for all $v \in L^2(0,T;V)$. Proof of uniqueness of the weak solution follows from the choice $v = w$ with the observation that $(\partial_{t}w,w) = \frac{1}{2} \frac{\rm d}{{\rm d}{t}} \|w\|^2$ and subsequent integration.

\medskip 
\noindent \textit{Proof of Theorem~\ref{regu}.$({\rm a})$} Define the Lyapunov energy functional $\mathscr{E} : V \rightarrow \mathbb{R}$ by 
\begin{align}\label{energy_functional}
    \mathscr{E}(v)= \frac{1}{2}a(v,v) -\langle f(\bullet,t),v\rangle.
\end{align}
Differentiate the above functional with respect to $t$, to arrive at 
\begin{equation}\label{diff}
    \dfrac{\mathrm{d}}{\mathrm{d}t} \mathscr{E}(u_n(\bullet,t)) = a(u_n,\partial_{t}u_n)-\langle\partial_t f(\bullet,t),u_n\rangle - \langle f(\bullet,t),\partial_t u_n \rangle.
\end{equation}
Multiply \eqref{weak1} with $\alpha^{\prime}_{i}(t)$ and sum it over $i$ to obtain
\begin{equation}\label{diff1}
    \|\partial_t u_n\|^2+ a (u_n,\partial_t u_n)- \langle f(\bullet,t), \partial_t u_n \rangle =0.
\end{equation}
From  \eqref{diff} and \eqref{diff1}, it follows 
\begin{equation*}
    \frac{\mathrm{d}}{\mathrm{d}t} \mathscr{E}(u_n(\bullet,t)) +\|\partial_t u_n\|^2+ \langle \partial_t f(\bullet,t),u_n\rangle =0.
\end{equation*}
Integrate the last displayed equation over $(0,t)$ for $ t \in (0,T)$  to obtain 
\begin{align*}
    \mathscr{E}(u_n(\bullet,t))+ \int_{0}^{t} \|\partial_t u_n\|^2 \,\mathrm{d} \tilde{t}   = \mathscr{E}(\pi_n u_{\rm ini})  - \int_{0}^{t} \langle \partial_{t}f(\bullet,t),u_{n}\rangle\, {\rm d}\tilde{t}.
\end{align*}
This, \eqref{energy_functional} and a Young's inequality on $\langle \partial_{t}f(\bullet,t),u_n\rangle$ reveal 
\begin{align*}
    \frac{1}{2}a(u_n,u_n)+\int_{0}^{t}\|\partial_t u_n \|^2 {\rm d} \tilde{t}  = \frac{1}{2} a(\pi_n u_{\rm ini},\pi_n u_{\rm ini})+\frac{1}{2} \int_{0}^{t}&\|\partial_{t}f\|_{V^{\ast}}^2 {\rm d} \tilde{t}
    + \frac{1}{
    2}\int_0^{t} \|u_n\|^2_{V}\, {\rm d}\tilde{t}\\
    &+\,_{H^{-s}(\Omega)}\langle f(\bullet,t),u_n-\pi_n u_{\rm ini} \rangle_{H^{s}_{0}(\Omega)}.
\end{align*}
Since $a(\pi_n u_{\rm ini},\pi_n u_{\rm ini})= \|\mathrm{D}^{\rm m}(\pi_n u_{\rm ini})\|^2=\|\pi_n u_{\rm ini}\|^2_{V} \leq \|u_{\rm ini}\|^2_{V}$, the last displayed equation supplies 
\begin{align}\label{bound1}
   \frac{1}{2}a(u
   _n.u_n)+ \int_{0}^{t}\|\partial_t u_n \|^2\,{\rm d} \tilde{t} \lesssim \,\|u_{\rm ini}\|^2_{V} +&\|\partial_{t}f\|^2_{L^2(0,T;V^{\ast})} +\|u
   _n\|^2_{L^2(0,T;V)} \nonumber\\
   +&\frac{1
   }{2\varepsilon} \|f(\bullet,t)\|^2_{H^{-s}(\Omega)} + \frac{\varepsilon}{2} \|u_n-\pi_nu_{\rm ini}\|^2_{H^{s}_
   {0}(\Omega)},
\end{align}
wherein \eqref{uniform_bounds_for_weak_solution}, a Cauchy inequality and a Young's inequality with $ 0 <\varepsilon <1$ are used in the last step. This, an embedding $V \hookrightarrow H^{s}_{0}(\Omega)$  for $0 \leq \, s\leq {\im}$ and sufficiently small choice of $\varepsilon$  yield
\begin{align}\label{bound_2}
   \|u_n\|^2_{V} +\int_{0}^{t} \|\partial_{t} u_n\|^2 \mathrm{d} \tilde{t} \lesssim\,\, & \|u_{\rm ini}\|^2_{V} + \|f\|^2_{L^{\infty}(0,T;H^{-s}(\Omega))}+\|\partial_{t}f\|^2_{L^2(0,T;V^{\ast})} +\|u_n\|^2_{L^2(0,T;V)},
\end{align}
\medskip Since RHS of the last displayed inequality is independent of $n$, pass the limit $n \rightarrow \infty$ with \eqref{uniform_bounds_for_weak_solution} reveals
\begin{equation}\label{final_temporal_bound}
    \|u\|^2_{V}+ \int_{0}^{t} \|\partial_{t}u\|^2 \mathrm{d}\tilde{t} \lesssim 1.
\end{equation}
which shows  $ u \in L^{\infty}(0,T;V)\,\,\text{and}\,\,\partial_{t}u \in L^2(0,T;L^{2}(\Omega)).$

\begin{remark}\label{general_temporal_bound}
   The spatio--temporal regularity of $\partial_{t}u$ which is $\partial_{t}u \in L^2(0,T;H^{-s}(\Omega))$ is directly followed from a natural embedding $L^2(\Omega) \hookrightarrow H^{-s}(\Omega)\,\,\text{for}\,\, s>0.$
\end{remark}

\medskip
\noindent \emph{Proof of Theorem~\ref{regu}.$({\rm b})$}
The elliptic regularity result (see~\cite[Section 4]{Carsten_m_Harmonic}) for the weak solution of the $\im-$harmonic equation $(-1)^{\im}\Delta^{\im} u = F$ for $F \in H^{-s}(\Omega)$ reads 
\begin{equation}\label{REGU}
    \norm{u}_{H^{2\im-s}(\Omega)} \leq \mathrm{C}_{\mathrm{reg}}(s) \|F\|_{H^{-s}(\Omega)}, \quad \im - \sigma\leq s\le \im ,
\end{equation}
where $\mathrm{C}_{\mathrm{reg}}(s)$ is a constant depends on domain $\Omega$ and ellipticity index $\sigma$. This and $F = f(\bullet,t)- \partial_{t}u$ in \eqref{REGU} lead to
\begin{align}\label{main_ellip_regularity_result}
    \norm{u}_{H^{2\im-s}(\Omega)} \leq \mathrm{C}_{\mathrm{reg}}(s)\, \| f(\bullet,t)-\partial_{t}u\|_{H^{-s}(\Omega)}.
\end{align}
A use of a triangle inequality and integration over $(0,t)$ and Remark~\ref{general_temporal_bound} yield 
\begin{equation}
    \int_{0}^{t} \norm{u}^2_{H^{2\im-s}(\Omega)}\, \mathrm{d} \tilde{t}  \lesssim\, \mathrm{C}_{\mathrm{reg}}(s)^2\left(\int_{0}^{t}\|f(\bullet,t)\|^2_{H^{-s}(\Omega)} \,\mathrm{d} \tilde{t} + \int_{0}^{t} \|\partial_{t}u\|^2_{H^{-s}(\Omega)}\,\mathrm{d} \tilde{t} \right) \lesssim 1
\end{equation}
 This concludes the proof of $u \in L^2(0,T;H^{2\im -s}(\Omega)).$

 \begin{remark}[Compatibility condition]
     We need some compatibility conditions to establish further regularity results which play crucial role in semidiscrete error analysis. 
     \begin{enumerate}
         \item For $u_{\rm ini} \in V \cap H^{2\im}(\Omega)$ and $f \in H^1(0,T;L^2(\Omega))$, define 
         \begin{align*}
             h_0 =(-1)^{\im}\Delta^{\im} u + f(\bullet,0).
         \end{align*}
         Now $f \in H^{1}(0,T;L^2(\Omega))$ which means $f\,\,\mbox{and}\,\, \partial_{t}f \in L^2(0,T;L^2(\Omega))$, it follows from Lions--Magenes lemma (see Theorem~\ref{Lions-Magenes}) that $f \in C([0,T];L^2(\Omega))$. This implies $f(\bullet,0) \in L^2(\Omega)$ is well defined in trace sense. This and $(-1)^{\im}\Delta^{\im} u_{\rm ini} \in L^2(\Omega)$ make $h_0 \in L^2(\Omega).$
         \item For $u_{\rm ini} \in V \cap H^{2\im}(\Omega)$ and  $f \in H^1(0,T;H^{\im}(\Omega))$, define
         \begin{align*}
             h_1= \nabla^{\im} ((-1)^{\im}\Delta^{\im}u_{\rm ini}) + \nabla^{\im}f(\bullet,0).
         \end{align*}
     \end{enumerate}
 \end{remark}

\medskip 
\noindent \emph{Proof of Theorem~\ref{regu}.$({\rm c})$} Differentiate \eqref{weak1} with respect to $t$ and multiply by $ \alpha^{\prime}_{i}(t)$ to arrive at 
\begin{equation}
     (\partial_{tt}u_{n},\alpha^{\prime}_{i}(t)\varphi_{i}) + a(\partial_{t}u_{n}, \alpha^{\prime}_{i}(t)\varphi_{i})- ( \partial_{t}f,\alpha^{\prime}_{i}(t)\varphi_{i})  =0 \,\,\text{for all}\,\, i=1,2, \ldots, n
\end{equation}
Sum the last displayed equation from $i=1$ to $i=n$ and integrate over $(0,t)$ to arrive at
\begin{align}
    \frac{1}{2} \|\partial_{t}u_{n}\|^2 + \int_{0}^{t} a(\partial_{t}u_{n},\partial_{t}u_{n}) \,\mathrm{d} \tilde{t}= \int_{0}^{t} \,( \partial_{t}f, \partial_{t}u_{n})\,\mathrm{d} \tilde{t}+ \frac{1}{2}\|\partial_{t}u_n(\bullet,0)\|^2
\end{align}
with $\partial_{t}u_n = \sum_{i=1}^{n} \alpha_i^{\prime}(t) \varphi_{i}$ and the identity $(\partial_{tt} u_n,\partial_{t}u_n)= \frac{1}{2}\frac{\rm d}{{\rm d}t}\|\partial_{t}u_n\|^2$ are used in the last step.
An application of a Cauchy inequality and a Young's inequality on $(\partial_{t}f,\partial_{t}u_{n})$ leads to
\begin{align}\label{pre_estimate_first_order_temporal_bound}
     \bigg(\frac{1-\varepsilon}{2}\bigg)\,\|\partial_{t}u_{n}\|^2+ \int_{0}^{t} \norm{\partial_{t}u_{n}}_{V}^2\, \mathrm{d}\tilde{t} \le\,   \frac{1}{2\varepsilon}\|\partial_{t}f\|^2_{L^2(0,T;L^2(\Omega))} +\frac{1}{2}\|\partial_{t}u_n(\bullet,0)\|^2.
\end{align}
To estimate $\|\partial_{t}u_n(\bullet,0)\|^2$, plug \,$t=0, \alpha_{i}= \partial_{t}u_n(\bullet,0)$ in \eqref{weak1} and apply a Cauchy inequality and Young's inequality to obtain 
\begin{align}\label{temporal_trace_estimate}
    \|\partial_{t}u_n(\bullet,0)\|^2 \lesssim\, \|u_{\rm ini}\|^2_{H^{2\im}(\Omega)} + \|f(\bullet,0)\|^2 \lesssim\, 1, 
\end{align}
where $f \in H^1(0,T;L^2(\Omega))$ and $u_{\rm ini} \in H^{2\im}(\Omega)$ used in the last step.\\
Choose $0 <\varepsilon <1$, so that the LHS of the \eqref{pre_estimate_first_order_temporal_bound} is positive. This, \eqref{temporal_trace_estimate} and passing the limit $n$ to infinity on either side of \eqref{pre_estimate_first_order_temporal_bound} reveal
\begin{equation}\label{first_order_temporal_bound}
    \|\partial_{t}u\|^2 +\int_{0}^{t} \norm{\partial_{t}u}^2_{V} \,\mathrm{d}\tilde{t} \lesssim\, 1
\end{equation}
with $f\in H^1(0,T;L^{2}(\Omega))$ in the last step. This concludes that 
\begin{align*}
    \partial_{t}u \in L^{\infty}(0,T;L^2(\Omega)) \cap L^2(0,T;V).
\end{align*}
The proof of $t\|\partial_{t}u\|^2\lesssim 1$ also follows from \eqref{first_order_temporal_bound}.\\

\medskip
\noindent \emph{Proof of Theorem~\ref{regu}.$({\rm d})$} Differentiate \eqref{weak1} with respect to $t$ and multiply it with $\alpha_{i}^{\prime \prime}(t)$ and take sum over $i$ to arrive at 
\begin{equation*}
    \|\partial_{tt}u_{n}\|^2  + a(\partial_{t}u_{n},\partial_{tt}u_{n}) = (\partial_{t}f(\bullet,t),\partial_{tt}u_{n}).
\end{equation*}
Apply a Cauchy and a Young's inequality on $(\partial_{t}f(\bullet,t),\partial_{tt}u_{n})$ to obtain
\begin{align}
    \frac{1}{2}\|\partial_{tt}u_{n}\|^2+ \frac{1}{2}\dfrac{\rm d}{{\rm d}t} a(\partial_{t}u_{n},\partial_{t}u_{n}) \leq \, \dfrac{1}{2}\|\partial_{t}f(\bullet,t)\|^2.
\end{align}
 An application of $\partial_{t}f\in L^2(0,T;L^2(\Omega))$, an integration of the last displayed inequality over $(0,t)$ reveal 
\begin{align}\label{double_temporal_derivative_estimate}
    \int_{0}^{t} \|\partial_{tt}u_n\|^2 \, {\rm d}\tilde{t} + a(\partial_{t}u_n,\partial_{t}u_n) \lesssim \, \|\partial_{t}f\|^2_{L^2(0,T;L^2(\Omega))} +a(\partial_{t}u_n(\bullet,0),\partial_{t}u_n(\bullet,0)).
\end{align}
 Apply continuity to the last term of \eqref{double_temporal_derivative_estimate}, it follows that
\begin{align*}
    a(\partial_{t}u_n(\bullet,0),\partial_{t}u_n(\bullet,0))\lesssim \, \norm{\partial_{t}u_n(\bullet,0)}^2_{V}=\|\partial_{t} \nabla^{\im} u_n(\bullet,0)\|^2 \lesssim\, \norm{u_{\rm ini}}^2_{H^{2\im}(\Omega)} + \|\nabla^{\im}f(\bullet,0)\|^2 \lesssim\,1.
\end{align*}
RHS of \eqref{double_temporal_derivative_estimate} being independent of $n$, pass down the limit $n\to \infty$ to arrive at
\begin{align}\label{important_bound_for_fully_discrete}
    \int_{0}^{t} \|\partial_{tt}u\|^2 \, {\rm d} \tilde{t} + \|\partial_{t}u\|^2_{V} \lesssim \,1.
\end{align}
This concludes the proof of $\partial_{tt}u \in L^2(0,T;L^2(\Omega))$ with $\partial_{t}u \in L^{\infty}(0,T;V)$.

\medskip 
\noindent An application of the elliptic regularity of the weak solution of $\im$-harmonic equation with $F=\partial_{t}f(\bullet,t)-\partial_{tt}u$ and a triangle inequality reveal
\begin{align}\label{pre_result_first_derivative_regu}
    \|\partial_{t}u\|^2_{H^{2\im-s}(\Omega)} \le\, {\rm C}_{\rm reg}(s)^2\,\|\partial_{t}f(\bullet,t)-\partial_{tt}u\|^2_{H^{-s}(\Omega)}\lesssim \, {\rm C}_{\rm reg}(s)^2 (\|\partial_{t}f(\bullet,t)\|^2 + \|\partial_{tt}u\|^2)
\end{align}
with $\|\bullet\|_{H^{-s}(\Omega)} \lesssim \, \|\bullet\|$ used in the end.
An integration of the last displayed inequality over the temporal domain $(0,t)$ shows 
\begin{align}\label{first_derivative_first_regu_bound}
    \int_{0}^{t} \|\partial_{t}u\|^2_{H^{2\im-s}(\Omega)} \,{\rm d} \tilde{t}\lesssim\, \|\partial_{t}f\|^2_{L^2(0,T;L^2(\Omega))} + \|\partial_{tt}u\|^2_{L^2(0,T;L^2(\Omega))} \lesssim 1.
\end{align}
This concludes the proof of $\partial_{t}u \in L^2(0,T;H^{2\im-s}(\Omega)).$
As a consequence $\int_{0}^{t} \tilde{t}\,\|\partial_{t}u\|^2_{H^{2\im-s}(\Omega)}\, {\rm d} \tilde{t} \lesssim1$ also follows from \eqref{first_derivative_first_regu_bound}.

\section{Approximation results for the modified Ritz projection}\label{sec:error_analysis}

\medskip 
\noindent \emph{Proof of Theorem~\ref{first_approximation}.$(\mathrm{a})$}\,\, For clarity the proof consists of three steps: a key identity is derived in Step 1, the control of terms in \eqref{Key} is established in Step 2, and lastly, error control with respect to energy norm is proved in Step 3.\\\\
\medskip 
\noindent \emph{Step 1.(Key identity)} Let $e_h= I_{h} I_{\rm nc}u -R_{h} u \in V_{h}$ denotes the discrete approximation of the error $u-u_{h}.$ Then \eqref{ritz} and \eqref{relation_between_bilinear_form} lead to
\begin{equation}\label{key_1}
    a_{h}(e_{h},e_{h})= a_{h}(I_{h} I_{\rm nc} u -R_{h} u, e_{h})= a_{h}(I_{h}I_{\rm nc}u,e_{h})-a(u,Qe_{h})=a_{h}(I_{h}I_{\rm nc}u,e_{h})-a_{\mathrm{pw}}(u,Qe_{h}).
\end{equation}
With \eqref{bilinear} the preceding equation decomposes as 
\begin{align}\label{decomposition}
    a_{h}(e_h,e_h)&= a_{\mathrm{pw}}(I_{h}I_{\rm nc}u,e_{h})+b_{h}(I_{h} I_{\rm nc} u,e_{h})+c_{h}(I_{h}I_{\rm nc} u, e_{h})- a_{\mathrm{pw}}(u,Qe_{h})+a_{\mathrm{pw}}(u,e_{h})-a_{\mathrm{pw}}(u,e_{h}) \nonumber\\
    &= a_{\mathrm{pw}}(I_{h}I_{\rm nc} u-u,e_{h}) +a_{\mathrm{pw}}(u,(1-Q)e_{h})+b_{h}(I_{h} I_{\rm nc} u,e_{h})+c_{h}(I_{h}I_{\rm nc} u, e_{h}).
\end{align}

\medskip \noindent The second term in RHS of the last displayed equation can be expressed as 
\begin{align}\label{second_term}
    a_{\mathrm{pw}}(u,(1-Q)e_{h})&=a_{\mathrm{pw}}(u-I_{\rm nc}u,(1-Q)e_{h})+a_{\mathrm{pw}}(I_{\rm nc} u, (1-Q)e_{h}) \nonumber\\
    &=a_{\mathrm{pw}}((1-I_{\rm nc})u,(1-Q)e_{h})+ a_{\mathrm{pw}}(I_{\rm nc}u,(1-I_{\rm nc})e_{h}),
\end{align}
where $a_{\mathrm{pw}}(I_{\rm nc}u,(I_{\rm nc}-Q)e_{h}) =0$ is used in the last step with the help of $\mathrm{(I.1)}$ and $\rm{(J.1)}$. Similarly, the third term in RHS of \eqref{decomposition} can be expressed as 
\begin{align}\label{third_term}
    b_{h}(I_{h}I_{\rm nc}u,e_{h})&=b_{h}((I_{h}-1)I_{\rm nc}u,e_{h})+b_{h}(I_{\rm nc}u,e_{h})\nonumber\\
    &= b_{h}((I_{h}-1)I_{\rm nc}u,e_{h})+b_{h}(I_{\rm nc}u,(1-I_{\rm nc})e_{h})+b
    _{h}(I_{\rm nc}u,I_{\rm nc}e_{h})\nonumber\\
    &= b_{h}((I_{h}-1)I_{\rm nc}u,e_{h})+b_{h}(I_{\rm nc}u,(1-I_{\rm nc})e_{h}),
\end{align}
where  $\mathrm{(H.2)}$ is used in the last step. Therefore a combination of \eqref{second_term} and \eqref{third_term} transforms \eqref{decomposition} to
\begin{align}\label{Key}
    a_{h}(e_{h},e_{h})= a_{\mathrm{pw}}(I_{h}I_{\rm nc} u -u,e_{h})&+a_{\mathrm{pw}}((1-I_{\rm nc})u,(1-Q)e_{h})+ (a_{\mathrm{pw}}+b_{h})(I_{\rm nc}u,(1-I_{\rm nc})e_{h})\nonumber\\
    &~~~~~~~~~~~~~~~~~~~~~~~~~~~~~~~~~~~~~~~+b_{h}((I_{h}-1)I_{\rm nc}u,e_{h})+c_{h}(I_{h}I_{\rm nc}u,e_{h})
\end{align}
which is the key identity.\\

\medskip 
\noindent \emph{Step 2. (Control the terms in \eqref{Key})} The terms in RHS of the Key identity \eqref{Key} is controlled in Table~\ref{tab:control_of_key_identity}.
 
\begin{table}[H]
    \centering
    \small
    \caption{\textbf{Control of the terms in Key identity}}
    \vspace{-4pt}
    \label{tab:control_of_key_identity}
    \renewcommand{\arraystretch}{1}
    \resizebox{\textwidth}{!}{
    \begin{tabular}{|c|c|c|}
    \hline 
    Terms & Reasoning & Upper bound\\ \hline 
    $a_{\mathrm{pw}}(I_{h}I_{\rm nc}u-u,e_{h})$ & \eqref{basic_bound_piecewise_bilinear_form},\textbf{(H.B)}(a), \textbf{(H.B)}(b) & $\apwcontinuity \bigg(\|(I_{h}-1)I_{\rm nc}u\|_{h}+ \trinorm{(1-I_{\rm nc})u}_{\mathrm{pw}} \bigg) \|e_{h}\|_{h}$ \\ \hline
    $a_{\mathrm{pw}}((1-I_{\rm nc})u,(1-Q)e_{h})$  & \eqref{basic_bound_piecewise_bilinear_form},\textbf{(H.B)}(b)  & $\apwcontinuity\,\trinorm{(1-I_{\rm nc})u}_{\rm pw} \, \|1-Q\| \, \|e_{h}\|_{h}$ \\ \hline
    $(a_{\rm pw}+b_{h})(I_{\rm nc}u,(1-I_{\rm nc})e_{h})$ & $\begin{aligned}
        {\rm(H.3)} \,\,&\text{with}\,\,v=u,
        v_{\rm nc}= I_{\rm nc}u,\\
        &w=0,w_{h}=e_{h}
    \end{aligned}$ & $\bpwconsistency\,\trinorm{u-I_{\rm nc}u}_{\rm pw}\,\|e_{h}\|_{h}$ \\ \hline 
    $b_{h}((I_{h}-1)I_{\rm nc}u,e_{h})$  & $\begin{aligned}
    &{\rm(H.1)}\,\,\text{with}\,\, w_{\rm nc}=0,
    w_{h}=e_{h}, \\
    &v_{h}=I_{h}I_{\rm nc}u, v_{\rm nc}=-I_{\rm nc}u
    \end{aligned}$ & $\bpwbound \,\|(1-I_{h})I_{\rm nc}u\|_{h} \,\|e_{h}\|_{h}$ \\ \hline 
     $c_{h}(I_{h}I_{\rm nc}u, e_{h})$  & $\begin{aligned}
    &{\rm(H.4)}\,\, \text{with}\,\, v=u,v_{h}=I_{h}I_{\rm nc}u,
    w=0, \\
    &w_{h}=e_{h}\,; \text{triangle inequality and}\,\,\textbf{(H.B)}(a)\end{aligned}$ & $\cbound \bigg(\trinorm{u-I_{\rm nc}u}_{\rm pw}+ \|(1-I_{h})I_{\rm nc}u\|_{h}\bigg ) \, \|e_{h}\|_{h}$ \\ \hline
    \end{tabular}
    }
\end{table}

\medskip
\noindent \emph{Step 3. (Error bound in energy norm)} An application of \textbf{(H.C)} and the bounds derived in Table~\ref{tab:control_of_key_identity} to \eqref{Key} reveal
\begin{align}\label{approx_error_bound}
    \alpha \|e_{h}\|^2_{h}\leq a_{h}(e_{h},e_{h}) \leq \bigg[\bigg(\apwcontinuity(1+\Lambda_{\rm S})+\bpwconsistency+\cbound \bigg)\trinorm{u-I_{\rm nc}u}&_{\rm pw}+(\apwcontinuity+\bpwbound+\cbound )\nonumber\\
    &\|(1-I_{h})I_{\rm nc}u\|_{h}\bigg] \|e_{h}\|_{h}.
\end{align}
A triangle inequality decomposes projection error $u-R_{h}u$ as
\begin{align*}
    \|u-R_{h}u\|_{h} &= \|u-I_{\rm nc}u+I_{\rm nc}u-I_{h}I_{\rm nc}u+I_{h}I_{\rm nc}u-R_{h}u\|_{h}\\
    & \leq \trinorm{u-I_{\rm nc}u}_{\rm pw}+ \|(1-I_{h})I_{\rm nc}u\|_{h} + \|e_{h}\|_{h} ,
\end{align*}
where  \textbf{(H.B)}(a) is used in the last step.
Apply ${\rm (D.O)}$ from Table~\ref{tab:transfer_operators_def} with $v=u,v_{\rm nc}=I_{\rm nc}u$ to the last displayed inequality and \eqref{approx_error_bound} to obtain
\begin{align}\label{quasi_optimal}
    \|u-R_{h}u\|_{h} \leq\, \mathrm{C}_{\mathrm{qo}}\,\trinorm{(1-I_{\rm nc})u}_{\rm pw},
\end{align}
where \, $\mathrm{C}_{\mathrm{qo}}=\bigg[(1+\Lambda_{\rm h})  +\alpha^{-1} \bigg(\apwcontinuity(1+\Lambda_{\rm S})+\bpwconsistency+\cbound+ \Lambda_{\rm h}(\apwcontinuity+\bpwbound+\cbound )\bigg)\bigg].$ This concludes the proof.\\

\medskip 
\noindent \emph{Proof of Theorem~\ref{first_approximation}.$\rm{(b)}$}\,\,This proof consists of the following steps.

\medskip
\noindent \emph{Step 1\,(duality)} For $\im-\sigma \leq s\leq \im$,\, the duality argument is applied for the exact solution $u \in V$ and the post--processing $\vartheta:= Q R_{h}u \in V$ for the discrete solution $u_{h}\in V_{h}$. Then a corollary of Hahn-Banach theorem shows 
\begin{align}\label{duality}
    \|u-\vartheta\|_{H^{s}(\Omega)} = \sup_{0 \neq F \in H^{-s}(\Omega)} \dfrac{F(u-\vartheta)}{\|F\|_{H^{-s}(\Omega)}} = F(u-\vartheta)
\end{align}
and the supremum is attained for some $F\in H^{-s}(\Omega) \subset V^{\ast}$ with $\|F\|_{H^{-s}(\Omega)} =1.$ This functional $F$ has a unique Riesz representation $z \in V$ such that $F(\bullet)=a(\bullet,z)$ which is defined on the Hilbert space $V$ satisfying $(-1)^{\im} \Delta^{\im} z= F.$ Hence \eqref{duality} implies
\begin{align}\label{riesz_representation}
    \|u-\vartheta\|_{H^{s}(\Omega)}=a(u-\vartheta,z) 
\end{align}
and the elliptic regularity \eqref{REGU} reveals 
\begin{equation}\label{unit_regular}
    \|z\|_{H^{2\im-s}(\Omega)} \leq \mathrm{C}_{\rm reg} (s) \,\,\text{for all} \,\, z \in V \, \cap H^{2\im -s}(\Omega).
\end{equation}
Define $z_{h}= I_{h} I_{\rm nc} z \in V_{h}$ and $\varphi:= Q z_{h} = J I_{\rm nc} z_{h} \in V.$ A substitution of the test function $v_{h}=z_{h}$ in \eqref{ritz} implies 
\begin{align*}
    a_{h}(R_{h}u,z_{h})=a(u,Qz_{h})=a(u,\varphi).
\end{align*}

\medskip
\noindent \emph{Step 2 (Key identity)} \, Use the last displayed result and \eqref{relation_between_bilinear_form} to arrive at
\begin{align}\label{key_2}
    a(u-\vartheta,z)= a(u-\vartheta,z-\varphi)+a(u-\vartheta,\varphi)=a(u-\vartheta,z-\varphi)+a_{h}(R_{h}u,z_{h})-a_{\rm pw}(\vartheta,\varphi).
\end{align}
Decompose $a_h(R_{h}u,z_{h})$ using \eqref{bilinear} to obtain
\begin{align}\label{key_3}
    a_{h}(R_{h}u,z_{h})-a_{\rm pw}(\vartheta, \varphi)
    = a_{\rm pw}(R_{h}u-\vartheta,z_{h})+a_{\rm pw}(\vartheta,z_{h}-\varphi)+b_{h}(R_{h}u,z_{h})+c_{h}(R_{h}u,z_{h}).
\end{align}
Algebra applied to the first two terms in the last displayed equation shows
\begin{align}\label{key_4}
    a_{\rm pw}(R_{h}u-\vartheta,z_{h})+a_{\rm pw}(\vartheta,z_{h}-\varphi)=a_{\rm pw}&(R_{h}u-\vartheta,(1-I_{\rm nc})z_{h})+a_{\rm pw}(R_{h}u-I_{\rm nc}R_{h}u,I_{\rm nc}z_{h}) \nonumber\\
    &+a_{\rm pw}(\vartheta-I_{\rm nc}R_{h}u,z_{h}-\varphi)+a_{\rm pw}(I_{\rm nc}R_{h}u,(1-I_{\rm nc})z_{h}),
\end{align}
where $a_{\rm pw}(I_{\rm nc}R_{h}u-\vartheta,I_{\rm nc}z_{h})=0= a_{\rm pw}(I_{\rm nc}R_{h}u,I_{\rm nc}z_{h}-\varphi)$ using $({\rm I.1)}$ and $({\rm J.}1)$ from Table~\ref{tab:interpolation_properties} and ~\ref{tab:companion_properties}, respectively. Similarly the edge--contribution term from \eqref{key_3} is decomposed as :
\begin{align}\label{key_5}
    b_{h}(R_{h}u,z_{h})=b_{h}((1-I_{\rm nc})R_{h}u,(1-I_{\rm nc})z_{h})+b_{h}((1-I_{\rm nc})R_{h}u,I_{\rm nc}z_{h})+b_{h}(I_{\rm nc}R_{h}u,(1-I_{\rm nc})z_{h})
\end{align}
with $b_{h}(I_{\rm nc}R_{h}u,I_{\rm nc}z_{h})=0$ is used in the last step using $(\mathrm{H}.2)$. Apply \eqref{key_2}, \eqref{key_3}, \eqref{key_4}, \eqref{key_5} to arrive at 
\begin{align}\label{final_key}
    a(u-\vartheta,z)=a&(u-\vartheta,z-\varphi)+(a_{\rm pw}+b_{h})((1-I_{\rm nc})R_{h}u,I_{\rm nc}z_{h})+(a_{\rm pw}+b_{h})(I_{\rm nc}R_{h}u,(1-I_{\rm nc})z_{h})\nonumber\\
    &+a_{\rm pw}(\vartheta-I_{\rm nc}R_{h}u,z_{h}-\varphi)+a_{\rm pw}(R_{h}u-\vartheta,(1-I_{\rm nc})z_{h})+b_{h}((1-I_{\rm nc})R_{h}u,(1-I_{\rm nc})z_{h})\nonumber\\
    &+ c_{h}(R_{h}u,z_{h}),
\end{align}
which is the Key--identity.

\medskip 
\noindent \emph{Step 3 (Control of the Key identity)}\,\, Here the upper bounds for the terms in RHS of \eqref{final_key} are estimated.
\begin{table}[H]
\centering
\caption{\textbf{Control of terms in \eqref{final_key} for weaker-Sobolev norm error estimate}}
\vspace{-4pt}
\label{tab:Control_of_key_identity_weaker_sobolev_0}
\renewcommand{\arraystretch}{1}
\resizebox{\textwidth}{!}{
\begin{tabular}{|c|c|c|c|}
\hline
Terms &  Reasoning & Upper bound & Reference in Table~\ref{tab:Control_of_key_identity_weaker_sobolev}\\ \hline
$a(u-\vartheta,z-\varphi)$ & \eqref{basic_bound_piecewise_bilinear_form},\eqref{relation_between_bilinear_form} & $\apwcontinuity\, \trinorm{u-\vartheta}_{\rm pw}\, \trinorm{z-\varphi}_{\rm pw}$ & $({\rm R.8})$,$({\rm R.9})$ \\ \hline
$(a_{\rm pw}+b_{h})((1-I_{\rm nc})R_{h}u,I_{\rm nc}z_{h})$ & $\begin{aligned}
    \text{symmetricity},\,&{\rm(H.3)}\,\,\text{with}\,\, w_{h}=R_{h}u,v_{\rm nc}=I_{\rm nc}z_{h},\\
    &v=z,w=u\,\, \text{and}\, \textbf{(H.B)}(a)
\end{aligned}$ & $\bpwconsistency\,\|u-R_{h}u\|_{h} \, \|z-I_{\rm nc}z_{h}\|_{h}$ & $({\rm R.2})$  \\ \hline 
$(a_{\rm pw}+b_{h})(I_{\rm nc}R_{h}u,(1-I_{\rm nc})z_{h})$ & $\begin{aligned}
    {\rm(H.3)}\,\,\text{with}\,\,w&=z,v=u,
    v_{\rm nc}=I_{\rm nc}R_{h}u,\\
    &w_{h}=z_{h}; \textbf{(H.B)}(a)
\end{aligned}$ & $\bpwconsistency\,\|u-I_{\rm nc}R_{h}u\|_{h} \, \|z-z_{h}\|_{h}$ &  $({\rm R.1})$,$({\rm R.4})$\\ \hline
$a_{\rm pw}(\vartheta-I_{\rm nc}R_{h}u,z_{h}-\varphi)$ & \eqref{basic_bound_piecewise_bilinear_form}, \textbf{(H.B)}(a) & $\apwcontinuity \,\|\vartheta-I_{\rm nc}R_{h}u\|_{h} \, \|z_{h}-\varphi\|_{h}$ & $({\rm R.5})$,$({\rm R.6})$\\ \hline
$a_{\rm pw}(R_{h}u-\vartheta,(1-I_{\rm nc})z_{h})$ &  \eqref{basic_bound_piecewise_bilinear_form}, \textbf{(H.B)}(b),$({\rm I.3)} \,\text{with}\,v=z,v_h=z_{h}$ & $\apwcontinuity\,\Lambda_{\rm nc}\,\|R_{h}u-\vartheta\|_{h}\,\|z-z_{h}\|_{h}$  & $({\rm R.1})$,$({\rm R.7})$ \\ \hline
$b_{h}((1-I_{\rm nc})R_{h}u,(1-I_{\rm nc})z_{h})$ & $\begin{aligned}
    {\rm(H.1)}\,&\text{with}\,\, v_{h}=R_{h}u,w_{h}=z_{h},v_{\rm nc}=-I_{\rm nc}R_{h}u,\\
    &w_{\rm nc}=-I_{\rm nc}z_{h}\,\text{and}\, ({\rm I.3})\,\text{applied twice}
\end{aligned}$ & $\bpwbound \,\Lambda_{\rm nc}^2\,\|u-R_{h}u\|_{h} \, \|z-z_{h}\|_{h} $ & $({\rm R.1})$ \\ \hline
$c_{h}(R_{h}u,z_{h})$ & $\begin{aligned}
    ({\rm H.4})\,\,\text{with}\,\,&v_{h}=R_{h}u,w_{h}=z_{h},\\
    &v=u,w=z
\end{aligned}$ & $\cbound\, \|(1-R_{h})u\|_{h}\,\|z-z_{h}\|_{h}$  &  $({\rm R.1})$\\ \hline
\end{tabular}
}
\end{table}


\begin{table}[H]
\centering
\caption{\textbf{Final bounds for upper bounds in} Table~\ref{tab:Control_of_key_identity_weaker_sobolev_0}}
\vspace{-4pt}
\label{tab:Control_of_key_identity_weaker_sobolev}
\renewcommand{\arraystretch}{1}
\resizebox{\textwidth}{!}{
\begin{tabular}{|c|c|c|c|c|}
\hline
Rows & Terms & Reasoning/Intermediate bound & Used rows & Final bound \\ \hline
$({\rm R.1})$ & $\|z-z_{h}\|_{h}$ & $\begin{aligned}
    &\text{Triangle inequality},\,\trinorm{(1-I_{\rm nc})z}_{\rm pw} \\&+\|I_{\rm nc}z-z_{h}\|_{h}\,\,
    \text{with}\,\textbf{(H.B)}(a),({\rm D.O})
\end{aligned}$  & -- & $(1+\Lambda_{\rm h})\, \trinorm{(1-I_{\rm nc})z}_{\rm pw}$\\ \hline
$({\rm R.2})$ & $\|z-I_{\rm nc}z_{h}\|_{h}$ &  $\begin{aligned}
    &\text{Triangle inequality},\,\,\|z-z_{h}\|_{h}+\\
    &\|(1-I_{\rm nc})z_{h}\|_{h};\,({\rm I.3})\,\text{with}\,v=z,v_{h}=z_{h},
\end{aligned}$ & $({\rm R.1})$  & $(1+\Lambda_{\rm nc})(1+\Lambda_{\rm h})\, \trinorm{(1-I_{\rm nc})z}_{\rm pw}$\\ \hline
$({\rm R.3})$ & $\|I_{\rm nc}z_{h}-\varphi\|_{h}$ & $\begin{aligned}
    ({\rm J.2})\,\,\text{with}\,\, v=z,v_{\rm nc}=I_{\rm nc}z_{h}
\end{aligned}$& $({\rm R.2})$ & $\Lambda_{\rm J}(1+\Lambda_{\rm nc})(1+\Lambda_{\rm h})\, \trinorm{(1-I_{\rm nc})z}_{\rm pw}$ \\ \hline
$({\rm R.4})$ &  $\|u-I_{\rm nc}R_{h}u\|_{h}$  & $\begin{aligned}
    &\text{Triangle inequality},\,\|u-R_{h}u\|_{h} +\\
    &\|(1-I_{\rm nc})R_{h}u\|_{h};({\rm I.3})\,\text{with}\,v=u,v_{h}=R_{h}u
\end{aligned}$  & -- & $(1+\Lambda_{\rm nc})\|u-R_{h}u\|_{h}$ \\ \hline 
$({\rm R.5})$ & $\|\vartheta-I_{\rm nc}R_{h}u\|_{h}$  & $\begin{aligned}
    &\textbf{(H.B)}(a)\,\text{applied twice and}\,\,({\rm J.2})\\
    &\text{with}\,\,v=u,v_{\rm nc}=I_{\rm nc}R_{h}u 
\end{aligned}$ & $({\rm R.4})$  & $\Lambda_{\rm J}(1+\Lambda_{\rm nc})\|(1-R_{h})u\|_{h}$\\ \hline
$({\rm R.6})$ & $\|z_{h}-\varphi\|_{h}$ & $\begin{aligned}
    &\text{Triangle inequality},\,\|(1-I_{\rm nc})z_{h}\|_{h}+\\
    &\|I_{\rm nc}z_{h}-\varphi\|_{h}; ({\rm I.3)} \,\text{with}\,v=z,v_h=z_{h}
\end{aligned}$&  $({\rm R.1})$,$({\rm R.3})$& $(\Lambda_{\rm nc}+\Lambda_{\rm J}(1+\Lambda_{\rm nc}))(1+\Lambda_{\rm h})\, \trinorm{(1-I_{\rm nc})z}_{\rm pw}$\\ \hline
$({\rm R.7})$ & $\|R_{h}u-\vartheta\|_{h}$ & $\begin{aligned}
    &\text{Triangle inequality},\,\|(1-I_{\rm nc})R_{h}u\|_{h} + \\
    &\|\vartheta-I_{\rm nc}R_{h}u\|_{h};({\rm I.3)} \,\text{with}\,v=u,v_{h}=R_{h}u
\end{aligned}$ & $({\rm R.5)}$ & $(\Lambda_{\rm nc}+\Lambda_{\rm J}(1+\Lambda_{\rm nc}))\,\|(1-R_{h})u\|_{h}$  \\ \hline

 $({\rm R.8})$&  $\trinorm{u-\vartheta}_{\rm pw}$ & $\begin{aligned}
     &\text{Triangle inequality},
     \,\|u-R_{h}u\|_{h}+\\
     &\|R_{h}u-\vartheta\|_{h}\,\,\text{with}\,(\textbf{H.B})(b)
 \end{aligned}$ & $({\rm R.7})$ & $(1+\Lambda_{\rm nc})(1+\Lambda_{\rm J})\,\|(1-R_{h})u\|_{h}$ \\ \hline
 $({\rm R.9})$ & $ \trinorm{z-\varphi}_{\rm pw}$ & $\begin{aligned}
     &\text{Triangle inequality},\,\trinorm{z-I_{\rm nc}z_{h}}_{\rm pw} +\\
     &\trinorm{(1-J)I_{\rm nc}z_{h}}_{\rm pw}; ({\rm J.2)}\,\text{with}\,\,v=z,v_{\rm nc}=I_{\rm nc}z_{h}
 \end{aligned}$ &  $({\rm R.2})$ & $(1+\Lambda_{\rm J}) (1+\Lambda_{\rm nc})(1+\Lambda_{\rm h})\trinorm{(1-I_{\rm nc})z}_{\rm pw}$ \\ \hline
\end{tabular}
}
\end{table}

\medskip \noindent A combination of all final bounds from Table~\ref{tab:Control_of_key_identity_weaker_sobolev} for the terms in third column of Table~\ref{tab:Control_of_key_identity_weaker_sobolev_0} leads to
\begin{align}\label{key_identity_bound}
    a(u-\vartheta,z) \leq \mathcal{M}\,\|(1-R_{h})u\|_{h}\, \trinorm{(1-I_{\rm nc})z}_{\rm pw}, 
\end{align}
where
\begin{align*}
    \mathcal{M}= &\,\apwcontinuity\, (1+\Lambda_{\rm nc})^2(1+\Lambda_{\rm J})^2+ 2\,\bpwconsistency\, (1+\Lambda_{\rm nc})(1+\Lambda_{\rm h})+\apwcontinuity\,\Lambda_{\rm J}(1+\Lambda_{\rm nc})(1+\Lambda_{\rm h})(\Lambda_{\rm nc}+\Lambda_{\rm J}(1+\Lambda_{\rm nc}))\\
    &+\apwcontinuity\, \Lambda_{\rm nc} (1+\Lambda_{\rm h}) (\Lambda_{\rm nc}+\Lambda_{\rm J}(1+\Lambda_{\rm nc}))+\bpwbound \, \Lambda_{\rm nc}^2 (1+\Lambda_{\rm h}) + \cbound (1+\Lambda_{\rm h}).
\end{align*}

\medskip 
\noindent \emph{Step 4 (Weaker Sobolev norm error estimates)}
Apply  $\mathrm{(I.4)}$ from Table~\ref{tab:interpolation_properties} and \eqref{unit_regular} so that the dual solution $z$ satisfies  
\begin{align}
     \trinorm{(1-I_{\rm nc})z}_{\rm pw} \leq \mathrm{C}_{\rm int}(s) h^{\im -s} \mathrm{C}_{\rm reg}(s)\,\, \text{for} \,\,\im-\sigma\leq s\leq \im.
\end{align}
The last displayed estimate with \eqref{key_identity_bound}, \eqref{riesz_representation} reveals 
\begin{align}\label{error_bw_exact_and_preprocessed}
    \|u-\vartheta\|_{H^{s}(\Omega)} \leq \, \mathcal{M}\,\mathrm{C}_{\rm int}(s) h^{\im -s} \mathrm{C}_{\rm reg}(s) \,\|(1-R_{h})u\|_{h}.
\end{align}
Apply $\mathrm{(J.4)}$ from Table~\ref{tab:companion_properties}  with  $\im-\sigma\leq s\leq \im$ to arrive at  
\begin{equation}\label{preprocessed_weaker_sobolev_norm}
    \|\vartheta-R_{h}u\|_{H^{s}(\mathcal{T})}= \|(1-JI_{\rm nc})R_{h}u\|_{H^{s}(\mathcal{J})} \leq \mathrm{C}_{\rm c}(s)h^{\im -s} \|u-R_{h}u\|_{h}.
\end{equation}
Since $\norm{u-\vartheta}_{H^{s}(\mathcal{T})} \leq \|u-\vartheta\|_{H^{s}(\Omega)}$ (see \cite{Neela3}), a triangle inequality, \eqref{error_bw_exact_and_preprocessed}, and \eqref{preprocessed_weaker_sobolev_norm} reveal 
\begin{align*}
    \norm{(1-R_{h})u}_{H^{s}(\mathcal{T)}} \lesssim h^{\im -s} \|(1-R_{h})u\|_{h},
\end{align*}
where the constant depends on $\mathcal{M}, \mathrm{C}_{\rm int}(s), \mathrm{C}_{\rm c}(s), \mathrm{C}_{\rm reg}(s).$

\medskip
\noindent \emph{Proof of Corollary~\ref{convergence rate}.} Theorem~\ref{first_approximation}.$\mathrm{(a)}$ and $(\mathrm{I}.4)$ conclude the proof.

\section{Semidiscrete error analysis}\label{sec:semidiscrete_analysis}
In this section a priori error estimate for the semidiscrete scheme \eqref{semidiscrete} are established. Since $V_{h}$ is a finite dimensional space and \eqref{semidiscrete} forms a system of ordinary differential equations for each fixed time $ t \in (0,T],$ Picard--Lindel${\rm\ddot{o}}$f theorem guarantees the existence of the local unique solution in an interval $(0,t^{\star})$ for some $ t^{\star}>0$. Further, a priori bound in Theorem~\ref{stability of semidiscrete solution} and analytical continuation arguments establish the global existence and uniqueness of the solution. 
\begin{theorem}[stability of semidiscrete solution] \label{stability of semidiscrete solution}
    Suppose $u_{0h} \in V_{h},f\in L^{\infty}(0,T;V^{\ast})$ and $\partial_{t}f \in L^2(0,T;V^{\ast})$. The solution $u_{h}(\bullet,t) \in V_{h}$ of the semidiscrete problem \eqref{semidiscrete} satisfies 
    \begin{align*}
        ({\rm a})\,\, \|u_{h}\|^2_{h}+\int_0^{t} \|\partial_{t}u_{h}\|^2\,{\rm d}\tilde{t}\lesssim \,\,\bigg(\|u_{0h}\|^2_{h} +  \|f\|^2_{L^{\infty}(0,T;V^{\ast})}+ \|\partial_{t}f\|^2_{L^2(0,T;V^{\ast})} \bigg)\,\exp({T}),
    \end{align*}
    Moreover, if $u_{0h} \in V_{h} \cap H^{2\im}(\mathcal{T})$ with $f\in H^1(0,T;H^{\im}(\Omega))$, then 
    \begin{align*}
        ({\rm b})\, 
        \int_{0}^{t} \,\|\partial_{\tilde{t}\tilde{t}}u_{h}(\bullet,t)\|^2\, {\rm d}\tilde{t} \lesssim 1.
    \end{align*}
    
\end{theorem}
\medskip
\noindent \emph{Proof of ~\ref{stability of semidiscrete solution}.(${\rm a)}$} Define an energy functional $\mathscr{E}: V_{h} \rightarrow \mathbb{R}$ by 
\begin{align}\label{energy_0}
    \mathscr{E}(v_{h})= \dfrac{1}{2} a_{h}(v_{h},v_{h})- \langle f,Qv_{h}\rangle\,\, \text{for all}\,\, v_{h} \in V_{h}.
\end{align}
Differentiate \eqref{energy_0} with respect to $t$ to arrive at 
\begin{equation}\label{energy_1}
    \dfrac{\rm d}{{\rm d}t} \mathscr{E}(u_{h}) = a_{h}(u_{h},\partial_{t}u_{h})- \langle f,Q(\partial_{t}u_{h})\rangle-\langle \partial_{t}f,Qu_{h}\rangle.
\end{equation}
A use of $v_{h}= \partial_{t}u_{h}$ in \eqref{semidiscrete} follows that 
\begin{align}\label{energy_2}
    \|\partial_{t}u_{h}\|^2 +a_{h}(u_{h},\partial_{t}u_{h})= \langle f,Q(\partial_{t}u_{h})\rangle.
\end{align}
Then \eqref{energy_1} and \eqref{energy_2} imply 
\begin{align}
    \dfrac{\rm d}{{\rm d}t} \mathscr{E}(u_{h})+\|\partial_{t}u_{h}\|^2+\langle \partial_{t}f,Qu_{h}\rangle =0.
\end{align}
An integration of the last equation over $(0,t)$ reveals
\begin{align}\label{energy_3}
    \mathscr{E}(u_{h}(\bullet,t))+ \int_0^{t} \|\partial_{t}u_{h}\|^2\,{\rm d}\tilde{t}+\int_{0}^{t}\langle \partial_{t}f,Qu_{h}\rangle \, {\rm d}\tilde{t} =\mathscr{E}(u_{0h}).
\end{align}
From \eqref{energy_0}, it follows 
\begin{equation}
     \dfrac{1}{2} a_{h}(u_{h},u_{h})- \langle f,Qu_{h}\rangle +\int_0^{t} \|\partial_{t}u_{h}\|^2\,{\rm d}\tilde{t}\le \,  \dfrac{1}{2} a_{h}(u_{0h},u_{0h})- \langle f,Qu_{0h} \rangle +\frac{1}{2} \int_{0}^{t} \|\partial_{t}f\|^2_{V^{\ast}} \,{\rm d}\tilde{t} + \frac{1}{2}\int_{0}^{t} \norm{Qu_{h}}^2_{V} \, {\rm d}\tilde{t}
\end{equation}
with a Cauchy and a Young's inequality used in the last term.
An application of \textbf{(H.C)} and \textbf{(H.D)} in the last displayed inequality supplies 
\begin{align*}
    \dfrac{1}{2}\alpha \|u_{h}\|^2_{h}+\int_0^{t} \|\partial_{t}u_{h}\|^2\,{\rm d}\tilde{t} \leq \, \dfrac{1}{2} M \|u_{0h}\|^2_{h}+ \|f(\bullet,t)\|_{V^{\ast}}\,\|Q(u_{h}-u_{0h})\|_{V} +\|\partial_{t}f\|^2_{L^2(0,T;V^{\ast})} +\int_{0}^{t} \norm{Qu_{h}}^2_{V} \, {\rm d}\tilde{t},
\end{align*}
where a Cauchy inequality is used in the last step. Apply a Young's inequality with a sufficiently small choice of $\varepsilon$, a triangle inequality, and the lifting bound $\norm{Qu_{h}}_{V} \lesssim\, \|u_{h}\|_{h}$ to arrive at 
\begin{align}
    \|u_{h}\|^2_{h}+\int_0^{t} \|\partial_{t}u_{h}\|^2\,{\rm d}\tilde{t}\lesssim \,\,\|u_{0h}\|^2_{h} +  \|f\|^2_{L^{\infty}(0,T;V^{\ast})}+ \|\partial_{t}f\|^2_{L^2(0,T;V^{\ast})}+ \int_{0}^{t} \|u_{h}\|^2_{h} \,{\rm d}\tilde{t}.
\end{align}
An application of Gronwall's inequality yields 
\begin{align*}
    \|u_{h}\|^2_{h}+\int_0^{t} \|\partial_{t}u_{h}\|^2\,{\rm d}\tilde{t}\lesssim \,\,\bigg(\|u_{0h}\|^2_{h} +  \|f\|^2_{L^{\infty}(0,T;V^{\ast})}+ \|\partial_{t}f\|^2_{L^2(0,T;V^{\ast})} \bigg)\,\exp({T}),
\end{align*}

\medskip \noindent where the constant absorbed into $\lesssim$ depends on constants in the coercivity and continuity of discrete bilinear form, Young's inequality, and lifting bound which are independent of mesh  size.
\begin{remark}
    Here the bound of smoother operator is derived using Lemma 4.3 of \cite{Remesan} that is
    \begin{align*}
        \norm{Qu_{h}}_{V} \lesssim \,\trinorm{Qu_{h}}_{\rm pw} \lesssim \trinorm{(1-Q)u_{h}}_{\rm pw} + \trinorm{u_{h}}_{\rm pw} 
    \end{align*}
    where a triangle inequality is used in the last step. A choice of $v=0, v_{\rm nc} = u_{h}$ in $({\rm J}.4)$ shows $\trinorm{(1-Q)u_{h}} _{\rm pw} \lesssim\, \|u_{h}\|_{h}$. This with \textbf{(H.B)}(b) concludes the claim.
\end{remark}

\medskip
\noindent The proof of the part ${(\rm b)}$ is exactly similar to  \eqref{important_bound_for_fully_discrete}. Therefore it is skipped.

\medskip 
\noindent The error $u-u_{h}$ can be split as
\begin{align}\label{error_split}
    e=u-u_{h}= \rho+ \theta 
\end{align}
where $\rho := u-R_{h}u~~ \text{and}~~ \theta= R_{h}u-u_{h}$.

\medskip \noindent The estimate for $\rho$ is already discussed in Corollary~\ref{convergence rate} and proved in Section~\ref{sec:error_analysis}. Here, 
we only focus on controlling $\theta$.

\begin{lemma}[Key identity for error analysis]\label{key_for_error_analysis}
    Suppose $u$ (resp.$u_{h})$ solves \eqref{weak} (resp. \eqref{semidiscrete}). Then for all $v_{h} \in V_{h}$
    \begin{equation}\label{second_key_identity}
        ( \partial_{t}\theta, v_{h}) +a_{h}(\theta,v_{h})=(\partial_{t}u,(1-Q)v_{h})-( \partial_{t}\rho,v_{h}).
    \end{equation}
\end{lemma}
\begin{proof}
Put $v=u$ in \eqref{ritz} to arrive at 
\begin{align*}
     a_{h}(\theta,v_{h})+a_{h}(u_{h},v_{h})&= a(u,Qv_{h})
\end{align*}
An application of the semidiscrete scheme \eqref{semidiscrete} to the last displayed equation leads to
\begin{equation}\label{duality_pairing_absorption}
    a_{h}(\theta,v_{h})+ \langle f,Qv_{h} \rangle-(\partial_{t}u_{h},v_{h})= a(u,Qv_{h})= \langle f,Qv_{h}\rangle-\langle \partial_{t}u,Qv_{h}\rangle,
\end{equation}
where $v=Qv_{h}$ is applied in the main weak formulation \eqref{weak}.
Then we have 
\begin{equation}\label{a_new_identity}
    a_{h}(\theta,v_{h})-(\partial_{t}u_{h},v_{h})= -\langle \partial_{t}u,Qv_{h}\rangle.
\end{equation}
Differentiate \eqref{error_split} to obtain 
$\partial_{t}u_{h}=\partial_{t}u-\partial_{t}\rho - \partial_{t} \theta$. This transforms \eqref{a_new_identity} to 
\begin{equation}
    (\partial_{t}\theta,v_{h})+a_{h}(\theta,v_{h})=(\partial_{t}u,(1-Q)v_{h})-(\partial_{t}\rho,v_{h}),
\end{equation}
where the duality pairing in the last term of \eqref{duality_pairing_absorption} turns into $L^2$ inner product as $V\hookrightarrow L^2(\Omega)$ and $\partial_{t}u \in L^2(0,T;L^2(\Omega))\,\,(\mbox{see}\,$\eqref{first_order_temporal_bound}).
\end{proof}

\begin{theorem}[Estimates for $\theta$] \label{second_approximation}
    Suppose $u$ (resp. $u_{h})$ solves \eqref{weak} (resp. \eqref{semidiscrete}) and $u_{\rm ini} \in V.$ Then for $ 0 \leq t \leq T$ and $\sigma \in (0,1]$, it holds 
    \begin{align*}
        \mathrm{(i)} \, \|R_{h}u-u_{h}\| \lesssim\,\begin{cases}
             h^{\min \{1,2\sigma\}}\,\,\mbox{for}\,\,\im=1,\\
             h^{2\sigma}\quad~~~~~~~~\mbox{for}\,\, \im=2.
         \end{cases}\,\,\, \mathrm{and} \,\,\, \mathrm{(ii)} \,\|R_{h}u-u_{h}\|_{h} \lesssim \,  \begin{cases}
             h^{\min \{1,2\sigma\}}\,\,\mbox{for}\,\,\im=1,\\
             h^{2\sigma}\quad~~~~~~~~\mbox{for}\,\, \im=2.
         \end{cases}
    \end{align*}
\end{theorem}

\medskip 
\noindent \emph{Proof of Theorem~\ref{second_approximation}.$\mathrm{(i)}$}\,\, The proof consists of following three steps.\\

\medskip
\noindent \emph{Step 1 (energy estimate for $\theta$).} Put $v_
{h}=t\theta$ in \eqref{second_key_identity} to obtain 
\begin{align*}
    ( \partial_{t}\theta,t\theta )+ t\,a_{h}(\theta,\theta)= t((\partial_{t}u, (1-Q)\theta)-(\partial_{t}\rho, \theta)).
\end{align*} 
Apply the identity $(\partial_{t}\theta, t \theta)= \frac{1}{2}\frac{\rm d}{\rm dt} t\, \|\theta\|^2 - \frac{1}{2} \|\theta\|^2$ and a Young's inequality with $\epsilon_1 >0$ leading to $(\partial_{t}\rho,\theta) \leq \epsilon_1 \|\partial_{t}\rho\|^2 + \epsilon^{-1}_{1} \|\theta\|^2$ and a Cauchy-Schwarz inequality leads to 
\begin{align}\label{interim_bound_1}
    \dfrac{1}{2} \dfrac{\rm d}{\rm dt} t\, \|\theta\|^2 + ta_{h}(\theta,\theta) \leq (\frac{1}{2}+ t\epsilon_1^{-1})\,\|\theta\|^2 + t(\epsilon_1 \|\partial_{t}\rho\|^2 + \|\partial_{t}u\|_{L^{2}(\mathcal{T})}\, \|\theta-Q\theta\|_{L^{2}(\mathcal{T})} ).
\end{align}

\noindent \emph{Step 2\,(Interim bound for \eqref{interim_bound_1}.} From $\mathrm{(J.4)}$ of Table~\ref{tab:companion_properties}  it follows  
\begin{equation}\label{important_companion_estimate}
    \|(1-Q)\theta\|_{L^{2}(\mathcal{T})}\lesssim\, h^{\im}\|\theta\|_{h}\lesssim h^{\im} a_{h}(\theta,\theta)^{\frac{1}{2}},
\end{equation}
where \eqref{coercivity} is used in the last step. This with a Young's inequality reveal
\begin{align}\label{interim_bound}
    t \,\|\partial_{t}u\|_{L^{2}(\mathcal{T})}\, \|\theta-Q\theta\|_{L^{2}(\mathcal{T})} \lesssim t\,\|\partial_{t}u\|\,h^{\im} a_{h}(\theta,\theta)^{\frac{1}{2}} \lesssim &\, \dfrac{(t\|\partial_{t}u\|^2)\, h^{2 \im}}{2} +  \dfrac{ta_{h}(\theta,\theta)}{2}\\
    \lesssim& \,\dfrac{ h^{2\im}}{2} + \dfrac{t\, a_{h}(\theta,\theta)}{2},
\end{align}
where $t \|\partial_{t}u\|^2 \lesssim 1$ in the last step. Therefore \eqref{interim_bound_1} becomes
\begin{align}\label{interim_bound_2}
    \dfrac{\rm d}{\rm dt} t \|\theta\|^2 + 2t a_{h}(\theta,\theta) \lesssim (1+2t \epsilon_1^{-1}) \|\theta\|^2 + h^{2\im} + t\epsilon_1 \|\partial_{t}\rho\|^2 .
\end{align}
Apply Corollary~\ref{convergence rate} for the estimates of $\rho$ to obtain
\begin{align*}
    t \epsilon_1 \|\partial_t \rho\|^2 \lesssim \,t\epsilon_1 h^{4 \sigma} \norm{\partial_t u}^2_{H^{\im+\sigma}(\Omega)}.
\end{align*}
An integration of the above inequality over $(0,t)$ and an application of $\int_{0}^{t} \tilde{t} \norm{\partial_t u}^2_{H^{\im+\sigma}(\Omega)} \, {\rm d} \tilde{t} \lesssim 1$  yield 
\begin{align*}
    \int_{0}^{t} \epsilon_1 \tilde{t} \|\partial_t \rho\|^2 \, {\rm d}\tilde{t} \lesssim \epsilon_1 h^{4\sigma}.
\end{align*}
Integrate \eqref{interim_bound_2} over $(0,t)$ and apply the last displayed inequality to arrive at 
\begin{align*}
    t \|\theta\|^2 + \int_{0}^{t} 2\,\tilde{t} a_{h}(\theta,\theta) \, {\rm d}\tilde{t} \lesssim \int_{0}^{t} (1+2\tilde{t} \epsilon_1^{-1})\, \|\theta\|^2 \, {\rm d}\tilde{t} + th^{2\im} + \epsilon_1 h^{4\sigma}
\end{align*}

\noindent \emph{Step 3 (Gronwall's inequality).} 
The last displayed inequality shows
\begin{align}\label{interim_bound_3}
    \|\theta\|^2 \lesssim t^{-1}\int_{0}^{t} (1+2\tilde{t} \epsilon_1^{-1})\, \|\theta\|^2 {\rm d}\tilde{t} + h^{2\im} + t^{-1}\epsilon_1 h^{4\sigma}.
\end{align}
Set $\epsilon_1=t$ and observe $\frac{\tilde{t}}{t} <1$. So it controls the term $2\tilde{t} \epsilon_1^{-1}$ by $2.$ This bound and \eqref{interim_bound_3} lead to 
\begin{equation*}
    \|\theta\|^2 \lesssim t^{-1} \int_{0}^{t}  \|\theta\|^2 {\rm d\tilde{t}} + h^{2\im} + h^{4\sigma} .
\end{equation*}
Therefore an application of Gronwall's inequality shows 
\begin{align}\label{approxiamtion_error_1}
    \|\theta\|^2 \leq \mathcal{C} (h^{2\im} + h^{4\sigma}) \,\, \text{for all}\,\, t >0,
\end{align}
where $\mathcal{C}$ is a constant depends upon constants from the estimates of Theorem~\ref{regu}. This and $h \leq {\rm C}_{\Omega}$ conclude the proof. \\

\medskip \noindent For the case $\im=1$, 
\begin{align}
    \|\theta\| \lesssim \, \begin{cases}
              h^{2\sigma}\,\,\mbox{for}\,\, 0 < \sigma \leq \frac{1}{2},\\
              h\,\, ~~~~\mbox{for}\,\, \frac{1}{2} \leq \sigma \leq 1.
         \end{cases}
\end{align}
Therefore, the final estimate is as follows
     \begin{align}\label{new_estimate_for_theta}
         \|\theta\| \lesssim\, \begin{cases}
             h^{\min \{1,2\sigma\}}\,\,\mbox{for}\,\,\im=1,\\
             h^{2\sigma}\quad~~~~~~~~\mbox{for}\,\, \im=2.
         \end{cases}
     \end{align}

\medskip
\noindent \emph{Proof of Theorem~\ref{second_approximation}. $\mathrm{(ii)}$ }
This proof also consists of three following steps.\\

\medskip
\noindent \emph{Step 1.} Put $v_{h} = t\partial_{t}\theta$ in \eqref{second_key_identity} to arrive at 
\begin{align}\label{third_new_identity}
    t \|\partial_{t} \theta\|^2 + a_{h} (\theta, t \partial_{t}\theta)= t((\partial_{t}u,(1-Q)\partial_{t}\theta)-(\partial_{t}\rho,\partial_{t}\theta)).
\end{align}
Now the symmetry of $a_{h}(\bullet,\bullet)$ and algebra lead to 
\begin{align*}
    \dfrac{\rm d}{\rm dt} (t a_{h}(\theta,\theta))&= \,a_{h}(\theta,\theta) + 2 a_{h}(\theta,t\partial_{t}\theta)\,\, \mathrm{and}\,\\
    \dfrac{\rm d}{\rm dt}(t(\partial_{t}u,(1-Q)\theta))&= \, (\partial_{t}u,(1-Q)\theta)+ t (\partial_{tt}u,(1-Q)\theta)+ t (\partial_{t}u,(1-Q)\partial_{t}\theta).
\end{align*}
These two identities and \eqref{third_new_identity} imply
\begin{align}\label{third_key_identity}
    t\|\partial_{t}\theta\|^2 +\dfrac{1}{2} \dfrac{\rm d}{\rm dt} (t a_{h}(\theta,\theta))  = \frac{1}{2} a_{h}(\theta,\theta)&-t(\partial_{t}\rho,\partial_{t}\theta)+\dfrac{\rm d}{\rm dt}(t(\partial_{t}u,(1-Q)\theta))\nonumber\\
    &-  (\partial_{t}u,(1-Q)\theta) - t (\partial_{tt}u,(1-Q)\theta).
\end{align}
\medskip
\noindent \emph{Step 2.(estimate for the equation \eqref{third_key_identity}.)}
A Cauchy and a Young's inequality on the second term of RHS of \eqref{third_key_identity} show 
\begin{align}\label{interim_bound_4}
    t (\partial_{t}\rho,\partial_{t}\theta) \leq 2 t\,\|\partial_{t}\rho\|^2 + \dfrac{t}{2} \|\partial_{t}\theta\|^2.
\end{align}
An application of a Cauchy inequality, Young's inequality, bound of $\|\theta-Q\theta\|_{L^{2}(\mathcal{T})}$ analogous to \eqref{interim_bound} with $\|\partial_{t}u\|^2 \lesssim 1$ from \eqref{first_order_temporal_bound} on the 4th term in RHS of \eqref{third_key_identity} lead to 
\begin{align}\label{interim_bound_5}
     (\partial_{t}u,(1-Q)\theta) \lesssim \, \|\partial_{t}u\| \, h^{\im}\, a_{h}(\theta,\theta)^{\frac{1}{2}} \lesssim \|\partial_{t}u\|^2 h^{2\im} + a_{h}(\theta,\theta) \lesssim \,h^{2\im} + a_{h}(\theta,\theta) .
\end{align}
Apply a Cauchy inequality, a Young's inequality and bound of $\|\theta-Q\theta\|$ on the fifth term in RHS of \eqref{third_key_identity} to obtain
\begin{align}\label{interim_bound_6}
    t (\partial_{tt}u,(1-Q)\theta) \lesssim \,t \|\partial_{tt}u\|^2 h^{2\im} +t a_{h}(\theta,\theta).
\end{align}
\medskip
\noindent \emph{Step 3. (Gronwall's inequality)} Substitute the estimates from \eqref{interim_bound_4},\eqref{interim_bound_5} and \eqref{interim_bound_6} in \eqref{third_key_identity} to arrive at 
\begin{align*}
    \frac{t}{2} \|\partial_{t}\theta\|^2 + \frac{1}{2}\dfrac{\rm d}{{\rm d}t} (t a_{h}(\theta,\theta)) \lesssim \,t\, \|\partial_{t}\rho\|^2 + (3/2+t)\,a_{h}(\theta,\theta) + h^{2\im}+ t\, \|\partial_{tt}u\|^2 h^{2\im} +\dfrac{\rm d}{{\rm d}t}(t(\partial_{t}u,(1-Q)\theta)).
\end{align*}
Integrate the above inequality over $(0,t)$ to obtain 
\begin{align}\label{estimated_inequality}
    \int_{0}^{t} t\,\|\partial_{t}\theta\|^2\, {\rm d}\tilde{t} + t a_{h}(\theta,\theta) \lesssim  \int_{0}^{t} \tilde{t}\, \|\partial_{t}\rho\|^2\, {\rm d}\tilde{t}+ \int_{0}^{t}  (3+2\tilde{t})\, a_{h}(\theta,\theta) \, {\rm d} \tilde{t} &+ t h^{2\im} +\int_{0}^{t} \tilde{t} \|\partial_{tt}u\|^2 h^{2\im}\, {\rm d} \tilde{t}\nonumber\\
    &+t(\partial_{t}u,(1-Q)\theta).
\end{align}
The first term in RHS of the last displayed inequality can be estimated as 
\begin{align*}
    \int_{0}^{t} \tilde{t} \|\partial_{t}\rho\|^2 \, {\rm d}\tilde{t} \lesssim \,t h^{4\sigma},
\end{align*}
where Corollary~\ref{convergence rate} and \eqref{first_derivative_first_regu_bound} has been used. Apply $\int_{0}^{t} \|\partial_{tt}u\|^2\, {\rm d}\tilde{t} \lesssim 1$ from \eqref{important_bound_for_fully_discrete} to the fourth term in RHS of \eqref{estimated_inequality} to obtain 
\begin{align*}
    \int_{0}^{t} \tilde{t} \|\partial_{tt}u\|^2 h^{2\im} \, {\rm d} \tilde{t} \lesssim\,  th^{2\im}.
\end{align*}
A Cauchy inequality, Young's inequality, arguments analogous to \eqref{interim_bound_5} for the bound $\|\theta-Q\theta\|_{L^{2}(\mathcal{T})}$ with $\|\partial_{t}u\|^2\lesssim 1$ from \eqref{first_order_temporal_bound} reveal 
\begin{align*}
    t(\partial_{t}u,(1-Q)\theta) \lesssim \,\frac{t}{2}(\|\partial_{t}u\|^2)h^{2\im} + \frac{t}{2}a_{h}(\theta,\theta)\lesssim \,\frac{t}{2}( h^{2\im}+ a_{h}(\theta,\theta)).
\end{align*}
A combination of all these bounds into \eqref{estimated_inequality} after multiplying with $t^{-1}$ shows 
\begin{align*}
    t^{-1} \int_{0}^{t} t\, \|\partial_{t}\theta\|^2 \, {\rm d}\tilde{t} + a_{h}(\theta,\theta) \lesssim \,h^{4\sigma}+ t^{-1}\int_{0}^{t} a_{h}(\theta,\theta) \, {\rm d}\tilde{t} + \frac{5}{2}h^{2\im}
\end{align*}
with the bound $3+2\tilde{t} \le 3+2T$ inside the integral term in RHS. Now by Gronwall's inequality it follows that 
\begin{align*}
    a_{h}(\theta,\theta) \le\, \mathcal{M} (h^{4\sigma}+h^{2\im})
\end{align*}
where $\mathcal{M}$ is a generic constant coming from Corollary~\ref{convergence rate} and Theorem~\ref{regu}. Finally the use of coercivity condition from \eqref{coercivity} and $h \le {\rm C}_{\Omega}$ make the estimate exactly as in \eqref{new_estimate_for_theta}. Thus the proof is concluded.
 
\medskip
\noindent \emph{Proof of Theorem~\ref{semidiscrete_error}.} A triangle inequality shows 
\begin{align*}
    \|u(\bullet,t)-u_{h}(\bullet,t)\| \leq \,\|u(\bullet,t)-R_{h}u(\bullet,t)\|+ \|R_{h}u(\bullet,t)-u_{h}(\bullet,t)\|
\end{align*}
Use Corollary~\ref{convergence rate} and Theorem~\ref{second_approximation} $\mathrm{(i)}$ to arrive at 
\begin{align}\label{main_rough_estimate}
    \|u(\bullet,t)-u_{h}(\bullet,t)\| \lesssim\,\begin{cases}
             h^{2\sigma}\norm{u}_{H^{1+\sigma}(\Omega)} + h^{\min \{1,2\sigma\}} \lesssim\, h^{\min \{1,2\sigma\}}\,\,\mbox{for}\,\,\im=1,\\
             h^{2\sigma}\,\norm{u}_{H^{2+\sigma}(\Omega)} +h^{2\sigma} ~~~~~~~~~~\lesssim\, h^{2\sigma}\,\,\mbox{for}\,\,\im=2.
         \end{cases}
\end{align}
Apply the elliptic regularity \eqref{main_ellip_regularity_result} bound in the last step concludes the proof. Using similar arguments one can easily prove the second estimate $\|u(\bullet,t)-u_{h}(\bullet,t)\|_{h}$ also. 

\begin{remark}
    If $\Omega$ be a convex domain, then the full elliptic regularity $\sigma=1$ is achieved. Then, the error estimate in \eqref{main_rough_estimate} for $\im=1$ becomes $\|u(\bullet,t)-u_{h}(\bullet,t)\| \lesssim\, h$ which agrees with the $L^2$ error estimate result of \cite{Scott} and \cite[Theorem 3]{Casas}, where the authors considered a special type of rough source term such as Dirac $\delta$ function.
\end{remark}

\begin{lemma}\label{classical_error_estimate}
Suppose $u$ (resp. $u_{h})$ be solution of \eqref{weak} (resp. \eqref{semidiscrete}) with $f(\bullet,t)\in C(\bar{\Omega})$. Then for $\im=1$, the following holds
    \begin{align*}
        \|u-u_{h}\|\lesssim\, h^{2\sigma},
    \end{align*}
    where $\sigma \in (0,1]$ is the elliptic regularity index. The above result also holds for convex domains with $\sigma=1$.
\end{lemma}
\begin{proof}
    Since the source term $f$ is continuous, $f (\bullet,t)\,\text{belongs to}\, L^2(\Omega)$. Therefore, the smoother operator $Q$ can be taken as ${\rm id}$. Hence, the key identity \eqref{second_key_identity} used in semidiscrete analysis changes to
    \begin{align*}
        \langle \partial_{t}\theta, v_{h}\rangle +a_{h}(\theta,v_{h})= -( \partial_{t}\rho,v_{h}).
    \end{align*}
    Following the same line of arguments used in proof of Theorem~\ref{second_approximation}.(i), it can be concluded that 
    \begin{align}\label{small_estimate}
        \|\theta\| =\|R_{h}u-u_{h}\|\lesssim\, h^{2\sigma}.
    \end{align}
    An application of Corollary~\ref{convergence rate} shows $\|u-R_{h}u\| \lesssim\, h^{2\sigma}\,\norm{u}_{H^{1+\sigma}(\Omega)}$. This, \eqref{small_estimate} and a triangle inequality finally show 
    \begin{align*}
        \|u-u_{h}\| \lesssim\,  h^{2\sigma}
    \end{align*}
    with elliptic regularity \eqref{main_ellip_regularity_result} used in the last step.
\end{proof}
     
\section{Fully discrete error analysis}\label{sec:fully_discrete_analysis}
In this section \textit{a priori} error estimates are discussed for the backward Euler fully discrete scheme for \eqref{fully_discrete}.

\begin{lemma}[\cite{Zhu}]\label{important_for_stability}
    Assume $f\in L^2(0,T;H^{-s}(\Omega))$. Then the sequence  $\{f^n\}_{n=1}^{N}$ defined by $f^n=(1/\tau) \int_{t_{n-1}}^{t_{n}} f(\tilde{t},\bullet) \, {\rm d}\tilde{t}$ satisfies 
    \begin{align*}
        \tau \sum_{n=1}^{N} \|f^n\|^2_{H^{-s}(\Omega)} \lesssim \, \|f\|^2_{L^2(0,T;H^{-s}(\Omega))}\quad \text{and}\,\, \sum_{n=1}^{N} \int_{t_{n-1}}^{t_n} \|f^n-f(t)\|^2_{H^{-s}(\Omega)} \,{\rm d}t \to 0\,\,\text{as}\,\, \tau \to 0.
    \end{align*}
    If $f \in H^{\gamma}(0,T;H^{-s}(\Omega))$ for some $\gamma \in [0,1]$, then 
    \begin{align*}
        \sum_{n=1}^{N} \int_{t_{n-1}}^{t_n} \|f^n-f\|^2_{H^{-s}(\Omega)} \, {\rm d}t \lesssim\, \tau ^{2\gamma}\, \|f\|^2_{H^{\gamma}(0,T;H^{-s}(\Omega))}.
    \end{align*}
\end{lemma}
\begin{theorem}[Existence, uniqueness and stability].
    Suppose $f \in L^2(0,T;H^{-s}(\Omega))$ and $u_{h}^{0} \in V_{h}.$ Then there exists a unique solution $u_h^n$ to the fully discrete formulation \eqref{fully_discrete} which satisfies the following stability bound
    \begin{align}\label{stability_fully_discrete}
        \sum_{n=1}^{N}\tau\,\|u_{h}^n\|^2_{h} \lesssim\, \|u_{h}^{0}\|^2_{h} +\|f\|^2_{L^2(0,T;H^{-s}(\Omega))}.
    \end{align}
\end{theorem}

\begin{proof}
    The proof of existence and uniqueness of discrete solution $u_{h}^n$ readily follows from Lax--Milgram lemma for each time step.\\
    \medskip 
    \noindent Take $v_{h}= u_{h}^n$ in \eqref{fully_discrete}, it follows
    \begin{align*}
        (\delta_{\tau}u_{h}^n,u_{h}^n)+a_{h}(u_{h}^n,u_{h}^n) = \langle f^n,Qu_{h}^n\rangle.
    \end{align*}
    An application of \textbf{(H.C)}, a Cauchy, and a Young's inequality with $\varepsilon\in (0,1)$, and a discrete identity transform the last displayed equation into 
    \begin{align}\label{an_interim_estimate_for_stability}
        \dfrac{1}{2\tau}\|u_{h}^n\|^2 - \dfrac{1}{2\tau}\|u_{h}^{n-1}\|^2 + \frac{1}{2\tau}\|u_{h}^n-u_{h}^{n-1}\|^2 + \alpha \,\|u_{h}^n\|_{h}^2 \leq\, \frac{1}{2\varepsilon}\|f^n\|^2_{V^{\ast}} +\frac{\varepsilon}{2} \norm{Qu_{h}^{n}}^2_{V}.
    \end{align}
    A natural embedding $H^{-s}(\Omega) \hookrightarrow V^{\ast}$, $\norm{Qu_{h}^n}_{V} \lesssim\, \|u_{h}^n\|_{h}$ and a sufficiently small choice of $\varepsilon$ turns \eqref{an_interim_estimate_for_stability} into 
    \begin{align*}
        \dfrac{1}{2\tau}\|u_{h}^n\|^2- \dfrac{1}{2\tau}\|u_{h}^{n-1}\|^2 +  \frac{1}{2\tau}\|u_{h}^n-u_{h}^{n-1}\|^2+\|u_{h}^n\|^2_{h} \lesssim \, \frac{1}{2}\|f^n\|^2_{H^{-s}(\Omega)}.
    \end{align*}
    Multiply the last displayed inequality by $2\tau$ and sum it over $1\leq n \leq N$ and use the positivity of $\|u_{h}^n-u_{h}^{n-1}\|^2$ with Lemma~\ref{important_for_stability} to obtain
    \begin{align*}
        \sum_{n=1}^{N}\tau\,\|u_{h}^n\|^2_{h} \lesssim\, \|u_{h}^{0}\|^2_{h} +\|f\|^2_{L^2(0,T;H^{-s}(\Omega))}
    \end{align*}
    with $\|\bullet\|\lesssim\,\|\bullet\|_{h}$ (see \cite{piecewise_H1},\cite{piecewise_H2},\cite[Corollary 5.4]{pietro_ern})  used in the last step.
\end{proof}

\medskip
\noindent The main ingredient for the error estimate of fully discrete scheme is the following split 
\begin{align*}
    e^{n}:= u(\bullet,t_{n})-u^{n}_{h} = \rho^n+\theta^n+\chi^n
\end{align*}
where $\rho^n:= u(\bullet,t_n)-R_{h}u(\bullet,t_n)$, $\theta^n:=R_{h}u(\bullet,t_{n})-u_{h}(\bullet,t_{n})$ and $\chi^n:= u_{h}(\bullet,t_{n})-u^{n}_{h}$. Since we have already derived estimates for $\rho^n$ and $\theta^n$ from Corollary~\ref{convergence rate} and Theorem~\ref{second_approximation}, it remains to estimate $\chi^n.$
\begin{theorem}[Estimate for $\chi^m$]\label{fully_discrete_error_estimate}
    Let $u_{\rm ini} \in H^{2\im}(\Omega)\,\,\mbox{and}\,\,f \in H^1(0,T;H^{-s}(\Omega))\cup H^1(0,T;H^{\im}(\Omega))$. Suppose $u_{h}(\bullet,t_{m})$ and $u_{h}^{m}$ solve \eqref{semidiscrete} and \eqref{fully_discrete}  for $0\leq m \leq N$ respectively. For  $0 \leq m\leq N$\, $(0 < t_{m}\leq T)$, the following error estimates hold:
    \begin{align*}
        &\mathrm{(a)}\,\,\|u_{h}(\bullet,t_{m})-u_{h}^{m}\| \lesssim \, \tau\,(\|\partial_{tt}u_{h}\|_{L^2(0,T;L^2(\Omega))} +\|f\|_{H^1(0,T;H^{-s}(\Omega))}), \,\quad \mathrm{and}\\
        &\mathrm{(b)}\,\,\|u_{h}(\bullet,t_{m})-u_{h}^m\|_{h} \lesssim \, \tau\,(\|\partial_{tt}u_{h}\|_{L^2(0,T;L^2(\Omega))} +\|f\|_{H^1(0,T;H^{-s}(\Omega))}).
    \end{align*}
\end{theorem}
\medskip 
\noindent \emph{Proof of Theorem~\ref{fully_discrete_error_estimate}.$\mathrm{(a)}$} Assume $0 \leq n\leq m$. Use \eqref{semidiscrete} and \eqref{fully_discrete} with $\chi^0 =0$ to arrive at 
\begin{align}\label{identity_for_fully_discrete_1}
    ( \delta_{\tau}\chi^n,v_{h})+a_{h}(\chi^n,v_{h})=(\delta_{\tau}u_{h}(\bullet,t_{n})-\partial_{t}u_{h}(\bullet,t_{n}),v_{h})+\langle f-f^n,Qv_{h}\rangle\,\, \text{for all}\,\, v_{h} \in V_{h}.
\end{align}
A substitution of $v_{h}=\chi^n$ to the preceding equation reveals
\begin{align}\label{interim_bound_7}
    (\delta_{\tau}\chi^n,\chi^n )+a_{h}(\chi^n,\chi^n) \leq \dfrac{1}{2} \,\|\delta_{\tau}u_{h}(\bullet,t_{n})-\partial_{t}u_{h}(\bullet,t_{n})\|^2+ \dfrac{1}{2}\|\chi^n\|^2+\frac{1}{2}\|f-f^n\|^2_{V^{\ast}}+ \frac{1}{2}\|Q\chi^n\|^2_{V},
\end{align}
where a Cauchy inequality and a Young's inequality with $\varepsilon \in (0,1)$ used in the last step. An application of Taylor formula having integral form of the error and Fubini's theorem imply
\begin{align}\label{interim_bound_8}
    \dfrac{1}{2}\,\|\delta_{\tau}u_{h}(\bullet,t_{n})-\partial_{t}u_{h}(\bullet,t_{n})\|^2 \leq \,\dfrac{1}{2} \int_{\Omega} \bigg(\int_{t_{n-1}}^{t_n} |\partial_{tt}u_{h}(\bullet,\tilde{t})|^2\, {\rm d}\tilde{t} \bigg) \,{\rm dx} \leq \, \frac{\tau}{2} \int_{t_{n-1}}^{t_{n}} \int_{\Omega} | \partial_{tt}u_{h}(\bullet,\tilde{t})|^2 {\rm d}\tilde{t} {\rm dx}.
\end{align}
 Observe that the last displayed inequality can be bounded by $ \frac{\tau}{2} \int_{t_{n-1}}^{t_n}  \|\partial_{tt} u_{h}(\bullet,\tilde{t})\|^2\, {\rm d}\tilde{t}$. Then \eqref{interim_bound_7} turns into 
\begin{align*}
     (\delta_{\tau}\chi^n,\chi^n )+a_{h}(\chi^n,\chi^n) \lesssim\, \frac{\tau}{2} \int_{t_{n-1}}^{t_n}  \|\partial_{tt} u_{h}(\bullet,\tilde{t})\|^2\, {\rm d}\tilde{t} + \dfrac{1}{2}\|\chi^n\|^2+\frac{1}{2}\|f-f^n\|^2_{H^{-s}(\Omega)}+ \frac{\varepsilon}{2}\|\chi^n\|^2_{h},
\end{align*} 
with an application of $H^{-s}(\Omega) \hookrightarrow V^{\ast}$ and  $\|Qu_{h}\|_{V} \lesssim\,\|u_{h}\|_{h}$ in the last step.\\

\medskip
\noindent The discrete identity $(\delta_{\tau}\chi^n,\chi^n)= \dfrac{1}{2}(\delta_{\tau}\|\chi^n\|^2+\tau \|\delta_{\tau}\chi^n\|^2)$  (see Lemma~\ref{discrete_consistency_term}) and coercivity of $a_{h}(\bullet,\bullet)$ reveal 
\begin{align*}
    \dfrac{1}{2} \delta_{\tau}(\|\chi^n\|^2) + \dfrac{1}{2} \tau \|\delta_{\tau}\chi^n\|^2 +  \|\chi^n\|^2_{h} \lesssim \,\dfrac{1}{2} \|\chi^n\|^2+  \frac{\tau}{2}
    \int_{t_{n-1}}^{t_n} \|\partial_{tt} u_{h}(\bullet,\tilde{t})\|^2\, {\rm d}\tilde{t}\,+ \frac{1}{2\varepsilon}\|f-f^n\|^2_{H^{-s}(\Omega)},
\end{align*}
Since $\dfrac{1}{2} \tau\,\|\delta_{\tau}\chi^n\|^2 ,\,\,\|\chi^n\|^2_{h} \geq 0$, the last displayed inequality becomes 
\begin{align}\label{new_interim_bound}
    \dfrac{1}{2}\delta_{\tau}(\|\chi^n\|^2) \lesssim\, \dfrac{\|\chi^{n}\|^2}{2} +  \frac{\tau}{2} \int_{t_{n-1}}^{t_n} \|\partial_{tt} u_{h}(\bullet,\tilde{t})\|^2\, {\rm d}\tilde{t}+ \frac{1}{2}\|f-f^n\|^2_{H^{-s}(\Omega)} \,\,\, \text{for}\,\, n\geq 1.
\end{align}
Apply an integration over $(t_{n-1},t_{n})$ and summation over $1\leq n \leq m$ to the \eqref{new_interim_bound} to obtain
\begin{align*}
    \frac{1}{2}\|\chi^m\|^2  \lesssim\, \frac{\tau}{2}\sum_{n=1}^{m}\|\chi^n\|^2 +\frac{\tau^2}{2}\int_{0}^{t_{m}} \|\partial_{tt} u_{h}\|^2\,{\rm d}t +\tau^2 \,\|f\|^2_{H^1(0,T;H^{-s}(\Omega))},
\end{align*}
where Lemma~\ref{important_for_stability} with $\gamma=1$ used in the end.
Now elementary manipulation and Theorem~\ref{stability of semidiscrete solution}. $({\rm b)}$ lead to 
\begin{align*}
    (1-\tau)\|\chi^m\|^2 \lesssim \tau \sum_{n=1}^{m-1}  \|\chi^{n}\|^2 +  \tau ^2(\|\partial_{tt}u_{h}\|^2_{L^2(0,T;L^2(\Omega))} +\|f\|^2_{H^1(0,T;H^{-s}(\Omega))}).
\end{align*}
Since $\tau <1$, the first term in the last mentioned inequality is positive. Then apply discrete Gronwall's inequality to arrive at 
\begin{align*}
    \|\chi^m\|^2 &\lesssim \tau^2\,(\|f\|^2_{H^1(0,T;H^{-s}(\Omega))}+\|\partial_{tt}u_{h}\|^2_{L^2(0,T;L^2(\Omega))})   \exp{\left(\sum_{n=1}^{m-1}\tau\right)}\\
    &\lesssim \, \tau^2\,(\|f\|^2_{H^1(0,T;H^{-s}(\Omega))}  +\|\partial_{tt}u_{h}\|^2_{L^2(0,T;L^2(\Omega))})\, \exp(t_{m}),
\end{align*}
where $t_{m-1} \leq t_{m}$ has been used in the last step. Now the above inequality becomes $$\|\chi^m\| \lesssim\,\tau\,(\|f\|_{H^1(0,T;H^{-s}(\Omega))}+\|\partial_{tt}u_{h}\|_{L^2(0,T;L^2(\Omega))}), $$ where the exponential term is controlled with $t_{m} \leq T$.\\\\
\medskip
\noindent \emph{Proof of Theorem~\ref{fully_discrete_error_estimate}.$\mathrm{(b)}$} Put $v_{h}= t_{n} \delta_{\tau}\chi^n$ in \eqref{identity_for_fully_discrete_1} to obtain
\begin{align}\label{identity_fully_discrete_2}
    t_{n} \|\delta_{\tau}\chi^n\|^2 + a_{h}(\chi^n,t_{n}\delta_{\tau}\chi^n)=t_{n}(\delta_{\tau} u_{h}(\bullet,t_n)-\partial_{t}u_h(\bullet,t_{n}),\delta_{\tau}\chi^n)+ t_{n}\langle f-f^n, Q (\delta_{\tau}\chi^n)\rangle.
\end{align}
An elementary algebra (see Lemma~\ref{discrete_identity_for_fully_discrete_analysis}) shows 
\begin{align*}
    a_{h}(\chi^n,t_{n}\delta_{\tau}\chi^n)= \dfrac{1}{2} \delta_{\tau} (t_n a_{h}(\chi^n,\chi^n))-\dfrac{1}{2} a_{h}(\chi^{n-1},\chi^{n-1})+\dfrac{1}{2}t_n \tau a_{h}(\delta_{\tau}\chi^n,\delta_{\tau}\chi^n).
\end{align*}
Apply the last mentioned identity with a Cauchy and Young's inequality to the terms in RHS of \eqref{identity_fully_discrete_2} to arrive at 
\begin{align}\label{interim_bound_9}
    \dfrac{t_n}{2}\|\delta_{\tau}\chi^n\|^2+ \dfrac{1}{2} \delta_{\tau} (t_n a_{h}(\chi^n,\chi^n))+\dfrac{1}{2}t_n (\tau \alpha-\varepsilon)\,\|\delta_{\tau}\chi^n\|^2_{h}\lesssim &\,\, \dfrac{t_n}{2}\|\delta_{\tau} u_{h}(\bullet,t_n) -\partial_{t}u_h(\bullet,t_{n})\|^2 + \dfrac{1}{2} a_{h}(\chi^{n-1},\chi^{n-1}) \nonumber\\
    &+ t_{n}\frac{1}{2\varepsilon} \|f-f^n\|^2_{V^{\ast}},
\end{align}
where $\textbf{(H.C)}$ for $a_{h}(\bullet,\bullet)$ and  $\|Q(\delta_{\tau}\chi^n)\|_{V} \lesssim\, \|\delta_{\tau}\chi^n\|_{h}$ used in the last step.
Since $n \leq 2(n-1)$ for $n>1$ , which implies $t_{n} \leq\, 2t_{n-1}$ with $t_{i}=i\tau$. Then $t_{n} \leq 2 t_{n-1} \le 2 \tilde{t} \le \,2 t_{n}\,\, \text{for all}\, \tilde{t} \in (t_{n-1},t_{n})$. A use of this and similar argument of \eqref{interim_bound_8} makes the first term in RHS of the above inequality bounded as  
\begin{align*}
    \dfrac{t_n}{2}\|\delta_{\tau} u_{h}(\bullet,t_n) -\partial_{t}u_h(\bullet,t_{n})\|^2 \leq \,\tau t_n \int_{t_{n-1}}^{t_n} \|\partial_{\tilde{t}\tilde{t}}u_{h}(\bullet,\tilde{t})\|^2 \, {\rm d}\tilde{t} \,\, \text{for}\,\, n>1.
\end{align*}
\medskip
\noindent Since $\dfrac{t_n}{2}\|\delta_{\tau}\chi^n\|^2 \geq 0\,\,\text{and}\,\,\dfrac{1}{2}t_n (\tau \alpha-\varepsilon)\,\|\delta_{\tau}\chi^n\|^2_{h} \geq 0$ with a sufficiently small choice of $\varepsilon$, the last displayed bound and  \eqref{interim_bound_9} lead to
\begin{align*}
    \dfrac{1}{2} \delta_{\tau} (t_n a_{h}(\chi^n,\chi^n)) \lesssim \,\, \tau t_n \int_{t_{n-1}}^{t_n} \|\partial_{\tilde{t}\tilde{t}}u_{h}(\bullet,\tilde{t})\|^2 \, {\rm d}\tilde{t} +\frac{1}{2}a_{h} (\chi^{n-1},\chi^{n-1})+ \frac{t_{n}}{2\varepsilon} \|f-f^n\|^2_{H^{-s}(\Omega)}\,\,\mathrm{for} \, n \geq 2
\end{align*}
with an embedding $H^{-s}(\Omega) \hookrightarrow\, V^{\ast}$ in the end.
Apply an integration over $(t_{n-1},t_{n})$ and summation over $2\leq n \leq m$ to the \eqref{interim_bound_9} to obtain
\begin{align*}
    \frac{1}{2}t_{m}a_{h}(\chi^m,\chi^m) \lesssim\, \tau^2 t_{n}\int_{0}^{t_{m}} \|\partial_{tt} u_{h}\|^2\,{\rm d}t +\frac{\tau}{2} \sum_{n=2}^{m} a_{h}(\chi^{n-1},\chi^{n-1})+\frac{1}{2}t_{1}a_{h}(\chi^1,\chi^1) + \tau^2 t_{n}\|f\|^2_{H^1(0,T;H^{-s}(\Omega))}
\end{align*}
with Lemma~\ref{important_for_stability} in the last step.
An application of Theorem~\ref{stability of semidiscrete solution}$({\rm b})$ and $t_1=\tau$ in the first and third terms of the last displayed inequality respectively lead to 
\begin{align*}
    a_{h}(\chi^m,\chi^m) \lesssim \, \tau^2t_{n} t_{m}^{-1} (\|\partial_{tt}u_{h}\|^2_{L^2(0,T;L^2(\Omega))} +\|f\|^2_{H^1(0,T;H^{-s}(\Omega))} )+ \tau t_{m}^{-1}\sum_{n=1}^{m-1} a_{h}(\chi^n,\chi^n)
\end{align*}
with a division by $t_{m}$ in the last step. An application of discrete Gronwall's inequality reveals 
\begin{align*}
    a_{h}(\chi^m, \chi^m) \lesssim&\, \tau^2 (\|\partial_{tt}u_{h}\|^2_{L^2(0,T;L^2(\Omega))} +\|f\|^2_{H^1(0,T;H^{-s}(\Omega))}) \exp\bigg(\sum_{n=1}^{m-1}\tau t_{m}^{-1}\bigg) \\
    \lesssim&\,\tau^2\,(\|\partial_{tt}u_{h}\|^2_{L^2(0,T;L^2(\Omega))} +\|f\|^2_{H^1(0,T;H^{-s}(\Omega))}),
\end{align*}
where $t_n / t_m \le  1$ (as $ n \leq m$) and  $t_{n-1}/t_{m} \leq 1$ are used in the last step. Therefore using the coercivity \eqref{coercivity}, the error estimate finally takes the form as 
\begin{align*}
    \|\chi^{m}\|^2_{h} \lesssim\, \tau^2(\|\partial_{tt}u_{h}\|^2_{L^2(0,T;L^2(\Omega))} +\|f\|^2_{H^1(0,T;H^{-s}(\Omega))}).
\end{align*}
Hence the proof is done. \\\\
\medskip
\noindent \emph{Proof of Theorem~\ref{fully_discrete_error}.$\mathrm{(i)}$}
A triangle inequality shows
\begin{align*}
    \|u(\bullet,t_{n})-u^n_{h}\| \leq \|u(\bullet,t_{n})-u_{h}(\bullet,t_{n})\| + \|u_{h}(\bullet,t_{n})-u_{h}^n\|
\end{align*}
Apply Theorem~\ref{semidiscrete_error} $\mathrm{(i)}$ and ~\ref{fully_discrete_error_estimate} $\mathrm{(a)}$ on the above inequality to arrive at 
\begin{align*}
    \|u(\bullet,t_{n})-u^{n}_{h}\| \lesssim \,\begin{cases}
        h^{\min \{1,2\sigma\}} + \tau \,\,\mbox{for}\,\,\im=1,\\
        h^{2\sigma}+\tau \,\,~~~~~~~~~~~\mbox{for}\,\,\im=2,
    \end{cases}
\end{align*}
which concludes the proof. One can use the similar arguments to derive upper bound of the estimate $\|u(\bullet,t_{n})-u^{n}_{h}\|_{h}.$

\section{Lowest--order FE schemes}\label{sec:lowest_FEM_verification}
This section provides examples of the lowest--order finite element schemes which satisfy the abstract framework developed in the Section~\ref{sec:abs_formulations}. The explicit formulations in Crouzeix--Raviart FEM (CRFEM), Morley FEM, dGFEM, and $C^0$-IP method are presented and hypotheses are verified in Section~\ref{verification}.

\subsection{Examples}
The lowest order nonstandard FEMs are defined as follows:

\begin{table}[ht]
\centering
\begin{minipage}{0.48\textwidth}
\centering
\caption{\textbf{Discrete schemes for $\im=1$ with $V_{\rm nc}=CR_0^1(\mathcal{T})$}}
\vspace{-2pt}
\label{tab:discrete_schemes_first_order}
\renewcommand{\arraystretch}{1.5}
\resizebox{\textwidth}{!}{
\begin{tabular}{|c|c|c|}
\hline
Notations & CRFEM & dGFEM \\ \hline
$V_{h}$  & $CR_0^1(\mathcal{T})$ & $P_1(\mathcal{T})$ \\ \hline
$a_{h}$ & $a_{\rm pw}$ in \eqref{bilinear_for_CR} & $a_{\rm dG}$ in \eqref{bilinear_for_dg_1} \\ \hline
$b_{h}$ & $0$  & $b_{h}$ in \eqref{jump_for_dg_1}\\ \hline 
$c_{h}$  & $0$  & $c_{\rm dG}$ in \eqref{penalty_for_dg_1} \\ \hline
$I_{h}:CR^1_0(\mathcal{T}) \to V_{h}$ &  ${\rm id}$  & ${\rm id}$ \\ \hline
\end{tabular}
}
\end{minipage}
\hfill
\begin{minipage}{0.48\textwidth}
\centering
\caption{\textbf{Discrete schemes for $\im=2$ with $V_{\rm nc}={\rm M}(\mathcal{T})$}}
\vspace{-2pt}
\label{tab:discrete_schemes_for_second_order}
\renewcommand{\arraystretch}{1.5}
\resizebox{\textwidth}{!}{
\begin{tabular}{|c|c|c|c|}
\hline
Notations & Morley FEM & dGFEM & $C^0$-IP method\\ \hline
$V_{h}$  & ${\rm M}(\mathcal{T})$ & $P_2(\mathcal{T})$ & $S_0^2(\mathcal{T})$\\ \hline
$a_{h}$ & $a_{\rm pw}$ in \eqref{bilinear_for_morley} & $a_{\rm dG}$ in \eqref{bilinear_for_dg_2} & $a_{\rm IP}$ in \eqref{bilinear_for_ip}\\ \hline
$b_{h}$ & $0$  & $b_{\rm pw}$ in \eqref{jump_for_dg_2}  &  $b_{\rm pw}$ in \eqref{jump_for_dg_2}\\ \hline 
$c_{h}$  & $0$  & $c_{\rm dG}$ in \eqref{penalty_for_dg_2} & $c_{\rm IP}$ in \eqref{penalty_for_ip}\\ \hline
$I_{h}:{\rm M}(\mathcal{T}) \to V_{h}$ &  ${\rm id}$  & ${\rm id}$ & $I_{\rm C}$\\ \hline
\end{tabular}
}
\end{minipage}
\end{table}

\medskip
\noindent \rm{CRFEM.} \, The nonconforming Crouziex-Raviart finite element space reads as 
    \begin{align*}
        CR^{1}_{0}(\mathcal{J}):= \bigg\{v_{\mathrm{CR}} \in P_{1}(\mathcal{J}) \,| &\,v_{\mathrm{CR}} \mbox{ is continuous at all midpoints of edges}\,E \in \mathcal{E}(\Omega),\\
        &v_{\mathrm{CR}} = 0 \,\mbox{at all midpoints of edges} \,E \in \mathcal{E}(\partial \Omega) \bigg\}
    \end{align*}
    Here the bilinear form $a_{\rm pw}(\bullet,\bullet)$ is defined for all $v_{\rm CR},w_{\rm CR} \in H^{1}(\mathcal{T})$ by
    \begin{align}\label{bilinear_for_CR}
        a_{\rm pw}(v_{\rm{CR}},w_{\rm{CR}}) := \sum_{K \in \mathcal{T}} \int_{K} \nabla v_{\rm CR}\cdot\nabla w_{\rm CR}\, {\rm d}x.
    \end{align}
    This space is equipped with the norm $\trinorm{v}_{\rm CR} :=(\sum_{K\in \mathcal{T}} \int_{K}\|\nabla v_{\rm CR}\|^2 \,{\rm d}x)^{1/2}.$\\

\medskip 
\noindent \rm{dGFEM I.}\,The discrete bilinear form (analogue to \eqref{bilinear}) $a_{\rm dG}(\bullet,\bullet)$ for $v_1,w_1 \in P_1(\mathcal{T})$ reads as
\begin{align}\label{bilinear_for_dg_1}
    a_{\rm dG}(v_1,w_1)&=a_{\rm pw}(v_1,w_1)+b_{h}(v_1,w_1)+c_{\rm dG}(v_1,w_1),
\end{align}
where \begin{subequations}
        \begin{gather}
        \label{jump_for_dg_1} b_{h}(v_1,w_1)= -\mathcal{J}_{G}(v_1,w_1)-\mathcal{J}_{G}(w_1,v_1),\quad \mathcal{J}_{G}(v_1,w_1)= \sum_{E \in \mathcal{E}} \int_{E}\jump{w_1}_{E}\,\langle \nabla_{\rm pw}v_1 \rangle_{E}\cdot \nu_{E}\, {\rm d}s,\\
        \label{penalty_for_dg_1}\text{and}\,\, c_{\rm dG}(v_1,w_1)=\sum_{E \in \mathcal{E}} \frac{\eta}{h_{E}} \int_{E} \jump{v_1}_{E}\,\jump{w_1}_{E}\,{\rm d}s
        \end{gather}
    \end{subequations}
    with $\eta >0$ as penalty parameter. This ${\rm dG}$ space is equipped with the norm $\|\bullet\|_{\rm dG}$ which reads as 
    \begin{align}\label{dgnorm_1}
        \|v+v_1\|_{\rm dG}:= (\trinorm{v+v_1}_{\rm pw}^2+c_{\rm dG}(v+v_1,v+v_1) )^{1/2} \quad \text{for all}\,\, v+v_1 \in V+P_1(\mathcal{T}).
    \end{align}

\medskip
\noindent \rm{Morley FEM.}\, The nonconforming Morley finite element space reads as 
    \begin{align*}
        \mathrm{M}(\mathcal{J}) :=\bigg\{v_{\mathrm{M}} \in P_{2}(\mathcal{J}) \,| &\,v_{\mathrm{M}} \,\, \mbox{is continuous at}\, \mathcal{N}(\Omega) \, \mbox{and vanishes at}\, \mathcal{N}(\partial \Omega),\, \mbox{it's normal derivatives} \,\\
        &\nabla v_{\mathrm{M}} \cdot \nu_{E}\,\mbox{are continuous at the midpoints of interior edges and vanishes} \\
        & \mbox{at the midpoints of boundary edges} \bigg\}.
    \end{align*}
    In this case the bilinear form $a_{\rm pw}(\bullet,\bullet)$ is defined for all $v_{\rm M},w_{\rm M} \in H^2(\mathcal{T})$ by
    \begin{align}\label{bilinear_for_morley}
        a_{\rm pw}(v_{\rm{M}},w_{\rm{M}}) : = \sum_{K \in \mathcal{T}} \int_{K} {\rm D}^{2} v_{\rm M}:{\rm D}^{2} w_{\rm M}\, {\rm d}x.
    \end{align}
    This Morley space is equipped with the norm $\trinorm{v}_{\rm M} :=(\sum_{K\in \mathcal{T}} \int_{K}\|{\rm D}^2 v_{\rm M}\|^2 \,{\rm d}x)^{1/2}.$\\

\medskip 
\noindent \rm{dGFEM II.}\,\,The discrete bilinear form $a_{\rm dG}(\bullet,\bullet)$ for $v_2,w_2 \in P_2(\mathcal{T})$ reads as
\begin{align}\label{bilinear_for_dg_2}
    a_{\rm dG}(v_2,w_2)=a_{\rm pw}(v_2,w_2)+b_{\rm pw}(v_2,w_2)+c_{\rm dG}(v_2,w_2),
\end{align}
where \begin{subequations}
    \begin{gather}
        \label{jump_for_dg_2} b_{\rm pw}(v_2,w_2)= -\mathcal{J}_{H}(v_2,w_2)-\mathcal{J}_{H}(w_2,v_2),\quad \mathcal{J}_{H}(v_2,w_2)= \sum_{E \in \mathcal{E}} \int_{E}\jump{\nabla_{\rm pw}v_2}_{E}\,\langle {\rm D}^2_{\rm pw}w_2 \rangle_{E}\cdot \nu_{E}\, {\rm d}s,\\
        \label{penalty_for_dg_2}\text{and}\,\, c_{\rm dG}(v_2,w_2)=\sum_{E \in \mathcal{E}} \frac{\eta_1}{h_{E}^3} \int_{E} \jump{v_2}_{E}\,\jump{w_2}_{E}\,{\rm d}s + \frac{\eta_2}{h_{E}} \int_{E} \jump{\frac{\partial v_2}{\partial \nu_{E}}}_{E}\, \jump{\frac{\partial w_2}{\partial \nu_{E}}}_{E} \,\, {\rm d}s,
    \end{gather}
\end{subequations}
 where $\eta_1,\eta_2 >0$ are penalty parameters. This ${\rm dG}$ space is equipped with the norm $\|\bullet\|_{\rm dG}$ which reads as 
    \begin{align*}
        \|v+v_2\|_{\rm dG}:= (\trinorm{v+v_2}_{\rm pw}^2+c_{\rm dG}(v+v_2,v+v_2) )^{1/2} \quad \text{for all}\,\, v+v_2 \in V+P_2(\mathcal{T}).
    \end{align*}

\medskip 
\noindent \rm{$C^0$-IP method.}\, The space $S^2_0(\mathcal{T})=P_2(\mathcal{T}) \cap H^1_0(\Omega)$ is nothing but the Lagrange-$P_2$ finite element space equipped with the norm $\|\bullet\|_{\rm IP}= \|\bullet\|_{\rm dG}|_{S^2_0(\mathcal{T})}.$
Here the discrete bilinear forms for all $v_{\rm IP},w_{\rm IP} \in S^2_0(\mathcal{T})$ are defined by
\begin{subequations}
    \begin{gather}
        \label{bilinear_for_ip} a_{\rm IP}(v_{\rm IP},w_{\rm IP}):=a_{\rm pw}(v_{\rm IP},w_{\rm IP})+b_{\rm pw}(v_{\rm IP},w_{\rm IP})+c_{\rm IP}(v_{\rm IP},w_{\rm IP})\,\,\text{with},\\
        \label{penalty_for_ip} c_{\rm IP}(v_{\rm IP},w_{\rm IP}) := \sum_{E \in \mathcal{E}} \dfrac{\eta_{\rm IP}}{h_{E}}\int_{E} \jump{\dfrac{\partial v_{\rm IP}}{\partial \nu_{E}}}_{E}  \, \jump{\dfrac{\partial w_{\rm IP}}{\partial \nu_{E}}}_{E}\, {\rm d}s,
    \end{gather}
\end{subequations}
where $\eta_{\rm IP}>0$ is the penalty parameter. Then the discrete norm reads 
\begin{align*}
    \|v+v_{\rm IP}\|_{\rm IP} := (\trinorm{v+v_{\rm IP}}^2_{\rm pw} +c_{\rm IP}(v+v_{\rm IP},v+v_{\rm IP}))^{1/2}, \quad \text{for all} \,\, v+v_{\rm IP}\in V+S_0^2(\mathcal{T}).
\end{align*}

\subsection{Abstract discrete norm}
Define the abstract discrete norm for all  $v_{\rm pw} \in H^1(\mathcal{T})$ as $\|v_{\rm pw}\|_{h}:= \|v_{\rm pw}\|_{\rm dG}$ from \eqref{dgnorm_1}. Since $V+P_1(\mathcal{T}) \subset H^1(\mathcal{T})$ where $V=H^{1}_0(\Omega)$; it is obvious that $\|v+v_1\|_{h} = \|v+v_1\|_{\rm dG}$ for all $v+v_1 \in V+P_1(\mathcal{T}).$

\medskip 
    \noindent The abstract $\|\bullet\|_{h}$ norm on $H^2(\mathcal{T})$ from \cite{Neela3} is defined by 
    \begin{align}\label{def_h_norm_for_4th_order}
        \|v_{\rm pw}\|^2_{h} := \trinorm{v_{\rm pw}}^2_{\rm pw} + j_{h}(v_{\rm pw})^2 \quad \text{for all}\,\, v_{\rm pw}\in H^2(\mathcal{T}),
    \end{align}
    where the jump-average term is defined as 
    \begin{align*}
        j_{h}(v_{\rm pw})^2 = \sum_{E \in \mathcal{E}(\Omega)} h_{E}^{-2} \sum_{z\in \mathcal{N}(E)} |\jump{v_{\rm pw}}_{E}(z)|^2 + \sum_{E \in \mathcal{E}(\Omega)} \bigg|\fint_{E} \jump{\partial v_{\rm pw}/\partial \nu_{E}}_{E}\, {\rm d}s\bigg|^2 
    \end{align*}
    with $\jump{v_{\rm pw}}_{E}(z) = v_{{\rm pw}|\omega(E)}(z)$ for $z\in \mathcal{N}(\partial \Omega)$ and $\jump{\dfrac{\partial v_{\rm pw}}{\partial \nu_{E}}}_{E}=\dfrac{\partial v_{\rm pw}}{\partial \nu_{E}}|_{E}$ \, for $E \in \mathcal{E}(\partial \Omega)$ at the boundary with zero jump-contribution to the homogenous boundary conditions in \eqref{eqn:main_BC}.

\subsection{Verification}\label{verification}
This section provides the verification of $(\textbf{H.A})$,\, $(\textbf{H.B})(a),(b)$,\,$(\textbf{H.C})$,\,$(\textbf{H.D})$; the properties of abstract interpolation operator ${\rm (I.1)-(I.4)}$; the properties of abstract companion operator ${\rm (J.1)-(J.4)}$ and the hypotheses ${\rm (H.1)-(H.4)}$ for all the numerical schemes for both $\im=1,2.$

\subsubsection{Case for $\im=1$}
\emph{Verification of $\textbf{\rm (H.A)}$.} There is no contribution of jump-average and penalty terms in the Crouziex-Raviart scheme, so the assumption is trivially satisfied. Whereas for the $P_1$ discontinuous Galerkin scheme, the verification is dirctly followed from \eqref{jump_for_dg_1} and \eqref{penalty_for_dg_1} with $\jump{v}_{E} =0$ for all $v \in V.$\\

\medskip 
\noindent \emph{Verification of $(\textbf{\rm H.B})$.} Part $({\rm a})-({\rm b})$ follow from \eqref{dgnorm_1} with $\jump{v+v_{\rm CR}}_{E}=0.$

\medskip 
\noindent \emph{Verification of $(\textbf{\rm H.C})$--$(\textbf{\rm H.D})$.} The verification of coercivity and continuity of discrete bilinear form $a_{\rm pw}(\bullet,\bullet)$ (resp. $a_{\rm dG}(\bullet,\bullet))$ for CRFEM (resp. dGFEM I) respectively are fairly straightforward and thus skipped.

\medskip 
\noindent \emph{Verification of $({\rm I.1})-({\rm I.4})$.} The Crouzeix--Raviart interpolation operator $I_{\rm nc}=I_{\rm CR}:V\rightarrow CR_0^1(\mathcal{T})$ reads as
    \begin{align*}
        (I_{\rm CR}v)({\rm mid}(E)) = \fint_{E}v \,{\rm d}s\,\,\text{for all}\,\, E\in \mathcal{E}(\Omega), v \in V.
    \end{align*}
    The orthogonality  property $({\rm I.1)}$ follows from \cite[Theorem 3.2]{Joscha} while the $L^2$ interpolation error estimate $({\rm I.2)}$ with a positive constant ${\rm C}_{\rm CR}=0.298234942888$ is proved in \cite[Theorem 2.1]{Joscha},\,\cite[Theorem 4]{Gallistl2} and it is related to $L^2$ error estimate for Morley interpolation also via \cite[Theorem 3]{Gallistl2}. The property depicting interpolation error estimate with respect to energy norm $({\rm I.4)}$ follows from \cite[Section 4.1]{Carsten_m_Harmonic}. But the property $({\rm I.3})$ is not available in literature.

    \begin{lemma}
        Let $I_{\rm CR}$ be the Crouzeix--Raviart interpolation operator on $H^1(\mathcal{T}).$ Then, there exists a positive constant $\Lambda_{\rm CR}$ such that:
        \begin{align*}
            \|(1-I_{\rm CR})v_h\|_{h} \leq\, \Lambda_{\rm CR}\,\|v-v_{h}\|_{h}\quad \,\mbox{for all}\,\,v_{h}\in H^1(\mathcal{T}).
        \end{align*}
    \end{lemma}
 
    \begin{proof}
        Set $V_{h} = P_1(\mathcal{T})$ and consider $v\in V,\,v_{h} =v_1 \in V_{h}$. Apply the $\|\bullet\|_{h}=\|\bullet\|_{\rm dG}$ and \eqref{dgnorm_1} to obtain
        \begin{align}\label{interim_estimate_for_dg}
            \|(1-I_{\rm CR})v_1\|_{\rm dG}^2 =& \,\trinorm{(1-I_{\rm CR})v_1}^2_{\rm pw} +  \sum_{E \in \mathcal{E}} \frac{\sigma}{h_{E}} \, \|\jump{(1-I_{\rm CR})v_1}_{E}\|^2_{L^2(E)} \nonumber\\
            \leq &\, \trinorm{v-v_1}_{\rm pw}^2 +\trinorm{v-I_{\rm CR}v_1}^2_{\rm pw} + \sum_{E \in \mathcal{E}} \frac{\sigma}{h_{E}} \, \|\jump{v-v_1}_{E}\|^2_{L^2(E)},
        \end{align}
        where a triangle inequality and $\jump{v}_{E}=0=\int_{E}\jump{I_{\rm CR}v_1}_{E}\,{\rm d}s$ are used in the last step. The global identity from \cite[3.1, Theorem 3.2]{Joscha} turns the middle term in RHS of the last displayed inequality into
        \begin{align}\label{interim_estimate_for_dg_1}
            \trinorm{v-I_{\rm CR}v_1}^2_{\rm pw}=\|\nabla_{\rm pw}(v-I_{\rm CR}v_1)\|^2=\|\nabla_{\rm pw}v-\Pi_0 \nabla v_1\|^2\leq \|\nabla_{\rm pw}(v-v_1)\|^2+ \|\nabla_{\rm pw}v_1-\Pi_0\nabla v_1\|^2
        \end{align}
        with a triangle inequality and the $L^2$ projection $\Pi_0 : L^2(\Omega) \to P_0(\mathcal{T})$ used in the last step. It is easy to observe that $\|\nabla_{\rm pw}v_1-\Pi_0\nabla v_1\|^2=0$ for all $v_1 \in P_1(\mathcal{T}).$ This boils down \eqref{interim_estimate_for_dg_1} to 
        \begin{align}\label{interim_bound_for_third_interpolation_estimate_proof}
            \trinorm{v-I_{\rm CR}v_1}^2_{\rm pw} \leq \, \trinorm{v-v_1}_{\rm pw}^2.
        \end{align}
        This and \eqref{interim_estimate_for_dg} reveal
        \begin{align}\label{new_CR_estimate}
            \|(1-I_{\rm CR})v_1\|_{\rm dG} \leq\,\Lambda_{\rm CR}\, \|v-v_1\|_{\rm dG}\quad  \text{with} \,\,\Lambda_{\rm CR}=\sqrt{2}.
        \end{align}
    \end{proof}

    \medskip 
    \noindent \emph{Verification of $({\rm J.1})-({\rm J.4})$.} The existence of a companion operator $J:CR_0^1(\mathcal{T}) \rightarrow V\cap P_4(\mathcal{T})$ and their associated  properties $({\rm J.1})-({\rm J.3})$ are proved in \cite[Proposition 2.3]{Gallistl_companion}. The companion error estimate in weaker-Sobolev norm $({\rm J.4})$ is proved in \cite[Theorem 4.1(b)]{Carsten_m_Harmonic}.\\

    \medskip
    \noindent \textbf{Verification of hypotheses.}
    \begin{enumerate}
        \item [I.] \textbf{CRFEM.}\,\, Since there is no contribution of jump-average (resp. penalty terms) $b_{h}(\bullet,\bullet)$ (resp. $c_{h}(\bullet,\bullet)$) in the Crouzeix--Raviart scheme, the hypotheses $({\rm H.1}),\,({\rm H.2})$, and $({\rm H.4})$ are trivially satisfied. 

        \medskip
        \noindent \emph{Verification of $({\rm H.3)}$.}\,\, Set $V_{h} = CR^1_0(\mathcal{T}).$ For any $v_{\rm CR} \in CR^1_0(\mathcal{T}),\,\text{and}\,\,w_{h} =w_{\rm CR} \in V_{h}$; it follows 
        \begin{align*}
            (a_{\rm pw}+b_{h})(v_{\rm CR},(1-I_{\rm CR})w_{\rm CR}) = a_{\rm pw}(v_{\rm CR},(1-I_{\rm CR})w_{\rm CR}) \leq \, {\rm M}_{\rm a}\,\trinorm{v_{\rm CR}}_{\rm pw} \,\|(1-I_{\rm CR})w_{\rm CR}\|_{h},
        \end{align*}
        where \eqref{basic_bound_piecewise_bilinear_form} and \textbf{(H.B)}(b) are used in the last step. But $I_{\rm CR}w_{\rm CR}=w_{\rm CR}$ reveals $\|(1-I_{\rm CR})w_{\rm CR}\|_{h}=0.$ Hence the hypothesis $({\rm H.3)}$ is also trivially satisfied.
         \item [II.] \textbf{dGFEM I.} \,\,Set $V_{h}=P_1(\mathcal{T}).$
        
        \medskip 
        \noindent \emph{Verification of $({\rm H.1})$.} For $v_1,w_1 \in V_{h}; \,v_{\rm CR},w_{\rm CR} \in CR^1_0(\mathcal{T})$, \eqref{jump_for_dg_1} shows 
        \begin{align*}
            b_{h}(v_1+v_{\rm CR},w_1+w_{\rm CR})= -\sum_{E \in \mathcal{E}} \int_{E} \jump{w_1+w_{\rm CR}}_{E} \, &\langle \nabla_{\rm pw}(v_1+v_{\rm CR})\rangle \cdot \nu_{E} \, {\rm d}s \\
            &-\sum_{E \in \mathcal{E}} \int_{E} \jump{v_1+v_{\rm CR}}_{E} \, \langle \nabla_{\rm pw}(w_1+w_{\rm CR})\rangle \cdot \nu_{E} \, {\rm d}s .    
        \end{align*}
        The proof of $b_{h}(v_1+v_{\rm CR},w_1+w_{\rm CR}) \leq\, \bpwbound\, \|v_1+v_{\rm CR}\|_{h} \, \|w_1+w_{\rm CR}\|_{h}$ follows from an application of a Cauchy inequality, a trace inequality, shape--regularity and very similar to the proof of $({\rm H.3})$ (done later) and thus details are skipped. 
            
        \medskip 
        \noindent \emph{Verification of $({\rm H.2})$.} The hypothesis $({\rm H.2})$ holds for the dGFEM since $\int_{E}\jump{v_{\rm CR}}_{E}\,{\rm d}s=0$ for all $v_{\rm CR} \in CR^1_0(\mathcal{T}).$
        
        \medskip 
        \noindent \emph{Verification of $({\rm H.3})$.} For any $w\in V,\,v_{\rm CR} \in CR^1_0(\mathcal{T}),w_{h}=w_1 \in V_{h}$, \eqref{basic_bound_piecewise_bilinear_form} shows 
        \begin{align}\label{interim_bound_for_third_hypothesis}
            a_{\rm pw}(v_{\rm CR},(1-I_{\rm CR})w_1) \leq \, {\rm M}_{\rm a}\, \trinorm{v_{\rm CR}}_{\rm pw} \, \trinorm{(1-I_{\rm CR})w_1}_{\rm pw} \leq\, 2 \,{\rm M}_{\rm a} \,\trinorm{v_{\rm CR}}_{\rm pw}\, \|w-w_1\|_{h},
        \end{align}
        where a triangle inequality, \eqref{interim_bound_for_third_interpolation_estimate_proof} and $\|\bullet\|_{\rm dG} = \|\bullet\|_{h}$ are used in the last step.\\
        Recall from \eqref{jump_for_dg_1} that 
        \begin{align}\label{jump_term_opened}
            b_{h}(v_{\rm CR},(1-I_{\rm CR})w_1) = -\sum_{E \in \mathcal{E}} \int_{E} &\jump{(1-I_{\rm CR})w_1}_{E} \, \langle \nabla_{\rm pw} v_{\rm CR} \rangle \cdot \nu_{E} \, {\rm d}s \nonumber\\
            &-\sum_{E \in \mathcal{E}} \int_{E} \jump{v_{\rm CR}}_{E} \, \langle \nabla_{\rm pw} (1-I_{\rm CR})w_1 \rangle \cdot \nu_{E} \, {\rm d}s .
        \end{align}
        The second term in RHS of the last displayed equation gets vanished with an application of a Cauchy inequality followed by the property of CRFEM i.e. $\int_{E}\jump{v_{\rm CR}}_{E} \, {\rm d}s =0$.\\
        A Cauchy inequality, a triangle inequality with $\jump{w}_{E} =0 = \int_{E}\jump{I_{\rm CR}w_1}_{E} \, {\rm d}s$ to the first term in \eqref{jump_term_opened} reveal
        \begin{align}\label{interim_bound_jump_term}
            \sum_{E \in \mathcal{E}} \int_{E} \jump{(1-I_{\rm CR})w_1}_{E} \, \langle \nabla_{\rm pw} v_{\rm CR} \rangle \cdot \nu_{E} \, {\rm d}s \leq \, \bigg(\sum_{E \in \mathcal{E}} \frac{\eta}{h_{E}}\, &\|\jump{w-w_1}_{E}\|^2_{L^2(E)}\bigg)^{1/2} \\
            &\bigg(\sum_{E \in \mathcal{E}} \frac{h_{E}}{\eta} \, \|\langle \nabla v_{\rm CR} \cdot \nu_{E}\rangle\|^2_{L^2(E)}\bigg)^{1/2}.
        \end{align}
        A trace inequality (see Theorem~\ref{trace}(b)) with $s=1$ shows 
        \begin{align}
            \sum_{E \in \mathcal{E}} \frac{h_{E}}{\eta} \, \|\langle \nabla v_{\rm CR} \cdot \nu_{E}\rangle\|^2_{L^2(E)} \lesssim\, \sum_{K \in \mathcal{T}} \frac{1}{\eta}(h_{K}^2 \|\nabla_{\rm pw} v_{\rm CR}\|^2_{H^1(K)} + \|\nabla_{\rm pw}v_{\rm CR}\|^2_{L^2(K)} )
        \end{align}
        with the shape--regularity $h_{E} \approx h_{K}$ used in middle step. An application of $\|\nabla_{\rm pw}v_{\rm CR}\|^2_{H^{1}(K)} = \|v_{\rm CR}\|^2_{L^2(K)}+\|\nabla_{\rm pw} v_{\rm CR}\|^2_{L^2(K)}$ to the last displayed equation leads to 
        \begin{align}
            \sum_{E \in \mathcal{E}} \frac{h_{E}}{\eta} \, \|\langle \nabla v_{\rm CR} \cdot \nu_{E}\rangle\|^2_{L^2(E)} \lesssim\, \sum_{K \in \mathcal{T}} \bigg(\frac{h_{K}^2}{\eta} \|v_{\rm CR}\|^2_{L^2(K)}+ \frac{h_{K}^2+1}{\eta} \|\nabla_{\rm pw}v_{\rm CR}\|^2_{L^2(K)} \bigg) \lesssim \, \trinorm{v_{\rm CR}}^2_{\rm pw},
        \end{align}
        where $h_{\mathcal{T}} \leq \, {\rm C}_{\Omega}$ used in the last step. This, \eqref{interim_bound_jump_term}, \eqref{dgnorm_1}, and $\|\bullet\|_{\rm dG}= \|\bullet\|_{h}$  turn \eqref{jump_term_opened} to  
        \begin{align}
            b_{h}(v_{\rm CR},(1-I_{\rm CR})w_1) \lesssim\, \trinorm{v_{\rm CR}}_{\rm pw} \, \|w-w_1\|_{h}.
        \end{align}
        This and \eqref{interim_bound_for_third_hypothesis} imply 
        \begin{align*}
            (a_{\rm pw}+b_{h})(v_{\rm CR},(1-I_{\rm CR})w_1) \leq \,\bpwconsistency\,\trinorm{v_{\rm  CR}}_{\rm pw} \,\|w-w_1\|_{h},
        \end{align*}
        where $\bpwconsistency$ depends on the shape--regularity, ${\rm M}_{\rm a},{\rm C}_{\Omega}$ and trace constant ${\rm C}_{\rm tr}.$ This concludes the verification of $({\rm H.3})$ with $v=0.$

        \medskip 
        \noindent \emph{Verification of $({\rm H.4})$.} For any $v,w \in V, \,\text{and}\,\,v_1,w_1\in V_{h}$, the penalty term cam be expressed
        \begin{align*}
            c_{\rm dG}(v_1,w_1)=c_{\rm dG}(v-v_1,w-w_1),
        \end{align*}
        since $\jump{v}_{E}=\jump{w}_{E}=0.$ A Cauchy inequality and \eqref{dgnorm_1} show
        \begin{align}
            c_{\rm dG}(v_1,w_1)\leq &\, \bigg(\sum_{E \in \mathcal{E}} \frac{\sigma}{h_{E}}\, \|\jump{v-v_1}_{E}\|^2_{L^2(E)}\bigg)^{1/2}\,\, \bigg(\sum_{E \in \mathcal{E}} \frac{\sigma}{h_{E}}\, \|\jump{w-w_1}_{E}\|^2_{L^2(E)}\bigg)^{1/2}\\
            \leq & \, \, \|v-v_1\|_{h}\, \|w-w_1\|_{h}.
        \end{align}
        This concludes the verification of $({\rm H.4)}$ with $\cbound =1.$
    \end{enumerate}

\subsubsection{Case for $\im=2$}

\emph{Verification of $(\textbf{\rm H.A})$.} There is no contribution of jump--average and penalty terms in the Morley scheme, so the assumption is trivially satisfied. Whereas in $P_2$ discontinuous Galerkin scheme and $C^0$-IP method, the verification is followed from \eqref{jump_for_dg_2}, \eqref{penalty_for_dg_2}, and \eqref{penalty_for_ip}.\\

\medskip 
\noindent \emph{Verification of $(\textbf{\rm H.B})$.} Part $({\rm a})$ is followed from \cite[Theorem 4.1]{Dietmar} and part $({\rm b})$ is obvious from \eqref{def_h_norm_for_4th_order}.
    
\medskip \noindent \emph{Verification of $({\rm I.1})-({\rm I.4})$.} The Morley FEM is associated with a generalized Morley interpolation operator (see \cite[Definition 3.5]{Neela3}) $I_{\rm nc} = I_{\rm M}: H^2(\mathcal{T}) \rightarrow {\rm M}(\mathcal{T})$ defined as 
\begin{align*}
    (I_{\rm M}v_{\rm pw})(z)= v_{\rm M}(z) := \frac{1}{|\mathcal{T}(z)|} \sum_{K \in \mathcal{T}(z)} (v_{\rm pw | K})(z) \,\, \text{and}\,\, \fint_{E} \dfrac{\partial v_{\rm M}}{\partial \nu_{E}} \, \mathrm{d}s := \fint_{E} \left\aver{\frac{\partial v_{\rm pw}}{\partial \nu_{E}}\right}_{E} \,\mathrm{d}s.
\end{align*}
The properties $({\rm I.1)}$ and $({\rm I.4})$ in Table~\ref{tab:interpolation_properties} satisfied by $I_
{\rm M}$ follow from \cite[Section 3]{Gallistl2} and \cite{Neela3} respectively, whereas the $L^2$ interpolation error estimate $({\rm I.2})$ with an universal constant ${\rm C}_{\rm M}=0.257457844658$ follows from \cite[Theorem 3]{Gallistl2}. The property $({\rm I.3})$ depicting interpolation error estimate with respect to $\|\bullet\|_{h}$ norm is followed from \cite[Section 5.3]{Neela3}.

\medskip 
    \noindent \emph{Verification of $({\rm J.1})-({\rm J.4})$.} The existence of a companion operator $J:{\rm M}(\mathcal{T}) \rightarrow HCT(\mathcal{T}) +(V\cap P_5(\mathcal{T}))$ and their associated  properties $({\rm J.1})-({\rm J.3})$ are proved in \cite[Lemma 5.1]{CCC}. The companion error estimate in weaker-Sobolev norm $({\rm J.4})$ is proved in \cite[Theorem 4.5(d)]{Neela3}.

\medskip \noindent \emph{Verification of $({\rm H.1})-({\rm H.4})$.} The verification of hypotheses $({\rm H.1})-({\rm H.4})$ which are associated to the biharmonic term are established for Morley FEM, dGFEM II, and $C^0-$IP method in \cite[Section 7]{Neela3}.

\section{Numerical experiments}\label{sec:numerical_verification}

We test the fully discrete schemes of
Section~\ref{sec:fully_discrete_analysis} on linear $\im$--harmonic parabolic problems with $\im\in\{1,2\}$. Crouzeix--Raviart method (CRFEM) and piecewise linear
symmetric interior penalty discontinuous Galerkin method (dGFEM I) (resp. Morley method, piecewise quadratic symmetric
interior penalty discontinuous Galerkin method (dGFEM II), and
$C^0$--interior penalty method ($C^0$--IP)) 
for $\im=1$ (resp. $\im=2$) are the spatial discretisations considered. All schemes
employ backward Euler for time--stepping. A uniform triangulation $\mathcal T$ of $\Omega=(0,1)^2$ is obtained
by dividing each square of an $\mathrm{N_{sp}}\times \mathrm{N_{sp}}$ grid into two triangles,
where $\mathrm{N_{sp}} \in \{4,8,16,32,64\}$, which renders the maximal mesh size $h=\sqrt{2}/\mathrm{N_{sp}}$. For a given time step 
$\tau$, we set $\mathrm{N_{time}} = T/\tau $ and 
uniform steps of size $\tau = T/\mathrm{N_{time}}$.  Theorem~\ref{fully_discrete_error} uses the modified load
$\langle f,Qv_h\rangle$ with $Q\in L(V+V_h,V)$ to facilitate the analysis. However, computational implementation of the smoother $Q$ is intense as it requires a conforming reconstruction that preserves appropriate degrees of
freedom or moments. Moreover, calling the smoother over all the steps in the temporal \verb|for| loop incurs high computational cost. Therefore, we restrict the numerical experiments to a smooth manufactured source term $f$ and replace $\langle f,Qv_h\rangle$ by the classical load
$(f,v_h)$.


\subsection{Manufactured solution}\label{sec:manufactured}

Consider the linear $\im$--parabolic problem with $\im\in\{1,2\}$ with the source term $f$, initial data $u_0$,  and homogeneous clamped boundary conditions:
\begin{gather}
    \partial_t u+(-1)^{\im}\Delta^{\im}u
    = f\;\;\text{in }\;\;\Omega \times(0,T],\\
\partial_n^j u
=0\;\;\text{on}\;\;\partial \Omega \times(0,T],
\quad j=0,\ldots,\im-1,  \quad
u(0,\bullet)
=u_0\;\;
\text{in }\;\;\Omega.
\end{gather}
The exact solution is prescribed as
\begin{equation}\label{eq:num_exact_solution}
u_{\rm ex}(x,y,t)=
\begin{cases}
e^{-t}x(1-x)y(1-y), & \im=1,\\
e^{-t}x^2(1-x)^2y^2(1-y)^2, & \im=2.
\end{cases}
\end{equation}
Set $u_0=u_{\rm ex}(0,\bullet)$, $p(s)=s(1-s)$, and
$q(s)=s^2(1-s)^2$. The corresponding source is computed as
\begin{equation}\label{eq:num_manufactured_source}
f(x,y,t)=
\begin{cases}
e^{-t}\bigl[-p(x)p(y)+2p(x)+2p(y)\bigr],
& \im=1,\\[2pt]
e^{-t}\bigl[-q(x)q(y)+24q(x)+24q(y)
+2q''(x)q''(y)\bigr],
& \im=2,
\end{cases}
\end{equation}
where $q''(s)=12s^2-12s+2$. The source \eqref{eq:num_manufactured_source} has the form
$f(\bullet,t)=e^{-t}F_{\im}$ with a polynomial $F_{\im}$, so
$f\in H^1(0,T;H^{\im}(\Omega))$ and $\partial_t f=-f$.
The initial value in \eqref{eq:num_exact_solution} belongs to
$H_0^{\im}(\Omega)\cap H^{2\im}(\Omega)$. For the unit square,
we use the full elliptic shift $\sigma=1$ in \eqref{REGU}.
The endpoint $s=\im-\sigma$ is then $s=0$ (resp. $s = 1$) for $\im=1$ (resp. $\im=2$). The manufactured data meet the corresponding
source regularity requirements, and the explicit solution has
the spatial regularity $H^{\im+1}(\Omega)$ used in the approximation
estimates.

\medskip \noindent 
We set $T=0.1$. Let $\mathrm{e}_{h,Q}^{\mathrm{N}}$ denote the final--time error for
the scheme \eqref{fully_discrete} with modified--load $\langle f^n,Qv_{h}\rangle.$ Then, Theorem~\ref{fully_discrete_error} with $\sigma=1$ supplies
\[
\|\mathrm{e}_{h,Q}^{\mathrm{N}}\|\lesssim
\begin{cases}
h+\tau, & \im=1,\\
h^2+\tau, & \im=2,
\end{cases}
\qquad
\|\mathrm{e}_{h,Q}^{\mathrm{N}}\|_h\lesssim h+\tau
\quad (\im=1,2),
\]
where the time term is written as in
Section~\ref{sec:fully_discrete_analysis} for fixed data.
In particular, the spatial $L^2$ exponent in part (i) for $\im=1$
is $\min\{1,2\sigma\}=1$ even at full elliptic regularity. For the classical load used in the experiments,
Lemma~\ref{classical_error_estimate} gives the sharper
semidiscrete $L^2$ order $2\sigma=2$ for $\im=1$ and smooth $f$.
This spatial estimate, the fourth--order spatial rates in
Theorem~\ref{fully_discrete_error}, and the first--order backward
Euler term give the expected rates 
\begin{equation}\label{final_rates}
\|\mathrm{e}_h^\mathrm{N}\|\lesssim h^2+\tau
\qquad\text{and}\qquad
\|\mathrm{e}_h^\mathrm{N}\|_h\lesssim h+\tau,
\end{equation}
where $\mathrm{e}_h^\mathrm{N}=u_h^{\mathrm{N}}-u_{\rm ex}(T,\bullet)$ is the error for the
classical load. Here, $u_h^{\mathrm{N}}$ is the discrete solution at $t_{\mathrm{N}} = T = \mathrm{N}_{\rm time}\tau$. For $\im=2$, the errors and rate of convergences in the broken $H^1$
seminorm are also computed. The two studies below use
\eqref{final_rates} to choose how the time step decreases with $h$ to assess the rate of convergence with respect to the spatial and temporal factors. 


\subsection{Spatial convergence}\label{sec:num_spatial_convergence}

For the smooth data in \eqref{eq:num_manufactured_source},
choose $\tau=h^2/10$ in \eqref{final_rates}. The time contribution
is then of the order $h^2$ and the bounds simplifies to 
\begin{equation} \label{eqn:meta_rates_1}
    \|\mathrm{e}_h^\mathrm{N}\|\lesssim h^2
\qquad\text{and}\qquad
\|\mathrm{e}_h^\mathrm{N}\|_h\lesssim h.
\end{equation}
Thus $\tau=O(h^2)$ gives the optimal smooth-benchmark spatial
orders, two in $L^2$ norm and one in the discrete energy norm.
 For $\im=1$, both CRFEM and dGFEM I yield quadratic convergence in $L^2$ norm and linear convergence in discrete energy norm (see Tables~\ref{tab:absolute_spatial_error_for_crfem}--\ref{tab:absolute_spatial_error_for_dgfem_I}).
For $\im=2$, Morley, dGFEM II, and C$^0$IP schemes give linear  convergence in discrete energy norm and quadratic convergence rate in broken $H^1(\mathcal{T})$ seminorm and $L^2$ norm (see Tables~\ref{tab:absolute_spatial_error_for_morley}--%
\ref{tab:absolute_spatial_error_for_C0_ip}). This is in agreement with the predicted rates in~\eqref{eqn:meta_rates_1}.

\newsavebox{\spatialMorleyTable}
\newsavebox{\spatialDgSecondOrderTable}
\newsavebox{\spatialContinuousIpTable}
\newlength{\spatialConvergenceTableWidth}

\begingroup
\normalsize
\renewcommand{\arraystretch}{1.3}
\setlength{\tabcolsep}{4pt}

\sbox{\spatialMorleyTable}{%
\begin{tabular}{|c|c|c|c|c|c|c|}
\hline
$h$ & $\|\mathrm{e}_h^\mathrm{N}\|_h$ & Rate
    & $|\mathrm{e}_h^\mathrm{N}|_{H^1(\mathcal T)}$ & Rate
    & $\|\mathrm{e}_h^\mathrm{N}\|$ & Rate \\ \hline
$3.5355\times10^{-1}$ & 4.8284e-2 & -- & 4.1425e-3 & -- & 1.2953e-3 & -- \\ \hline
$1.7678\times10^{-1}$ & 2.6125e-2 & 0.89 & 1.2227e-3 & 1.76 & 3.7953e-4 & 1.77 \\ \hline
$8.8388\times10^{-2}$ & 1.3392e-2 & 0.96 & 3.2530e-4 & 1.91 & 9.9798e-5 & 1.93 \\ \hline
$4.4194\times10^{-2}$ & 6.7429e-3 & 0.99 & 8.2945e-5 & 1.97 & 2.5316e-5 & 1.98 \\ \hline
$2.2097\times10^{-2}$ & 3.3776e-3 & 1.00 & 2.0848e-5 & 1.99 & 6.3536e-6 & 1.99 \\ \hline
\end{tabular}%
}

\sbox{\spatialDgSecondOrderTable}{%
\begin{tabular}{|c|c|c|c|c|c|c|}
\hline
$h$ & $\|\mathrm{e}_h^\mathrm{N}\|_h$ & Rate
    & $|\mathrm{e}_h^\mathrm{N}|_{H^1(\mathcal T)}$ & Rate
    & $\|\mathrm{e}_h^\mathrm{N}\|$ & Rate \\ \hline
$3.5355\times10^{-1}$ & 5.3196e-2 & -- & 2.6204e-3 & -- & 3.7801e-4 & -- \\ \hline
$1.7678\times10^{-1}$ & 3.0405e-2 & 0.81 & 1.1197e-3 & 1.23 & 7.9403e-5 & 2.25 \\ \hline
$8.8388\times10^{-2}$ & 1.6383e-2 & 0.89 & 3.6694e-4 & 1.61 & 2.9211e-5 & 1.44 \\ \hline
$4.4194\times10^{-2}$ & 8.4549e-3 & 0.95 & 1.0186e-4 & 1.85 & 8.6346e-6 & 1.76 \\ \hline
$2.2097\times10^{-2}$ & 4.2811e-3 & 0.98 & 2.6408e-5 & 1.95 & 2.2791e-6 & 1.92 \\ \hline
\end{tabular}%
}

\sbox{\spatialContinuousIpTable}{%
\begin{tabular}{|c|c|c|c|c|c|c|}
\hline
$h$ & $\|\mathrm{e}_h^\mathrm{N}\|_h$ & Rate
    & $|\mathrm{e}_h^\mathrm{N}|_{H^1(\mathcal T)}$ & Rate
    & $\|\mathrm{e}_h^\mathrm{N}\|$ & Rate \\ \hline
$3.5355\times10^{-1}$ & 4.1669e-2 & -- & 3.5609e-3 & -- & 7.1311e-4 & -- \\ \hline
$1.7678\times10^{-1}$ & 2.6355e-2 & 0.66 & 1.6300e-3 & 1.13 & 3.2724e-4 & 1.12 \\ \hline
$8.8388\times10^{-2}$ & 1.4513e-2 & 0.86 & 5.3883e-4 & 1.60 & 1.0676e-4 & 1.62 \\ \hline
$4.4194\times10^{-2}$ & 7.4989e-3 & 0.95 & 1.4925e-4 & 1.85 & 2.9403e-5 & 1.86 \\ \hline
$2.2097\times10^{-2}$ & 3.7867e-3 & 0.99 & 3.8542e-5 & 1.95 & 7.5911e-6 & 1.95 \\ \hline
\end{tabular}%
}

\setlength{\spatialConvergenceTableWidth}{\wd\spatialMorleyTable}
\ifdim\wd\spatialDgSecondOrderTable>\spatialConvergenceTableWidth
  \setlength{\spatialConvergenceTableWidth}{\wd\spatialDgSecondOrderTable}
\fi
\ifdim\wd\spatialContinuousIpTable>\spatialConvergenceTableWidth
  \setlength{\spatialConvergenceTableWidth}{\wd\spatialContinuousIpTable}
\fi

\newcommand{\spatialConvergenceTableBody}[1]{%
  \resizebox{\linewidth}{!}{%
    \makebox[\spatialConvergenceTableWidth][c]{#1}%
  }%
}


\begin{table}[htbp]
\centering

\begin{minipage}[t]{0.48\textwidth}
\centering
\caption{CRFEM, $\im=1$, $\tau = O(h^2)$}
\label{tab:absolute_spatial_error_for_crfem}
\spatialConvergenceTableBody{%
\begin{tabular}{|c|c|c|c|c|}
\hline
$h$ & $\|\mathrm{e}_h^\mathrm{N}\|_h$ & Rate
    & $\|\mathrm{e}_h^\mathrm{N}\|$ & Rate \\ \hline
$3.5355\times10^{-1}$ & 5.7724e-1 & -- & 2.7130e-2 & -- \\ \hline
$1.7678\times10^{-1}$ & 2.9279e-1 & 0.98 & 6.9395e-3 & 1.97 \\ \hline
$8.8388\times10^{-2}$ & 1.4691e-1 & 1.00 & 1.7451e-3 & 1.99 \\ \hline
$4.4194\times10^{-2}$ & 7.3521e-2 & 1.00 & 4.3693e-4 & 2.00 \\ \hline
$2.2097\times10^{-2}$ & 3.6769e-2 & 1.00 & 1.0927e-4 & 2.00 \\ \hline
\end{tabular}%
}
\end{minipage}
\hfill
\begin{minipage}[t]{0.48\textwidth}
\centering
\caption{dGFEM I, $\im=1$, $\tau =  O(h^2)$}
\label{tab:absolute_spatial_error_for_dgfem_I}
\spatialConvergenceTableBody{%
\begin{tabular}{|c|c|c|c|c|}
\hline
$h$ & $\|\mathrm{e}_h^\mathrm{N}\|_h$ & Rate
    & $\|\mathrm{e}_h^\mathrm{N}\|$ & Rate \\ \hline
$3.5355\times10^{-1}$ & 7.5066e-1 & -- & 5.0094e-2 & -- \\ \hline
$1.7678\times10^{-1}$ & 3.8265e-1 & 0.97 & 1.4256e-2 & 1.81 \\ \hline
$8.8388\times10^{-2}$ & 1.9183e-1 & 1.00 & 3.7336e-3 & 1.93 \\ \hline
$4.4194\times10^{-2}$ & 9.5885e-2 & 1.00 & 9.5024e-4 & 1.97 \\ \hline
$2.2097\times10^{-2}$ & 4.7918e-2 & 1.00 & 2.3935e-4 & 1.99 \\ \hline
\end{tabular}%
}
\end{minipage}
\end{table}


\begin{table}[htbp]
\centering

\begin{minipage}[t]{0.48\textwidth}
\centering
\caption{Morley FEM, $\im=2$, $\tau = O(h^2)$}
\label{tab:absolute_spatial_error_for_morley}
\spatialConvergenceTableBody{\usebox{\spatialMorleyTable}}
\end{minipage}
\hfill
\begin{minipage}[t]{0.48\textwidth}
\centering
\caption{dGFEM II, $\im=2$, $\tau =  O(h^2)$}
\label{tab:absolute_spatial_error_for_dgfem_II}
\spatialConvergenceTableBody{\usebox{\spatialDgSecondOrderTable}}
\end{minipage}
\end{table}


\begin{table}[h!]
\centering

\begin{minipage}[t]{0.48\textwidth}
\centering
\caption{$C^0$--IP, $\im=2$, $\tau =  O(h^2)$}
\label{tab:absolute_spatial_error_for_C0_ip}
\spatialConvergenceTableBody{\usebox{\spatialContinuousIpTable}}
\end{minipage}
\end{table}
\endgroup


\subsection{Temporal convergence}
\label{sec:num_temporal_convergence}

To assess convergence with respect to the time, step set
$\tau=h/10$ in the smooth--data bounds \eqref{final_rates}, which yields 
\[
\|\mathrm{e}_h^\mathrm{N}\|\lesssim \tau^2+\tau\lesssim\tau
\qquad\text{and}\qquad
\|\mathrm{e}_h^\mathrm{N}\|_h\lesssim\tau.
\]
Therefore, the rate of convergence is linear in both $L^2$ and discrete energy norms. For $\im=1$, the convergence is linear (resp. quadratic) in discrete energy norm (resp. $L^2$ norm) for both CRFEM and dGFEM I (see Tables~\ref{tab:absolute_temporal_error_for_crfem}
and~\ref{tab:absolute_temporal_error_for_dgfem_I}).
For $\im=2$, Morley FEM, dGFEM II, and $C^0$--IP give linear convergence in discrete energy norm and quadratic rates in broken $H^1(\mathcal{T})$ and $L^2$ norms (see Tables~\ref{tab:absolute_temporal_error_for_morley}--\ref{tab:absolute_temporal_error_for_C0_ip}). It can be observed that $L^2$ and 
$H^1(\mathcal{T})$ rates show an improved quadratic convergence.  A possible reason for this might be the smoothness of the manufactured data, and this analysis is the subject of an ongoing study from the same authors.

\newsavebox{\temporalMorleyTable}
\newsavebox{\temporalDgSecondOrderTable}
\newsavebox{\temporalContinuousIpTable}
\newlength{\temporalConvergenceTableWidth}

\begingroup
\normalsize
\renewcommand{\arraystretch}{1.3}
\setlength{\tabcolsep}{4pt}

\sbox{\temporalMorleyTable}{%
\begin{tabular}{|c|c|c|c|c|c|c|}
\hline
$\tau_{\mathrm{nom}}=0.1h$ & $\|\mathrm{e}_h^\mathrm{N}\|_h$ & Rate
    & $|\mathrm{e}_h^\mathrm{N}|_{H^1(\mathcal T)}$ & Rate
    & $\|\mathrm{e}_h^\mathrm{N}\|$ & Rate \\ \hline
\(3.5355\times10^{-2}\) & 4.8283e-2 & -- & 4.1423e-3 & -- & 1.2952e-3 & -- \\ \hline
\(1.7678\times10^{-2}\) & 2.6125e-2 & 0.89 & 1.2227e-3 & 1.76 & 3.7954e-4 & 1.77 \\ \hline
\(8.8388\times10^{-3}\) & 1.3392e-2 & 0.96 & 3.2531e-4 & 1.91 & 9.9802e-5 & 1.93 \\ \hline
\(4.4194\times10^{-3}\) & 6.7429e-3 & 0.99 & 8.2951e-5 & 1.97 & 2.5319e-5 & 1.98 \\ \hline
\(2.2097\times10^{-3}\) & 3.3776e-3 & 1.00 & 2.0851e-5 & 1.99 & 6.3547e-6 & 1.99 \\ \hline
\end{tabular}%
}

\sbox{\temporalDgSecondOrderTable}{%
\begin{tabular}{|c|c|c|c|c|c|c|}
\hline
$\tau_{\mathrm{nom}}=0.1h$ & $\|\mathrm{e}_h^\mathrm{N}\|_h$ & Rate
    & $|\mathrm{e}_h^\mathrm{N}|_{H^1(\mathcal T)}$ & Rate
    & $\|\mathrm{e}_h^\mathrm{N}\|$ & Rate \\ \hline
\(3.5355\times10^{-2}\) & 5.3196e-2 & -- & 2.6203e-3 & -- & 3.7802e-4 & -- \\ \hline
\(1.7678\times10^{-2}\) & 3.0405e-2 & 0.81 & 1.1196e-3 & 1.23 & 7.9401e-5 & 2.25 \\ \hline
\(8.8388\times10^{-3}\) & 1.6383e-2 & 0.89 & 3.6693e-4 & 1.61 & 2.9208e-5 & 1.44 \\ \hline
\(4.4194\times10^{-3}\) & 8.4549e-3 & 0.95 & 1.0185e-4 & 1.85 & 8.6331e-6 & 1.76 \\ \hline
\(2.2097\times10^{-3}\) & 4.2811e-3 & 0.98 & 2.6402e-5 & 1.95 & 2.2783e-6 & 1.92 \\ \hline
\end{tabular}%
}

\sbox{\temporalContinuousIpTable}{%
\begin{tabular}{|c|c|c|c|c|c|c|}
\hline
$\tau_{\mathrm{nom}}=0.1h$ & $\|\mathrm{e}_h^\mathrm{N}\|_h$ & Rate
    & $|\mathrm{e}_h^\mathrm{N}|_{H^1(\mathcal T)}$ & Rate
    & $\|\mathrm{e}_h^\mathrm{N}\|$ & Rate \\ \hline
\(3.5355\times10^{-2}\) & 4.1669e-2 & -- & 3.5609e-3 & -- & 7.1310e-4 & -- \\ \hline
\(1.7678\times10^{-2}\) & 2.6355e-2 & 0.66 & 1.6300e-3 & 1.13 & 3.2724e-4 & 1.12 \\ \hline
\(8.8388\times10^{-3}\) & 1.4513e-2 & 0.86 & 5.3881e-4 & 1.60 & 1.0676e-4 & 1.62 \\ \hline
\(4.4194\times10^{-3}\) & 7.4989e-3 & 0.95 & 1.4924e-4 & 1.85 & 2.9401e-5 & 1.86 \\ \hline
\(2.2097\times10^{-3}\) & 3.7867e-3 & 0.99 & 3.8537e-5 & 1.95 & 7.5900e-6 & 1.95 \\ \hline
\end{tabular}%
}

\setlength{\temporalConvergenceTableWidth}{\wd\temporalMorleyTable}
\ifdim\wd\temporalDgSecondOrderTable>\temporalConvergenceTableWidth
  \setlength{\temporalConvergenceTableWidth}{\wd\temporalDgSecondOrderTable}
\fi
\ifdim\wd\temporalContinuousIpTable>\temporalConvergenceTableWidth
  \setlength{\temporalConvergenceTableWidth}{\wd\temporalContinuousIpTable}
\fi

\newcommand{\temporalConvergenceTableBody}[1]{%
  \resizebox{\linewidth}{!}{%
    \makebox[\temporalConvergenceTableWidth][c]{#1}%
  }%
}


\begin{table}[h!]
\centering

\begin{minipage}[t]{0.48\textwidth}
\centering
\caption{CRFEM, $\im=1$, $\tau = O(h)$}
\label{tab:absolute_temporal_error_for_crfem}
\temporalConvergenceTableBody{%
\begin{tabular}{|c|c|c|c|c|}
\hline
$\tau$ & $\|\mathrm{e}_h^{\mathrm{N}}\|_h$ & Rate
    & $\|\mathrm{e}_h^{\mathrm{N}}\|$ & Rate \\ \hline
\(3.5355\times10^{-2}\) & 5.7709e-1 & -- & 2.7076e-2 & -- \\ \hline
\(1.7678\times10^{-2}\) & 2.9281e-1 & 0.98 & 6.9537e-3 & 1.96 \\ \hline
\(8.8388\times10^{-3}\) & 1.4692e-1 & 1.00 & 1.7623e-3 & 1.98 \\ \hline
\(4.4194\times10^{-3}\) & 7.3525e-2 & 1.00 & 4.4876e-4 & 1.97 \\ \hline
\(2.2097\times10^{-3}\) & 3.6770e-2 & 1.00 & 1.1650e-4 & 1.95 \\ \hline
\end{tabular}%
}
\end{minipage}
\hfill
\begin{minipage}[t]{0.48\textwidth}
\centering
\caption{dGFEM I, $\im=1$, $\tau = O(h)$}
\label{tab:absolute_temporal_error_for_dgfem_I}
\temporalConvergenceTableBody{%
\begin{tabular}{|c|c|c|c|c|}
\hline
$\tau$ & $\|\mathrm{e}_h^{\mathrm{N}}\|_h$ & Rate
    & $\|\mathrm{e}_h^\mathrm{N}\|$ & Rate \\ \hline
\(3.5355\times10^{-2}\) & 7.5145e-1 & -- & 4.7703e-2 & -- \\ \hline
\(1.7678\times10^{-2}\) & 3.8271e-1 & 0.97 & 1.3679e-2 & 1.80 \\ \hline
\(8.8388\times10^{-3}\) & 1.9183e-1 & 1.00 & 3.5986e-3 & 1.93 \\ \hline
\(4.4194\times10^{-3}\) & 9.5885e-2 & 1.00 & 9.0451e-4 & 1.99 \\ \hline
\(2.2097\times10^{-3}\) & 4.7918e-2 & 1.00 & 2.1979e-4 & 2.04 \\ \hline
\end{tabular}%
}
\end{minipage}
\end{table}


\begin{table}[htbp]
\centering

\begin{minipage}[t]{0.48\textwidth}
\centering
\caption{Morley FEM, $\im=2$, $\tau = O(h)$}
\label{tab:absolute_temporal_error_for_morley}
\temporalConvergenceTableBody{\usebox{\temporalMorleyTable}}
\end{minipage}
\hfill
\begin{minipage}[t]{0.48\textwidth}
\centering
\caption{dGFEM II, $\im=2$, $\tau = O(h)$}
\label{tab:absolute_temporal_error_for_dgfem_II}
\temporalConvergenceTableBody{\usebox{\temporalDgSecondOrderTable}}
\end{minipage}
\end{table}


\begin{table}[htbp]
\centering

\begin{minipage}[t]{0.48\textwidth}
\centering
\caption{$C^0$--IP, $\im=2$, $\tau = O(h)$}
\label{tab:absolute_temporal_error_for_C0_ip}
\temporalConvergenceTableBody{\usebox{\temporalContinuousIpTable}}
\end{minipage}
\end{table}
\endgroup

\medskip \noindent \textbf{Data availability.} Author ensure the availability of codes used in this article. Any data, specifically, Matlab codes–generated during and/or analysed during the current study will be made available on request.

\medskip \noindent \textbf{Declaration.} Author declare no conflict of interest. 

\bibliographystyle{plainurl}
\bibliography{ref.bib}

\appendix

\section{Standard Theorems and Results}
\begin{theorem}\label{basis}
    \noindent \emph{\textbf{(Existence of orthonormal basis)[\cite{Evans_PDE}, Theorem 1, p.355]}} Suppose that $\mathcal{L}$ is a strongly elliptic operator of order $2m$ on $\overline{\Omega}$ which is also self-adjoint. There is an orthonormal basis $(\varphi_j)_{j \ge 1}\,\, \mathrm{for}\, L^{2}(\Omega) $ consisting of eigenfunctions for $\mathcal{L}$ which satisfy the homogenous Dirichlet condition $\partial_{n}^{i} \varphi_j=0\, \mathrm{on} \, \partial{\Omega} \,\,\mathrm{for} \, 0 \le i \le m-1.$
\end{theorem} 
\begin{theorem}[Lions--Magenes Lemma~{\cite[Chapter 7]{Roubicek_nonlinearpde}}] \label{Lions-Magenes}
   Suppose that  $V \hookrightarrow H \equiv H^{\ast} \hookrightarrow V^{\ast}$ is a Gelfand triple, $1 \le p \le \infty$ and $p^{\ast} = p/(p-1)$ is the conjugate exponent of $p$. Define the space 
   \begin{align*}
       W^{1,p,p^\ast}(0,T;V,V^{\ast}) = \left\{ u \in L^{p}(0,T;V):\; \dfrac{\mathrm{d}u}{\mathrm{d}t} \in L^{p^\ast}(0,T;V^{\ast}) \right\}
   \end{align*}
   Then, the embedding $W^{1,p,p^\ast}(0,T;V,V^{\ast}) \hookrightarrow C([0,T];H)$ is continuous.  
\end{theorem}
\begin{theorem}[Picard--Lindel$\ddot{\rm o}$f] \label{picard}
    Let $\Omega \subset  \mathbb{R}\times \mathbb{R}^n$ be an open set, and let $f : \Omega \rightarrow \mathbb{R}^n$ be continuous. Assume $f$ is locally Lipschitz in the second variable. Then for any $(t_0,x_0) \in D,$ there exists an interval $I=(t_0-\delta,t_0+\delta)$ and a unique function $x\in C^1(I;\mathbb{R}^n)$ satisfying 
    \begin{align*}
        \dfrac{\rm d x}{\rm dt} = f(x,t)\quad \, \text{for almost every} \, \, t \in I\,\, \text{and}\,\, x(t_0)=x_0.
    \end{align*}
\end{theorem}
\begin{theorem}[Trace inequality~\cite{Ern}]\label{trace}
    Let $K \in \mathcal{T}$ and $E \in \partial K.$ Then exists a trace constant ${\rm C}_{\rm tr} >0$ such that
    \begin{enumerate}
        \item [(a)] $\|v\|_{L^2(E)} \leq \, {\rm C}_{\rm tr} h_{K}^{-1/2} \,\|v\|_{L^2(K)}\quad \text{for all}\,\, v\in P_{r}(K),$
        \item [(b)] $\|v\|_{L^2(E)} \leq \, {\rm C}_{\rm tr}\,(h_{K}^{s-1/2} \|v\|_{H^{s}(K)} + h_{K}^{-1/2}\|v\|_{L^2(K)} )\quad \text{for all}\,\, v \in H^{s}(K) \,\,\text{and}\,\,s >1/2.$
    \end{enumerate}
\end{theorem}
\section{Proof of an useful embedding} 
\begin{lemma}\label{inclusion_result}
    Suppose $\Omega$ be a domain with Lipschitz continuous boundary $\partial \Omega$. Then there exists a constant ${\rm C}_{s} >0 $ such that 
    \begin{align*}
        \|u\|_{H^{s}_{0}(\Omega)} \le {\rm C}_{s} \,\norm{u}_{V}\quad \text{for all}\,\, 0 \leq s \leq \im.
    \end{align*}
\end{lemma}
\begin{proof}
    Define the classical Sobolev space $W^{k}_{p}(\Omega)$ by 
 \begin{align*}
     W^{k}_{p}(\Omega):= \{u \in L^{p}(\Omega) \,|\, D^{\alpha} u \in L^{p}(\Omega) \,\,\mbox{where} \,\,|\alpha| \le k, \alpha \in \mathbb{N}\} 
 \end{align*}
 
 \medskip
 \noindent An application of real interpolation method reveals 
 \begin{align}\label{interpolation_result}
     W^{k+s}_{p}(\Omega) = [ W^{k}_{p}(\Omega), W_{p}^{k+\im}(\Omega)]_{\theta,p}, \quad   \text{where}\,\, 0<s\le \im,\,\, \theta = s/\im .
 \end{align}
 For more details see \cite[Theorem 14.2.3]{Brenner}.
 Choose $p=2,k=0$ reveals
\begin{equation}
    H^{s}(\Omega)=[L^2(\Omega),H^{\im}(\Omega)]_{s/\im,2}.
\end{equation}
From interpolation theory, there exists a constant $\mathscr{C} >0$ such that   
\begin{equation}\label{interp}
   \|u\|_{H^{s}(\Omega)} \leq\, \mathscr{C}\,\|u\|^{1-s/\im}\, \norm{u}_{H^{\im}(\Omega)}^{s/\im}.
\end{equation}
The last displayed inequality can be expressed as 
\begin{align}
    \|u\|_{H^{s}(\Omega)} \lesssim \, \mathscr{C}\, \norm{u}_{H^{\im}(\Omega)}^{1-s/\im} \, \norm{u}_{H^{\im}(\Omega)}^{s/\im} \lesssim \,\norm{u}_{H^{\im}(\Omega)},
\end{align}
where the natural inclusion $H^{\im}(\Omega) \hookrightarrow L^2(\Omega)$ is used in the last step. Then the application of norm equivalence results shows $\|u\|_{H^{s}_0(\Omega)} \leq\, {\rm C}_s\, \norm{u}_{V}$ for some constant ${\rm C}_{s}>0$.
\end{proof}

\section{Proof of two discrete identities}
\begin{lemma}\label{discrete_consistency_term}
    Suppose $\delta_{\tau}$ be the backward difference operator. Then it holds
    \begin{align*}
        (\delta_{\tau} \chi^n,\chi^n)= \dfrac{1}{2} (\delta_{\tau}\|\chi^n\|^2 + \tau \|\delta_{\tau}\chi^n\|^2).
    \end{align*}
\end{lemma}
\begin{proof}
    From the definition of the backward difference operator, it follows that 
\begin{align*}
    (\delta_{\tau}\chi^n,\chi^n) = \dfrac{1}{\tau} (\chi^n-\chi^{n-1},\chi^n).
\end{align*}
Choose $a= \chi^n \,\, \mathrm{and}\,\, b=\chi^{n-1}$ in the identity $(a-b,a)= \dfrac{1}{2} (\|a\|^2 -\|b\|^2+\|a-b\|^2)$, the last displayed equation turns into
\begin{align*}
    (\delta_{\tau}\chi^n,\chi^n)&= \dfrac{1}{2} \left(\dfrac{\|\chi^n\|^2 - \|\chi^{n-1}\|^2}{\tau}+ \dfrac{\|\chi^n-\chi^{n-1}\|^2}{\tau}\right)\\
    &= \dfrac{1}{2}(\delta_{\tau}\|\chi^n\|^2+ \tau \|\delta_{\tau}\chi^n\|^2).
\end{align*}
\end{proof}

\begin{lemma}\label{discrete_identity_for_fully_discrete_analysis}
The discrete operator $a_{h}(\bullet,\bullet)$ satisfies the following identity
    \begin{align*}
        a_{h}(\chi^n,t_{n}\delta_{\tau}\chi^n)= \dfrac{1}{2} \delta_{\tau} (t_n a_{h}(\chi^n,\chi^n))-\dfrac{1}{2} a_{h}(\chi^{n-1},\chi^{n-1})+\dfrac{1}{2}t_n \tau a_{h}(\delta_{\tau}\chi^n,\delta_{\tau}\chi^n).
    \end{align*}
\end{lemma}

\begin{proof}
    The definition of backward difference operator, linearity of bilinear form and a little algebraic manipulation reveal
    \begin{align}\label{discrete_identity}
        a_{h}(\chi^n,t_{n}\delta_{\tau}\chi^n) = \dfrac{t_{n}}{2\tau} (a_{h}(\chi^n,\chi^n)-a_{h}(\chi^{n-1},\chi^{n-1}))+ \dfrac{t_{n}}{2\tau} a_{h}(\chi^n-\chi^{n-1},\chi^{n}-\chi^{n-1}) .
    \end{align}
    An observation of  $\chi^{n}-\chi^{n-1} = \tau \delta_{\tau} (\chi^n)$ turns the last term of \eqref{discrete_identity} into
    \begin{align}\label{dis_identity_1}
        \dfrac{t_{n}}{2\tau} a_{h}(\chi^n-\chi^{n-1},\chi^{n}-\chi^{n-1}) = \frac{t_{n}}{2} \tau a_{h}(\delta_{\tau}\chi^n,\delta_{\tau}\chi^n).
    \end{align}
    The first term of \eqref{discrete_identity} can be decomposed as 
    \begin{align}\label{dis_identity_2}
        \dfrac{t_{n}}{2\tau} (a_{h}(\chi^n,\chi^n)-a_{h}(\chi^{n-1},\chi^{n-1})) &=\dfrac{t_{n}a_{h}(\chi^n,\chi^n)-t_{n-1}a_{h}(\chi^{n-1},\chi^{n-1})}{2\tau} + \dfrac{1}{2\tau}(t_{n-1}-t_{n})a_{h}(\chi^{n-1},\chi^{n-1})\nonumber\\
        &= \frac{1}{2} \delta_{\tau}(t_{n}a_{h}(\chi^n,\chi^n))-\frac{1}{2}a_{h}(\chi^{n-1},\chi^{n-1}).
    \end{align}
    Therefore, \eqref{dis_identity_1} and \eqref{dis_identity_2} conclude the proof.
\end{proof}

\end{document}